\documentclass[11pt,a4paper]{article}
\usepackage[T1]{fontenc}
\usepackage[utf8]{inputenc}
\usepackage{lmodern,amsmath,amssymb,amsthm,mathtools}
\usepackage[margin=27mm]{geometry}
\usepackage{microtype,booktabs,array,enumitem,xcolor}
\usepackage[colorlinks=true,linkcolor=blue!50!black,citecolor=blue!50!black,urlcolor=blue!50!black]{hyperref}
\allowdisplaybreaks[2]
\AtBeginDocument{%
\setlength{\abovedisplayskip}{5pt plus 1pt minus 2pt}%
\setlength{\belowdisplayskip}{5pt plus 1pt minus 2pt}%
\setlength{\abovedisplayshortskip}{3pt plus 1pt minus 1pt}%
\setlength{\belowdisplayshortskip}{3pt plus 1pt minus 1pt}%
}
\setlist[enumerate]{label=(\roman*),itemsep=5pt}
\numberwithin{equation}{section}
\newtheorem{theorem}{Theorem}[section]
\newtheorem{lemma}[theorem]{Lemma}
\newtheorem{proposition}[theorem]{Proposition}
\newtheorem{corollary}[theorem]{Corollary}
\newtheorem{introcorollary}{Corollary}[section]
\theoremstyle{definition}
\newtheorem{definition}[theorem]{Definition}
\theoremstyle{remark}

\newcommand{\R}{\mathbb R}
\newcommand{\A}{\mathcal A}
\newcommand{\E}{\mathcal E}
\newcommand{\Neh}{\mathcal N}
\newcommand{\X}{\mathcal X}
\newcommand{\dd}{\,\mathrm dx}
\newcommand{\one}{\boldsymbol 1}
\DeclareMathOperator{\dist}{dist}
\DeclareMathOperator{\diag}{diag}
\ifdefined\pdfinfoomitdate\pdfinfoomitdate=1\fi
\ifdefined\pdftrailerid\pdftrailerid{}\fi
\ifdefined\pdfsuppressptexinfo\pdfsuppressptexinfo=15\fi
\hypersetup{pdftitle={Least energy normalized nodal standing waves and orbital instability for fractional Schr\"odinger systems with critical Hartree interactions},pdfauthor={Huabo Zhang},pdfcreator={},pdfproducer={}}
\title{Least energy normalized nodal standing waves and orbital instability for fractional Schr\"odinger systems with critical Hartree interactions}
\author{Huabo Zhang\\[3pt]\small School of Mathematics and Statistics, Nantong University\\\small Nantong, Jiangsu, China\\\small Corresponding author: \texttt{lutzhb@163.com}}
\date{}
\begin{document}
\maketitle
\begin{abstract}
We study radial nodal standing waves with two independently prescribed masses for a fractional Schr\"odinger system on $\R^N$ with upper critical Hartree interactions. The global compactness principle for bounded radial Palais–Smale sequences with varying frequencies is established. The decomposition distinguishes critical concentration from loss of mass and gives precise splitting formulas for the positive and negative parts of both components. Among radial nodal standing waves of positive frequencies, the least energy states are precisely the nodal action ground states selected by minimizing a function of the two frequencies. As the interaction strength tends to zero, the least energy admits a uniform first order expansion on compact positive mass rectangles. Its correction is determined by maximizing the Hartree interaction over pairs of decoupled scalar nodal action ground states at the limiting frequencies. In a three dimensional range with a mass supercritical power, a least energy nodal action ground state also exists for small critical coefficients and fractional orders close to one. Its standing wave is orbitally unstable. The energy characterization adapts the scalar action approach of De Coster--Dovetta--Galant--Serra (\emph{Ann. Inst. H. Poincaré Anal. Non Linéaire}, 2026) to a fractional system on the whole space with critical Hartree interactions.
\end{abstract}


\section{Introduction and main results}\label{sec:introduction}
We study the following system of fractional Schr\"odinger equations for complex wave fields $\psi_1,\psi_2:\R\times\R^N\to\mathbb C$:
\begin{equation}\label{eq:evolution}
\left\{\begin{aligned}
\mathrm i\partial_t\psi_1&=(-\Delta)^s\psi_1-\mu_1|\psi_1|^{p-2}\psi_1
-\varepsilon\bigl(\gamma_1 K_\eta*|\psi_1|^h+\beta K_\eta*|\psi_2|^h\bigr)|\psi_1|^{h-2}\psi_1,\\
\mathrm i\partial_t\psi_2&=(-\Delta)^s\psi_2-\mu_2|\psi_2|^{q-2}\psi_2
-\varepsilon\bigl(\gamma_2 K_\eta*|\psi_2|^h+\beta K_\eta*|\psi_1|^h\bigr)|\psi_2|^{h-2}\psi_2.
\end{aligned}\right.
\end{equation}
Here $N\geq2$, $0<s\leq1$, $N>2s$, $0<\eta<\min\{N,4s\}$ and $p,q>2$. The kernel and the critical Hartree exponent are
\[
K_\eta(x)=\frac1{|x|^\eta},\qquad h=\frac{2N-\eta}{N-2s}.
\]
The fractional Laplacian $(-\Delta)^s$ has Fourier symbol $|\xi|^{2s}$, and $*$ denotes convolution in $\R^N$. The coefficients satisfy $\mu_1,\mu_2>0$, $\gamma_1,\gamma_2\geq0$, $\beta>0$ and $\varepsilon\geq0$.

In~\eqref{eq:evolution}, $\mu_j$ controls the power interaction in the $j$th component. The coefficients $\gamma_j$ weight the Hartree self interactions, whereas $\beta$ couples the two components. The parameter $\varepsilon$ scales these nonlocal terms.

In a binary condensate interpretation, $\psi_1$ and $\psi_2$ represent the order parameters of two species or two internal states. Their particle numbers are proportional to $\int_{\R^N}|\psi_j(t,x)|^2\,\mathrm dx$, $j=1,2$, with the proportionality depending on the normalization. The system contains no conversion between components and is invariant under independent phase rotations. The two particle numbers are therefore formally conserved separately; see also~\cite{BJS}.

The norm in $L^2(\R^N)$ is denoted by $\|\cdot\|_2$, and $H^s(\R^N)$ is the $L^2$ Sobolev space. Fix prescribed masses $a,b>0$, and take profiles $(u_1,u_2)=(u,v):\R^N\to\R^2$ with frequencies $\lambda_1,\lambda_2$. Substitution of the ansatz $\psi_j(t,x)=e^{\mathrm i\lambda_jt}u_j(x)$ gives
\begin{equation}\label{eq:system}
\left\{
\begin{aligned}
(-\Delta)^s u+\lambda_1u
 &=\mu_1|u|^{p-2}u
 +\varepsilon\bigl(\gamma_1K_\eta*|u|^h+\beta K_\eta*|v|^h\bigr)|u|^{h-2}u,\\
(-\Delta)^s v+\lambda_2v
 &=\mu_2|v|^{q-2}v
 +\varepsilon\bigl(\gamma_2K_\eta*|v|^h+\beta K_\eta*|u|^h\bigr)|v|^{h-2}v,\\
u,v&\in H^s(\R^N),\qquad \|u\|_2^2=a,\quad \|v\|_2^2=b.
\end{aligned}\right.
\end{equation}
The frequencies $\lambda_1,\lambda_2$ are Lagrange multipliers associated with the two prescribed masses, with the sign convention in~\eqref{eq:system}. In units with $\hbar=1$, the corresponding chemical potentials are $-\lambda_1$ and $-\lambda_2$ for the phase choice above. Sign changes in $u$ and $v$ give a nodal structure in both components. In the condensate picture, such profiles can be interpreted as excited standing waves. Related excited modes in trapped two component condensates are studied in~\cite{KKE}.

Coupled nonlinear Schr\"odinger equations arise in models for interacting Bose gases and nonlinear optics; see \cite{BJS,BZZ}. Fractional quantum mechanics provides a motivation for fractional dispersion \cite{Laskin,Laskin2}. Hartree interactions give a mean field description in which the effective nonlinear potential depends on a spatially distributed density \cite{LiebChoq,MVSguide}.

The Hartree interactions couple both signs of the profiles and the two components. For $0<s<1$, the kinetic energy also couples the opposite signs. The Hardy--Littlewood--Sobolev inequality for the critical interaction involves the endpoint Sobolev exponent $\frac{2Nh}{2N-\eta}=\frac{2N}{N-2s}$, where radial sequences may concentrate; see~\cite{MVScrit,MS}.

Dovetta, Serra and Tilli~\cite{DST} relate action ground states at a fixed frequency to energy ground states at a prescribed mass. For a scalar nonlinear Schr\"odinger equation on a bounded domain, De Coster, Dovetta, Galant and Serra~\cite{DCDGS} relate the masses of nodal action ground states to one sided derivatives of the action level. They obtain normalized nodal solutions and compare action and energy levels.

For a scalar fractional Choquard equation, He, R\u adulescu and Zou~\cite{HRZ} study normalized ground states in several mass regimes. Their equation combines a critical interaction with a pointwise perturbation. Chen, Jin, R\u adulescu and Zhou~\cite{CJRZ} consider an upper critical Choquard equation with a nonlocal perturbation. For a fractional Choquard system, Sun~\cite{Sun} studies solutions with prescribed masses. In the nodal setting, Ghimenti and Van Schaftingen~\cite{GVS} study least action solutions. Ghimenti, Moroz and Van Schaftingen~\cite{GMVS} treat the quadratic Choquard interaction. Cui and Ma~\cite{CM} use symmetry constraints to construct minimal action odd solutions for a Choquard system.

We construct nodal action ground states for small Hartree coupling and select two frequencies to prescribe the masses. In the mass subcritical case, the selected states minimize energy among radial nodal standing waves with positive frequencies. In dimension three, we also treat a mass supercritical power for fractional orders near one and establish orbital instability in the range stated below.

We use the Sobolev critical exponent and the mass critical exponent
\begin{equation}\label{eq:exponents}
2_s^*=\frac{2N}{N-2s},\qquad p_c=2+\frac{4s}{N}.
\end{equation}
For $1\leq t\leq\infty$, $\|\cdot\|_t$ denotes the norm in $L^t(\R^N)$. The radial subspace of $H^s(\R^N)$ is $H^s_{\rm rad}(\R^N)$. The space $H^{-s}$ is the dual of $H^s$ under the $L^2$ pairing. The symbol $\langle\cdot,\cdot\rangle$ denotes the relevant duality pairing. Throughout, set $r_1=p$ and $r_2=q$.

The standing assumptions are
\begin{equation*}\tag{H}\label{hyp:H}
\begin{gathered}
N\geq2,\quad 0<s\leq1,\quad N>2s,\quad
0<\eta<\min\{N,4s\},\quad 2<p,q<2_s^*,\\
\mu_1,\mu_2>0,\quad \gamma_1,\gamma_2\geq0,\quad \beta>0,\quad \varepsilon\geq0.
\end{gathered}
\end{equation*}
The assumptions on $\eta$ give $h>2$. The case $s=1$ is included with the usual Laplacian. For the frequency minimization result we also assume
\begin{equation*}\tag{M}\label{hyp:M}
2<p,q<p_c.
\end{equation*}
For $w\in H^s(\R^N)$, put
$w^+=\max\{w,0\}$ and $w^-=\max\{-w,0\}$. Let
\[
[w]_s=\|(-\Delta)^{\frac s2}w\|_2,\qquad
\|w\|_{s,\ell}^2=[w]_s^2+\ell\|w\|_2^2\quad(\ell>0),
\]
with $[w]_1=\|\nabla w\|_2$. The radial space is
$\X=H^s_{\mathrm{rad}}(\R^N;\R)^2$, and $\X^*$ denotes its dual.
For functions $f,g\in H^s(\R^N)$ define
\begin{equation}\label{eq:D}
D(f,g)=\iint_{\R^N\times\R^N}
\frac{|f(x)|^h|g(y)|^h}{|x-y|^\eta}\,\mathrm dx\,\mathrm dy,
\quad
H(u,v)=\gamma_1D(u,u)+2\beta D(u,v)+\gamma_2D(v,v).
\end{equation}
The action, at $\lambda=(\lambda_1,\lambda_2)\in(0,\infty)^2$, and the energy are
\begin{align}
\A_{\lambda,\varepsilon}(u,v)
&=\frac12\bigl(\|u\|_{s,\lambda_1}^2+\|v\|_{s,\lambda_2}^2\bigr)
-\frac{\mu_1}{p}\|u\|_p^p-\frac{\mu_2}{q}\|v\|_q^q
-\frac{\varepsilon}{2h}H(u,v),\label{eq:action}\\
\E_\varepsilon(u,v)
&=\A_{\lambda,\varepsilon}(u,v)
-\frac12\bigl(\lambda_1\|u\|_2^2+\lambda_2\|v\|_2^2\bigr).
\label{eq:energy}
\end{align}
The four nodal constraints are
\begin{align*}
G_{u,+}(u,v)&=\langle\A_{\lambda,\varepsilon}'(u,v),(u^+,0)\rangle,&
G_{u,-}(u,v)&=\langle\A_{\lambda,\varepsilon}'(u,v),(-u^-,0)\rangle,\\
G_{v,+}(u,v)&=\langle\A_{\lambda,\varepsilon}'(u,v),(0,v^+)\rangle,&
G_{v,-}(u,v)&=\langle\A_{\lambda,\varepsilon}'(u,v),(0,-v^-)\rangle.
\end{align*}
The radial nodal Nehari set defined by the four sign constraints and its level are
\begin{align}
\Neh_{\lambda,\varepsilon}
&=\{(u,v)\in\X:u^+,u^-,v^+,v^-\ne0,
\ G_{u,+}=G_{u,-}=G_{v,+}=G_{v,-}=0\},\label{eq:Nehari}\\
m_\varepsilon(\lambda)&=\inf_{\Neh_{\lambda,\varepsilon}}\A_{\lambda,\varepsilon}.
\label{eq:level}
\end{align}
A radial nodal action ground state is a full weak solution whose two components change sign and whose action is minimal among such radial solutions at the same frequencies.

At fixed positive frequencies, we minimize the action on the radial nodal Nehari set.

\begin{samepage}
\begin{theorem}\label{thm:fixed}
Assume~\eqref{hyp:H} and fix a compact rectangle $K\Subset(0,\infty)^2$. There is $\varepsilon_K>0$ such that the infimum $m_\varepsilon(\lambda)$ is positive and attained for $\lambda\in K$ and $0\leq\varepsilon<\varepsilon_K$. Every minimizer is a full weak solution of the first two equations in~\eqref{eq:system}, and
\[
m_\varepsilon(\lambda)=\min\{\A_{\lambda,\varepsilon}(u,v):
(u,v)\hbox{ is a radial solution with }u^\pm,v^\pm\ne0\}.
\]
\end{theorem}
\end{samepage}

\begin{introcorollary}\label{cor:fixed-compactness}
Use the rectangle $K$ and the number $\varepsilon_K$ from Theorem~\ref{thm:fixed}. Suppose that $(\lambda_n,\varepsilon_n)\to(\lambda,\varepsilon)$, with $\lambda_n,\lambda\in K$ and $0\leq\varepsilon_n,\varepsilon<\varepsilon_K$. A sequence of minimizers at these parameters has a subsequence converging strongly in $H^s(\R^N)^2$ to a minimizer at $(\lambda,\varepsilon)$. The level $m_\varepsilon(\lambda)$ is continuous in $(\lambda,\varepsilon)$. For each fixed $\varepsilon$, it is Lipschitz in $\lambda$ on a neighborhood of each point of $K$.
\end{introcorollary}

To describe the limiting frequencies, define $d_{r,\mu}(\ell)$ as the radial scalar nodal Nehari minimum of
\[
I_{r,\mu,\ell}(w)=\frac12\|w\|_{s,\ell}^2-\frac\mu r\|w\|_r^r,
\quad 2<r<2_s^*,\quad \mu,\ell>0.
\]
The two scalar constraints are $\langle I_{r,\mu,\ell}'(w),w^+\rangle=0$ and $\langle I_{r,\mu,\ell}'(w),-w^-\rangle=0$, with both parts nonzero. The minimum is positive and attained, as proved below. Set
\begin{equation}\label{eq:sigma}
d_1=d_{p,\mu_1}(1),\quad d_2=d_{q,\mu_2}(1),\qquad
\sigma_1=\frac{2}{p-2}-\frac{N}{2s},\quad
\sigma_2=\frac{2}{q-2}-\frac{N}{2s}.
\end{equation}
When $\sigma_1\sigma_2\ne0$, let $\lambda^0=(\lambda_1^0,\lambda_2^0)$ denote the decoupled frequencies associated with $a,b>0$, where
\begin{equation}\label{eq:lambda0}
\lambda_1^0=\left(\frac{a}{2(1+\sigma_1)d_1}\right)^{\frac1{\sigma_1}},\qquad
\lambda_2^0=\left(\frac{b}{2(1+\sigma_2)d_2}\right)^{\frac1{\sigma_2}}.
\end{equation}

For fixed $a,b>0$, define $\mathcal K_{a,b}^{\rm nod}(\varepsilon)$ as follows. A pair $U=(u,v)\in\X$ belongs to this set if and only if its masses are $a,b$, its sign parts satisfy $u^\pm,v^\pm\ne0$, and it solves the stationary equations for some $\lambda\in(0,\infty)^2$. The associated energy level is
\[
e_\varepsilon^{\rm nod}(a,b)=\inf_{U\in\mathcal K_{a,b}^{\rm nod}(\varepsilon)}\E_\varepsilon(U).
\]

Prescribed masses enter through a minimization in the two frequencies. In the mass subcritical range, the selected states also minimize the energy among radial nodal standing waves at positive frequencies.

Fix $0<a_-\leq a_+<\infty$ and $0<b_-\leq b_+<\infty$, and set
\[
\mathcal M=[a_-,a_+]\times[b_-,b_+].
\]
For $a,b>0$ and $\lambda=(\lambda_1,\lambda_2)\in(0,\infty)^2$, define the frequency function
\begin{equation}\label{eq:F}
F_{\varepsilon,a,b}(\lambda)=m_\varepsilon(\lambda)-\frac12(a\lambda_1+b\lambda_2).
\end{equation}

\begin{theorem}\label{thm:mass}
Suppose that~\eqref{hyp:H} and~\eqref{hyp:M} hold, and let $\mathcal M$ be the positive mass rectangle above. A compact frequency rectangle $K\Subset(0,\infty)^2$ and a threshold $\varepsilon_{\mathcal M}>0$ can be chosen independently of the masses. For each $(a,b)\in\mathcal M$ and $0\leq\varepsilon<\varepsilon_{\mathcal M}$, the frequency function $F_{\varepsilon,a,b}$ attains its minimum on $K$. The least energy $e_\varepsilon^{\rm nod}(a,b)$ is also attained. A pair in $\mathcal K_{a,b}^{\rm nod}(\varepsilon)$ has least energy if and only if it is a radial nodal action ground state at a frequency minimizing $F_{\varepsilon,a,b}$ on $K$. Every radial nodal action ground state at such a minimizing frequency has masses $(a,b)$.
\end{theorem}

As the Hartree coefficient tends to zero, the selected frequencies and profiles approach those of the decoupled problem.
\begin{introcorollary}\label{cor:mass-asymptotic}
Under the assumptions of Theorem~\ref{thm:mass}, let $\lambda_\varepsilon$ be any minimizer of $F_{\varepsilon,a,b}$ on $K$. As $\varepsilon\downarrow0$, the frequencies converge to $\lambda^0$ in~\eqref{eq:lambda0} uniformly for $(a,b)\in\mathcal M$ and over all selected frequencies.
For fixed $(a,b)$ and every sequence $\varepsilon_n\downarrow0$, any sequence of associated action ground states at minimizing frequencies has a strongly convergent subsequence in $H^s(\R^N)^2$. Its limit consists of scalar radial nodal action ground states at frequencies $(\lambda_1^0,\lambda_2^0)$.
\end{introcorollary}

\begin{theorem}\label{thm:mass-supercritical}
Fix $N=3$, $3<p,q<6$ and a compact positive mass rectangle $\mathcal M$. There exists $s_*(p,q)\in(3/4,1)$ such that the following holds whenever $s\in(s_*,1)$,
\[
2s<\eta<\min\{3,6s-3\},\qquad
p,q\ne2+\frac{4s}{3},\qquad
\max\{p,q\}>2+\frac{4s}{3}.
\]
Assume also~\eqref{hyp:H}. For each such $s$ and $\eta$, there exists $\varepsilon_{\mathcal M}>0$ such that, for every $(a,b)\in\mathcal M$ and $0\leq\varepsilon<\varepsilon_{\mathcal M}$, a radial nodal action ground state with positive frequencies and masses $(a,b)$ attains $e_\varepsilon^{\rm nod}(a,b)$. Its standing wave is orbitally unstable in the sense of Theorem~\ref{thm:unconditional}.
\end{theorem}

Let $\mathcal G_{r,\mu}(\ell)$ denote the set of scalar radial nodal action minimizers at frequency $\ell$. Define
\begin{equation}\label{eq:groundset}
\mathcal G_0(\lambda)=\mathcal G_{p,\mu_1}(\lambda_1)
\times\mathcal G_{q,\mu_2}(\lambda_2),\qquad
\mathcal C(\lambda)=\max_{U\in\mathcal G_0(\lambda)}H(U).
\end{equation}
\begin{theorem}\label{thm:quantitative}
Assume~\eqref{hyp:H} and fix a compact frequency rectangle $K\Subset(0,\infty)^2$. For every $\lambda\in K$, the maximum in~\eqref{eq:groundset} is attained. The function $\mathcal C$ is positive and continuous, and
\begin{equation}\label{eq:firstorderaction}
m_\varepsilon(\lambda)=m_0(\lambda)
-\frac{\varepsilon}{2h}\mathcal C(\lambda)+o_K(\varepsilon)
\qquad(\varepsilon\downarrow0),
\end{equation}
where the remainder divided by $\varepsilon$ tends to zero uniformly for $\lambda\in K$. Suppose that $\lambda_\varepsilon\to\lambda$ in $K$ as $\varepsilon\downarrow0$. Every strong limit $U_0$ in $\X$ of the corresponding action minimizers belongs to $\mathcal G_0(\lambda)$ and satisfies $H(U_0)=\mathcal C(\lambda)$.

\end{theorem}

\begin{introcorollary}\label{cor:energy-expansion}
Assume~\eqref{hyp:H} and~\eqref{hyp:M}, and let $\lambda_\varepsilon$ be a minimizing frequency as in Corollary~\ref{cor:mass-asymptotic}. The least stationary energy has the expansion
\begin{equation}\label{eq:firstorderenergy}
\begin{split}
e_\varepsilon^{\rm nod}(a,b)
={}&-\frac{\sigma_1}{2(1+\sigma_1)}a\lambda_1^0
-\frac{\sigma_2}{2(1+\sigma_2)}b\lambda_2^0\\
&-\frac{\varepsilon}{2h}\mathcal C(\lambda^0)+o(\varepsilon),
\end{split}
\end{equation}
uniformly for $(a,b)\in\mathcal M$ and over the selected frequencies. Fix $(a,b)$ and let $\varepsilon\downarrow0$. Every strong limit in $\X$ of the corresponding normalized states maximizes the Hartree interaction $H$ over $\mathcal G_0(\lambda^0)$.
\end{introcorollary}

For equal exponents $p=q$, a scaling argument also gives prescribed mass solutions when the critical coefficients are fixed and the masses are small.

\begin{theorem}\label{thm:fixedcoeff}
Assume~\eqref{hyp:H}, let $p=q=r\in(2,p_c)$, and consider~\eqref{eq:system} with $\varepsilon=1$. For every $\delta\in(0,\frac12)$, there exists $m_\delta>0$ such that, whenever
\begin{equation}\label{eq:smallmasscone}
0<a+b<m_\delta,\qquad \delta\leq\frac{a}{a+b}\leq1-\delta,
\end{equation}
there is a radial nodal action ground state with masses $(a,b)$ and positive frequencies. It has least energy among all radial nodal standing waves with these masses and positive frequencies.
\end{theorem}

The next consequence characterizes all such least energy states through the frequency function in~\eqref{eq:F}.
\begin{introcorollary}\label{cor:fixedcoeffcharacterization}
Under the conditions of Theorem~\ref{thm:fixedcoeff}, take $\delta$ and $(a,b)$ as in~\eqref{eq:smallmasscone}. Set
\[
\sigma=\frac{2}{r-2}-\frac{N}{2s}>0,\qquad \rho=(a+b)^{1/\sigma}.
\]
There is a compact rectangle $K_\delta\Subset(0,\infty)^2$ independent of the sufficiently small masses. With $\rho K_\delta=\{\rho\lambda:\lambda\in K_\delta\}$, the energy satisfies
\begin{equation}\label{eq:fixedcoeffenergyvalue}
e_1^{\rm nod}(a,b)=\min_{\omega\in\rho K_\delta}F_{1,a,b}(\omega)<0.
\end{equation}
A pair in $\mathcal K_{a,b}^{\rm nod}(1)$ has least energy if and only if it minimizes the action at a frequency $\omega$ minimizing $F_{1,a,b}$ on $\rho K_\delta$. Every action minimizer at a minimizing frequency has masses $(a,b)$.
\end{introcorollary}

For the instability result, we assume
\begin{equation*}\tag{U}\label{hyp:U}
\begin{gathered}
N=3,\qquad \frac34<s\leq1,\qquad
2s<\eta<\min\{3,6s-3\},\\
3<p,q<\frac6{3-2s},\qquad
\max\{p,q\}>2+\frac{4s}{3}.
\end{gathered}
\end{equation*}
\begin{theorem}\label{thm:unconditional}
Assume~\eqref{hyp:H} and~\eqref{hyp:U}. For every compact frequency rectangle $K\Subset(0,\infty)^2$, there is $0<\varepsilon_K^{\rm inst}\leq\varepsilon_K$. Let $\lambda\in K$, $0\leq\varepsilon<\varepsilon_K^{\rm inst}$, and let $U=(u,v)$ be a radial nodal action minimizer from Theorem~\ref{thm:fixed}. The corresponding standing wave is unstable relative to its full orbit under phases and translations
\[
\mathcal O(U)=\{(e^{\mathrm i\theta_1}u(\cdot-y),e^{\mathrm i\theta_2}v(\cdot-y)):
\theta_1,\theta_2\in\R,\ y\in\R^3\},
\]
with distance measured in $H^s(\R^3;\mathbb C)^2$. Radial solutions provide the instability sequence.

More precisely, there are $\delta_U>0$ and radial initial data $Z_n\to U$ in $H^s(\R^3;\mathbb C)^2$ with
\[
\|(Z_n)_1\|_2^2=\|u\|_2^2,\qquad
\|(Z_n)_2\|_2^2=\|v\|_2^2.
\]
For each corresponding solution $\Psi^{(n)}$ with initial data $Z_n$, there is a positive time $t_n$ in its existence interval such that
\begin{equation}\label{eq:unconditionalescape}
\inf_{\substack{\theta_1,\theta_2\in\R\\y\in\R^3}}
\bigl\|\Psi^{(n)}(t_n)-(e^{\mathrm i\theta_1}u(\cdot-y),e^{\mathrm i\theta_2}v(\cdot-y))\bigr\|_{H^s\times H^s}
\geq\delta_U.
\end{equation}
The escape statement applies throughout~\eqref{hyp:U} and precludes stability of any full space flow for short times extending the radial flow of Theorem~\ref{thm:lwp}.
\end{theorem}

The next result describes concentration and loss of mass in bounded Palais--Smale sequences.

Put $P=2_s^*$ and $\dot\X=\dot H^s_{\rm rad}(\R^N;\R)^2$, where $\dot H^s$ is the completion of $C_c^\infty(\R^N)$ in $[\cdot]_s$. For $W=(W_1,W_2)\in\dot\X$ set
\begin{equation}\label{eq:limitingaction}
 \mathcal D_\rho W(x)=\rho^{(N-2s)/2}W(\rho x),\qquad
 \mathcal J_\varepsilon(W)=\frac12\sum_{j=1}^2[W_j]_s^2
                                  -\frac{\varepsilon}{2h}H(W).
\end{equation}
We call a nonzero critical point of $\mathcal J_\varepsilon$ a critical profile. One of its components may vanish. For the next result we allow $\lambda\in\R^2$ and write
\[
 \A_{\lambda,\varepsilon}(U)=\E_\varepsilon(U)+\frac12\sum_{j=1}^2\lambda_j\|u_j\|_2^2,\qquad
 \mathcal P_\varepsilon(U)=\sum_{j=1}^2
 \left([u_j]_s^2-\frac{N(r_j-2)}{2sr_j}\mu_j\|u_j\|_{r_j}^{r_j}\right)-\varepsilon H(U).
\]
By Lemma~\ref{lem:globalpohozaev}, $\mathcal P_\varepsilon(U)=0$ for stationary solutions.

\begin{theorem}\label{thm:global}
Assume~\eqref{hyp:H}. Let $U_n=(u_{1,n},u_{2,n})$ be bounded in $\X$ and suppose that
\begin{equation}\label{eq:globalPS}
 \lambda_n\to\lambda\in\R^2,\qquad
 \varepsilon_n\to\varepsilon\geq0,\qquad
 \|\A'_{\lambda_n,\varepsilon_n}(U_n)|_{\X}\|_{\X^*}\to0 .
\end{equation}
After passage to a subsequence, $U_n\rightharpoonup U$ in $\X$, where $U=(u_1,u_2)$ solves the first two equations in~\eqref{eq:system} at $(\lambda,\varepsilon)$. There are finitely many critical profiles $W^1,\ldots,W^L$, possibly none, and numbers $\rho_{\ell,n}\to\infty$ such that
\[
 \left|\log\frac{\rho_{\ell,n}}{\rho_{k,n}}\right|\to\infty\quad(\ell\ne k),\qquad
 U_n=U+\sum_{\ell=1}^L B_n^\ell+R_n .
\]
Here $B_n^\ell\in\X$ are supported on disjoint annuli shrinking to the origin and
\[
 \|B_n^\ell-\mathcal D_{\rho_{\ell,n}}W^\ell\|_{\dot\X}+\|B_n^\ell\|_2\to0 .
\]
When $\varepsilon=0$ there are no critical profiles. The following assertions hold.
\begin{enumerate}
\item The remainder satisfies $R_n\to0$ in $(L^t)^2$ for $2<t\leq P$ and
$((-\Delta)^s+\lambda_j)R_{j,n}\to0$ in $H^{-s}$ for $j=1,2$. There are numbers $\nu_{j,\sigma}=\lim_n\|R_{j,n}^\sigma\|_2^2$ such that for all $j,k\in\{1,2\}$ and $\sigma,\tau\in\{+,-\}$,
\begin{align}
 \|u_{j,n}^\sigma\|_2^2
 &=\|u_j^\sigma\|_2^2+\nu_{j,\sigma}+o(1),\label{eq:signedmasses}\\
 \|u_{j,n}^\sigma\|_P^P
 &=\|u_j^\sigma\|_P^P+\sum_{\ell=1}^L\|(W_j^\ell)^\sigma\|_P^P+o(1),\label{eq:signedcritical}\\
 D(u_{j,n}^\sigma,u_{k,n}^\tau)
 &=D(u_j^\sigma,u_k^\tau)+\sum_{\ell=1}^L
 D((W_j^\ell)^\sigma,(W_k^\ell)^\tau)+o(1).\label{eq:signedhartree}
\end{align}
Put $\nu_j=\nu_{j,+}+\nu_{j,-}$. If $\lambda_j>0$, then $\nu_j=0$. If $\lambda_j<0$, then $\nu_{j,+}=\nu_{j,-}=\nu_j/2$.
\item With $\lambda_j^-=\max\{-\lambda_j,0\}$, we have
\begin{align}
 [u_{j,n}]_s^2
 &= [u_j]_s^2+\sum_{\ell=1}^L[W_j^\ell]_s^2+\lambda_j^-\nu_j+o(1),\label{eq:kineticdefect}\\
 \A_{\lambda_n,\varepsilon_n}(U_n)
 &=\A_{\lambda,\varepsilon}(U)+\sum_{\ell=1}^L\mathcal J_\varepsilon(W^\ell)+o(1),\label{eq:actiondefect}\\
 \E_{\varepsilon_n}(U_n)
 &=\E_\varepsilon(U)+\sum_{\ell=1}^L\mathcal J_\varepsilon(W^\ell)
        +\frac12\sum_{j=1}^2\lambda_j^-\nu_j+o(1).\label{eq:energydefect}
\end{align}
For $\varepsilon>0$, each critical profile has action at least $c_\varepsilon^{\rm crit}>0$ given in~\eqref{eq:bubblecost}. The convergence to $U$ is strong in $\X$ if and only if $L=0$ and $\nu_1=\nu_2=0$.
\item If $\lambda\in[0,\infty)^2$ or $\mathcal P_{\varepsilon_n}(U_n)\to0$, then $\lambda_j\nu_j=0$ for both components and
\begin{align}
 \E_{\varepsilon_n}(U_n)
 &=\E_\varepsilon(U)+\sum_{\ell=1}^L\mathcal J_\varepsilon(W^\ell)+o(1),\label{eq:energyprofiles}\\
 \left\|U_n-U-\sum_{\ell=1}^L\mathcal D_{\rho_{\ell,n}}W^\ell\right\|_{\dot\X}&\to0,\label{eq:stronghomogeneous}\\
 [u_{j,n}^\sigma]_s^2
 &=[u_j^\sigma]_s^2+\sum_{\ell=1}^L[(W_j^\ell)^\sigma]_s^2+o(1).\label{eq:signedkinetic}
\end{align}
\end{enumerate}
\end{theorem}

This paper is organized as follows. In Section~\ref{sec:preliminaries},
we collect the preliminary estimates. In Section~\ref{sec:global},
we establish a global compactness result for the critical Hartree
interaction. In Section~\ref{sec:fixed}, we study nodal action
minimization at fixed frequencies. In Section~\ref{sec:mass}, we
select the frequencies to obtain solutions with prescribed masses
and establish their global least energy characterization.
Section~\ref{sec:supercritical} treats prescribed masses when a
power is mass supercritical. In Section~\ref{sec:quantitative}, we
derive quantitative estimates for the weak coupling limit.
Section~\ref{sec:fixedcoeff} addresses fixed critical coefficients
and small comparable masses. In Section~\ref{sec:evolutiontheory},
we develop the associated evolution theory in the radial energy
space. Finally, Section~\ref{sec:stability} is devoted to
linearization and orbital instability.
\section{Preliminaries}\label{sec:preliminaries}
The norm on $\X$ is
$\|(u,v)\|_{\X}^2=[u]_s^2+\|u\|_2^2+[v]_s^2+\|v\|_2^2$.
We also use this norm on the full, nonradial product space. Constants on a fixed rectangle of positive frequencies may depend on $K$ and the fixed data in~\eqref{hyp:H}. They are independent of $\varepsilon$ in a sufficiently small interval.

For measurable functions $f,g$ define
\[
B_\eta(f,g)=\iint_{\R^N\times\R^N}\frac{f(x)g(y)}{|x-y|^\eta}\,\mathrm dx\,\mathrm dy
\]
whenever the integral is well defined. Let $t_\eta=\frac{2N}{2N-\eta}$. Then $ht_\eta=2_s^*$. The inequality of Hardy, Littlewood and Sobolev and the fractional Sobolev inequality give
\begin{equation}\label{eq:HLS}
|B_\eta(f,g)|\leq C\|f\|_{t_\eta}\|g\|_{t_\eta},\qquad
D(u,v)\leq C\|u\|_{2_s^*}^h\|v\|_{2_s^*}^h
\leq C[u]_s^h[v]_s^h.
\end{equation}
We use the Sobolev and HLS inequalities in~\cite{DNPV,LiebLoss}.

Define the nonlinear map with two components $T$ by
\begin{align*}
T_1(u,v)&=\bigl(\gamma_1K_\eta*|u|^h+\beta K_\eta*|v|^h\bigr)|u|^{h-2}u,\\
T_2(u,v)&=\bigl(\gamma_2K_\eta*|v|^h+\beta K_\eta*|u|^h\bigr)|v|^{h-2}v.
\end{align*}
In particular $\frac{H'(z)}{2h}=T(z)$, where $z=(u,v)$ and the equality is interpreted in the dual space.

\begin{lemma}\label{lem:lipschitz}
The action is twice continuously differentiable over the real scalars on $H^s(\R^N)^2$. Its first derivative is Lipschitz on bounded sets. More precisely, for every $R>0$,
\begin{equation}\label{eq:criticalLipschitz}
\|T(z)-T(\widetilde z)\|_{(H^s\times H^s)^*}
\leq C R^{2h-2}\|z-\widetilde z\|_{H^s\times H^s}
\end{equation}
if $\|z\|_{H^s\times H^s},\|\widetilde z\|_{H^s\times H^s}\leq R$.
\end{lemma}
\begin{proof}
For $f,\widetilde f,g,\widetilde g,\varphi\in L^{2_s^*}$, the pointwise power estimates and H\"older's inequality imply
\begin{align}
\||f|^h-|\widetilde f|^h\|_{t_\eta}
&\leq C(\|f\|_{2_s^*}+\|\widetilde f\|_{2_s^*})^{h-1}\|f-\widetilde f\|_{2_s^*},\label{eq:power1}\\
\||g|^{h-2}g\varphi\|_{t_\eta}
&\leq\|g\|_{2_s^*}^{h-1}\|\varphi\|_{2_s^*},\label{eq:power2}\\
\|(|g|^{h-2}g-|\widetilde g|^{h-2}\widetilde g)\varphi\|_{t_\eta}
&\leq C(\|g\|_{2_s^*}+\|\widetilde g\|_{2_s^*})^{h-2}
\|g-\widetilde g\|_{2_s^*}\|\varphi\|_{2_s^*}.
\label{eq:power3}
\end{align}
Since $h>2$, we can decompose a typical difference as
\begin{align*}
&B_\eta(|f|^h,|g|^{h-2}g\varphi)
-B_\eta(|\widetilde f|^h,|\widetilde g|^{h-2}\widetilde g\varphi)\\
&\quad=B_\eta(|f|^h-|\widetilde f|^h,|g|^{h-2}g\varphi)
+B_\eta(|\widetilde f|^h,(|g|^{h-2}g-|\widetilde g|^{h-2}\widetilde g)\varphi).
\end{align*}
Applying~\eqref{eq:HLS}-\eqref{eq:power3} bounds this by
\[
C R^{2h-2}\bigl(\|f-\widetilde f\|_{H^s}+\|g-\widetilde g\|_{H^s}\bigr)\|\varphi\|_{H^s}.
\]
For $T_1$, the pairs $(f,g)$ are $(u,u)$ and $(v,u)$; for $T_2$, they are $(v,v)$ and $(u,v)$. Adding the four estimates proves~\eqref{eq:criticalLipschitz}. The same estimates justify differentiation of the double integrals, first on smooth functions and then by density.

For the power term of exponent $p$, one has
\[
\||u|^{p-2}u-|\widetilde u|^{p-2}\widetilde u\|_{\frac p{p-1}}
\leq C(\|u\|_p+\|\widetilde u\|_p)^{p-2}\|u-\widetilde u\|_p.
\]
The corresponding inequality with $q$ treats the second component. The Sobolev embeddings and the bounded linear quadratic derivative prove the Lipschitz assertion. For the second derivative, the forms arising from the power terms have coefficient $(r_j-1)\mu_j|u_j|^{r_j-2}$, continuous in $L^{r_j/(r_j-2)}$. The Hartree forms are finite sums of
\[
B_\eta(|f|^h,|g|^{h-2}ab),\qquad
B_\eta(|f|^{h-2}fa,|g|^{h-2}gb).
\]
H\"older's inequality with $ht_\eta=2_s^*$ bounds both factors in $L^{t_\eta}$. Continuity of the power maps, including the powers $r_j-2>0$ and $h-2>0$, gives continuity of these bilinear forms in operator norm on $H^s\times H^s$. Differentiating first on smooth functions and then using these bounds proves the $C^2$ assertion.
\end{proof}

Let $\mathfrak a_s(f,g)$ be the bilinear form associated with $[\cdot]_s^2$. For $0<s<1$,
\[
\mathfrak a_s(f,g)=\frac{c_{N,s}}2\iint_{\R^N\times\R^N}
\frac{(f(x)-f(y))(g(x)-g(y))}{|x-y|^{N+2s}}\,\mathrm dx\,\mathrm dy,
\]
where $c_{N,s}>0$ is the standard fractional Laplacian constant. For $s=1$ it is $\int_{\R^N}\nabla f\cdot\nabla g\,\mathrm dx$. Define
\begin{equation}\label{eq:opposite}
C_u=-\mathfrak a_s(u^+,u^-),\qquad C_v=-\mathfrak a_s(v^+,v^-).
\end{equation}
For $0<s<1$ and both signs nonzero,
\begin{equation}\label{eq:crosspositive}
C_u=c_{N,s}\iint_{\R^N\times\R^N}\frac{u^+(x)u^-(y)}{|x-y|^{N+2s}}\,\mathrm dx\,\mathrm dy>0.
\end{equation}
For $s=1$, $C_u=C_v=0$. In both cases
\begin{equation}\label{eq:kineticsplit}
\|u\|_{s,\lambda_1}^2
=\|u^+\|_{s,\lambda_1}^2+\|u^-\|_{s,\lambda_1}^2+2C_u,
\end{equation}
and the formula for $v$ has $\lambda_2$ and $C_v$.

For $\sigma\in\{+,-\}$, set
\begin{align*}
A_{u,\sigma}&=\|u^\sigma\|_{s,\lambda_1}^2,&
B_{u,\sigma}&=\mu_1\|u^\sigma\|_p^p,\\
A_{v,\sigma}&=\|v^\sigma\|_{s,\lambda_2}^2,&
B_{v,\sigma}&=\mu_2\|v^\sigma\|_q^q.
\end{align*}
The exact nodal constraints are
\begin{align}
G_{u,\sigma}
&=A_{u,\sigma}+C_u-B_{u,\sigma}
-\varepsilon\{\gamma_1D(u^\sigma,u)+\beta D(u^\sigma,v)\},\label{eq:Gu}\\
G_{v,\sigma}
&=A_{v,\sigma}+C_v-B_{v,\sigma}
-\varepsilon\{\gamma_2D(v^\sigma,v)+\beta D(v^\sigma,u)\}.
\label{eq:Gv}
\end{align}
The sign maps are continuous on $H^s$ for $0<s\leq1$. To see this for $s<1$, take a sequence $w_n\to w$ in $H^s$. From each subsequence choose a further one with $\sum_n\|w_n-w\|_{H^s}<\infty$ and $w_n\to w$ almost everywhere. Put
\[
 d_s f(x,y)=\frac{f(x)-f(y)}{|x-y|^{N/2+s}}.
\]
Then $|d_s(w_n^\pm)|\leq |d_s w|+\sum_k|d_s(w_k-w)|$, with the right hand side in $L^2(\R^N\times\R^N)$. Dominated convergence gives convergence of the seminorm of the difference. The $L^2$ convergence follows from the pointwise truncation inequality. For $s=1$ use $\nabla w_n^+=\mathbf 1_{\{w_n>0\}}\nabla w_n$ and $\nabla w=0$ almost everywhere on $\{w=0\}$. The negative part follows by replacing $w_n$ by $-w_n$. The subsequence criterion gives continuity for the original sequence. Consequently the maps in~\eqref{eq:Gu}-\eqref{eq:Gv} are continuous.

Write $Q_\lambda(u,v)=\|u\|_{s,\lambda_1}^2+\|v\|_{s,\lambda_2}^2$.
Summing the four constraints gives, on $\Neh_{\lambda,\varepsilon}$,
\begin{equation}\label{eq:totalN}
Q_\lambda=\mu_1\|u\|_p^p+\mu_2\|v\|_q^q+\varepsilon H(u,v).
\end{equation}
Consequently
\begin{equation}\label{eq:coercive}
\begin{split}
\A_{\lambda,\varepsilon}
&=\left(\frac12-\frac1p\right)\mu_1\|u\|_p^p
+\left(\frac12-\frac1q\right)\mu_2\|v\|_q^q
+\varepsilon\frac{h-1}{2h}H(u,v)\\
&\geq k Q_\lambda,
\qquad k=\min\left\{\frac12-\frac1p,\frac12-\frac1q,\frac{h-1}{2h}\right\}>0.
\end{split}
\end{equation}

\begin{lemma}\label{lem:bounds}
For fixed $K\Subset(0,\infty)^2$, there are $L_0<\infty$ and $\varepsilon_0>0$ such that $\Neh_{\lambda,\varepsilon}$ is nonempty and $m_\varepsilon(\lambda)\leq L_0$ for $\lambda\in K$, $0\leq\varepsilon\leq\varepsilon_0$.
Fix $L>L_0+1$. After decreasing $\varepsilon_0$, there are $c,C>0$ such that every point of $\Neh_{\lambda,\varepsilon}$ with action at most $L$ satisfies
\begin{equation}\label{eq:bounds}
c\leq A_{u,\sigma},A_{v,\sigma},B_{u,\sigma},B_{v,\sigma}\leq C,
\qquad 0\leq C_u,C_v\leq C.
\end{equation}
All double integrals between its sign parts are bounded by $C$.
\end{lemma}
\begin{proof}
Choose fixed compactly supported smooth radial $f,g$ with both signs nonzero. For their sign components write
\[
\begin{aligned}
A_1&=\|f^+\|_{s,\lambda_1}^2,& A_2&=\|f^-\|_{s,\lambda_1}^2,
& B_1&=\mu_1\|f^+\|_p^p,& B_2&=\mu_1\|f^-\|_p^p,\\
A_3&=\|g^+\|_{s,\lambda_2}^2,& A_4&=\|g^-\|_{s,\lambda_2}^2,
& B_3&=\mu_2\|g^+\|_q^q,& B_4&=\mu_2\|g^-\|_q^q.
\end{aligned}
\]
Set $C_f=-\mathfrak a_s(f^+,f^-)$ and $C_g=-\mathfrak a_s(g^+,g^-)$. At $\varepsilon=0$, after setting the squared amplitudes equal to $x_1,\ldots,x_4$, the action becomes
\begin{equation}\label{eq:uncoupledfiber}
\begin{aligned}
j_{f,g}(x)={}&\frac12(A_1x_1+A_2x_2+A_3x_3+A_4x_4)
+C_f\sqrt{x_1x_2}+C_g\sqrt{x_3x_4}\\
&-\frac{B_1x_1^{p/2}+B_2x_2^{p/2}}{p}
-\frac{B_3x_3^{q/2}+B_4x_4^{q/2}}{q}.
\end{aligned}
\end{equation}
The geometric mean terms are concave. Since $p,q>2$, the negative terms involving powers of $x_i$ are strictly concave. The expression tends to $-\infty$ as $|x|\to\infty$. Its maximum is interior: adding a missing amplitude $t>0$ produces a positive linear term if its opposite sign is present and $s<1$; if that term is absent, the positive quadratic term dominates the power terms of order $t^p$ or $t^q$. The maximum is therefore unique and has a negative definite Hessian. At its maximum $x^0$ the strict negative Hessian gives
\[
\det D_x^2j_{f,g}(x^0)\ne0,\qquad x_i^0>0\quad(1\leq i\leq4).
\]
The implicit function theorem gives positive amplitudes for small $\varepsilon$. Compactness of $K$ makes the parameter interval and action bound uniform.

For the sublevel estimate,~\eqref{eq:coercive} gives $Q_\lambda\leq M=\frac Lk$. The HLS and Sobolev inequalities imply
\begin{align*}
D(u^\sigma,u)&\leq C A_{u,\sigma}^{\frac h2}Q_\lambda^{\frac h2},\\
D(u^\sigma,v)&\leq C A_{u,\sigma}^{\frac h2}Q_\lambda^{\frac h2}.
\end{align*}
Since $h>2$ and $A_{u,\sigma}\leq Q_\lambda$,
\begin{equation}\label{eq:signabsorb}
\varepsilon\{\gamma_1D(u^\sigma,u)+\beta D(u^\sigma,v)\}
\leq C\varepsilon M^{h-1}A_{u,\sigma}.
\end{equation}
The same bound holds with $u$ and $v$ interchanged. Choose $\varepsilon_0$ so that $C\varepsilon_0M^{h-1}\leq\frac12$. Equations~\eqref{eq:Gu}--\eqref{eq:Gv} and the Sobolev embeddings give
\[
\frac12A_{u,\sigma}\leq B_{u,\sigma}\leq C A_{u,\sigma}^{p/2},
\qquad
\frac12A_{v,\sigma}\leq B_{v,\sigma}\leq C A_{v,\sigma}^{q/2}.
\]
Since $p,q>2$, all four quantities have positive uniform lower bounds. The upper bounds follow from $Q_\lambda\leq M$, the embeddings, and~\eqref{eq:kineticsplit}. Applying~\eqref{eq:HLS} to each pair of sign parts proves the last assertion.
\end{proof}

For $1<r<\infty$ and $t\geq0$, let $W^{t,r}$ be the Bessel potential space with norm $\|(1-\Delta)^{t/2}f\|_r$.

\begin{lemma}\label{lem:stationregular}
Under~\eqref{hyp:H}, every stationary solution $(u,v)\in H^s(\R^N;\R)^2$ at real frequencies belongs to $W^{2s,r}(\R^N)^2$ for every finite $r\geq2$. Both components are bounded, continuous, vanish at infinity and belong to $H^{1+s}(\R^N)$.
\end{lemma}
\begin{proof}
Write $u_1=u$, $u_2=v$ and $\{j,k\}=\{1,2\}$. Put
\[
 P_j=K_\eta*(\gamma_j|u_j|^h+\beta|u_k|^h),\qquad
 V_j=1-\lambda_j+\mu_j|u_j|^{r_j-2}+\varepsilon P_j|u_j|^{h-2}.
\]
The equation takes the form $((-\Delta)^s+1)u_j=V_ju_j$. HLS inequality gives $P_j\in L^{2N/\eta}$. Since
\[
 \frac{\eta}{2N}+\frac{h-2}{P}=\frac{2s}{N},
\]
the critical potential belongs to $L^{N/(2s)}$. The potential from the power term belongs to $L^\infty+L^{N/(2s)}$ by splitting at $|u_j|=1$ and using $2<r_j<P$.

The integrability bootstrap uses a truncated test. Suppose that $u_j\in L^m$ for some $m\geq2$ and put
\[
\phi_L(t)=t\min\{|t|,L\}^{m-2},\qquad
 g_L(t)=t\min\{|t|,L\}^{m/2-1}.
\]
Both functions are Lipschitz for fixed $L$ and vanish at zero. Hence $\phi_L(u_j),g_L(u_j)\in H^s$. For all real $a,b$, the Cauchy and Schwarz inequality and the derivatives of the two truncations give
\[
(a-b)(\phi_L(a)-\phi_L(b))
\geq\frac{4(m-1)}{m^2}|g_L(a)-g_L(b)|^2.
\]
The same inequality for weak derivatives applies when $s=1$. Split $V_j=V_{j,\mathrm b}+V_{j,\mathrm{small}}$, where $V_{j,\mathrm b}\in L^\infty$ and $\|V_{j,\mathrm{small}}\|_{N/(2s)}$ is as small as needed. Testing the equation by $\phi_L(u_j)$, using $u_j\phi_L(u_j)=|g_L(u_j)|^2$, and applying H\"older and Sobolev inequalities yield
\[
\frac{4(m-1)}{m^2}[g_L(u_j)]_s^2
\leq C\|V_{j,\mathrm{small}}\|_{N/(2s)}[g_L(u_j)]_s^2
+C_m\|u_j\|_m^m.
\]
Here $|g_L(u_j)|^2\leq |u_j|^m$. Choosing the small part so that its contribution is absorbed and applying Sobolev gives a bound independent of $L$. Monotone convergence as $L\to\infty$ gives
$\|u_j\|_{mN/(N-2s)}^m\leq C_m\|u_j\|_m^m$.
Beginning with $m=2$, iteration and interpolation give $u_j\in L^r$ for every finite $r\geq2$. This is the fractional potential bootstrap used for Choquard equations in~\cite{DAS}.

Now $|u_j|^h\in L^1\cap L^a$ for some $a>N/(N-\eta)$. Splitting the kernel at radius one shows that $P_j$ is bounded. Consequently $V_ju_j\in L^r$ for every finite $r\geq2$. The Fourier multiplier theorem applied to $(1+|\xi|^2)^s/(1+|\xi|^{2s})$ gives $u_j\in W^{2s,r}$. Choose $r>N/(2s)$. The Sobolev embedding gives boundedness and uniform H\"older continuity of any order strictly between zero and $\min\{1,2s-N/r\}$. If $|u_j|$ stayed above a positive constant along a sequence escaping to infinity, uniform continuity would give disjoint balls of a fixed radius with uniformly positive $L^2$ mass. This contradicts $u_j\in L^2$.

It remains to justify one spatial derivative in the tests for the Pohozaev identity. Suppose that $u_1,u_2\in H^t$ for some $0<t\leq1$. Since both are bounded, the functions $|u_j|^h$, $|u_j|^{h-2}u_j$ and $|u_j|^{r_j-2}u_j$ belong to $H^t\cap L^\infty$ by the Lipschitz bound on their ranges. Split $K_\eta=\chi K_\eta+(1-\chi)K_\eta$ with $\chi$ smooth, compactly supported and equal to one near zero. The first kernel is in $L^1$ and the second in $W^{1,\infty}$. Since the densities also belong to $L^1$, the two parts of $P_j$ belong to $H^t\cap L^\infty$ and $W^{1,\infty}$, respectively. The product estimate from the difference quotient for $t<1$ and the product rule for $t=1$ give $V_ju_j\in H^t$. The shifted equation yields $u_j\in H^{t+2s}$. Starting at $t=s$ and iterating up to $t=1$ gives $u_j\in H^{1+2s}$, as required.
\end{proof}

\begin{lemma}\label{lem:globalpohozaev}
Assume~\eqref{hyp:H}. Let $(u,v)$ be a real $H^s$ solution of the first two equations in~\eqref{eq:system} at $\lambda\in\R^2$. Set $a=\|u\|_2^2$, $b=\|v\|_2^2$ and
\[
T=[u]_s^2+[v]_s^2,\quad B_1=\mu_1\|u\|_p^p,\quad B_2=\mu_2\|v\|_q^q,
\quad \delta_r=\frac{N(r-2)}{2sr}\quad(r=p,q).
\]
The pair satisfies
\begin{align}
T&=\delta_p B_1+\delta_q B_2+\varepsilon H(u,v),\label{eq:globalpohozaev}\\
\E_\varepsilon(u,v)
&=\frac{h-1}{2h}T
-\left(\frac1p-\frac{\delta_p}{2h}\right)B_1
-\left(\frac1q-\frac{\delta_q}{2h}\right)B_2.\label{eq:stationenergycoercive}
\end{align}
Assume in addition~\eqref{hyp:M}. For $(a,b)$ in a compact positive mass rectangle there are constants independent of the frequencies and of $\varepsilon\geq0$ such that
\begin{equation}\label{eq:stationcoercivity}
\E_\varepsilon(u,v)\geq cT-C_p T^{\frac{N(p-2)}{4s}}-C_q T^{\frac{N(q-2)}{4s}},\qquad c=\frac{h-1}{2h}>0.
\end{equation}
In particular the energy is bounded below on the stationary competitor set. Every upper bound for its energy gives an upper bound for $T$. If also $0\leq\varepsilon\leq1$, both frequencies of these low energy solutions have a uniform upper bound.
\end{lemma}
\begin{proof}
By Lemma~\ref{lem:stationregular} each $u_j$ belongs to $H^{1+s}$. For the scalar fractional Choquard identity see also~\cite[Section 6]{DAS}. Here we treat the two cross interactions together.

Choose a smooth cutoff $\chi$ equal to one on the unit ball and zero outside the ball of radius two, and put $X_R(x)=x\chi(x/R)$. The functions $X_R\cdot\nabla u_j$ are admissible compactly supported $H^s$ tests. The vector fields have uniformly bounded derivatives and are uniformly Lipschitz. For $0<s<1$, integration by parts in the symmetric kinetic form gives
\[
\begin{aligned}
&\mathfrak a_s(w,X_R\cdot\nabla w)\\
&=-\frac{c_{N,s}}4\iint_{\R^N\times\R^N}\frac{(w(x)-w(y))^2}{|x-y|^{N+2s}}
\biggl[\operatorname{div}X_R(x)+\operatorname{div}X_R(y)\\
&\hspace{35mm}-(N+2s)\frac{(X_R(x)-X_R(y))\cdot(x-y)}{|x-y|^2}\biggr]\,\mathrm dx\,\mathrm dy.
\end{aligned}
\]
For a smooth function of compact support this follows by first replacing the kernel by $(|x-y|^2+\delta^2)^{-(N+2s)/2}$ and then letting $\delta\downarrow0$. The Lipschitz bound on $X_R$ bounds the bracket independently of $\delta$ and $R$. Approximation in $H^{1+s}$ gives the formula for $w=u_j$, since the left hand side converges for fixed $R$ and the right hand side is continuous in the homogeneous norm. Dominated convergence as $R\to\infty$ gives the limit $-(N-2s)[w]_s^2/2$. For $s=1$ ordinary integration by parts gives the same limit with $[w]_1^2$.

The mass and power terms converge respectively to $-N\|u_j\|_2^2/2$ and $-N\|u_j\|_{r_j}^{r_j}/r_j$. For the Hartree terms put $f=|u|^h$, $g=|v|^h$, and
\[
P_1=\gamma_1K_\eta*f+\beta K_\eta*g,\qquad
P_2=\gamma_2K_\eta*g+\beta K_\eta*f.
\]
The two differentiated cross terms combine as
\[
\begin{aligned}
 &\int_{\R^N}(K_\eta*g)(x)X_R(x)\cdot\nabla f(x)\,\mathrm dx
 +\int_{\R^N}(K_\eta*f)(y)X_R(y)\cdot\nabla g(y)\,\mathrm dy\\
 &\quad=\iint_{\R^N\times\R^N}
 \frac{g(y) X_R(x)\cdot\nabla f(x)+f(x) X_R(y)\cdot\nabla g(y)}
 {|x-y|^\eta}\,\mathrm dx\,\mathrm dy .
\end{aligned}
\]
The numerator is the derivative of $f(x)g(y)$ along $(X_R(x),X_R(y))$. We integrate the first summand in $x$ and the second in $y$. The derivatives of the kernel then occur together as
\[
 (X_R(x)-X_R(y))\cdot\nabla K_\eta(x-y)
 =-\eta\frac{(X_R(x)-X_R(y))\cdot(x-y)}{|x-y|^{\eta+2}}.
\]
For a self interaction, setting $g=f$ makes the two integrals on the left equal, so one takes half their sum. Since $\nabla |u|^h=h|u|^{h-2}u\nabla u$, the cross interaction has coefficient $\beta/h$ and the self interactions have coefficients $\gamma_j/(2h)$. We obtain
\[
\begin{aligned}
&\int_{\R^N}P_1|u|^{h-2}u\,X_R\cdot\nabla u\,\mathrm dx
+\int_{\R^N}P_2|v|^{h-2}v\,X_R\cdot\nabla v\,\mathrm dx\\
&=-\frac1{2h}\iint_{\R^N\times\R^N}
\frac{\gamma_1f(x)f(y)+2\beta f(x)g(y)+\gamma_2g(x)g(y)}{|x-y|^\eta}\\
&\hspace{15mm}\times\biggl[\operatorname{div}X_R(x)+\operatorname{div}X_R(y)
-\eta\frac{(X_R(x)-X_R(y))\cdot(x-y)}{|x-y|^2}\biggr]\,\mathrm dx\,\mathrm dy.
\end{aligned}
\]
To justify the integrations, note that $u_j$ and $\nabla u_j$ belong to $L^P$, so the densities belong to $W^{1,t_\eta}$ by $ht_\eta=P$ and H\"older's inequality. Approximate them in this space by smooth compactly supported densities. For these approximations integrate by parts with $(|x-y|^2+\delta^2)^{-\eta/2}$ in place of the kernel. Uniform Lipschitz continuity of $X_R$ gives
\[
 \left|(X_R(x)-X_R(y))\cdot\nabla K_{\eta,\delta}(x-y)\right|
 \leq C\frac{|x-y|^2}{(|x-y|^2+\delta^2)^{1+\eta/2}}
 \leq C|x-y|^{-\eta},
\]
where $K_{\eta,\delta}(z)=(|z|^2+\delta^2)^{-\eta/2}$. Dominated convergence removes the regularization, and~\eqref{eq:HLS} gives convergence of both sides as the densities are approximated. The same bound gives the limit $-(2N-\eta)H/(2h)$ as $R\to\infty$. Summing the tested equations yields
\[
\frac{N-2s}{2}T+\frac N2(\lambda_1a+\lambda_2b)
=\frac Np B_1+\frac Nq B_2+\frac{\varepsilon(2N-\eta)}{2h}H.
\]
Subtract this identity from $N/2$ times the summed Nehari identity
$T+\lambda_1a+\lambda_2b=B_1+B_2+\varepsilon H$. Since $(N-2s)h=2N-\eta$, the result is~\eqref{eq:globalpohozaev}. Eliminating $\varepsilon H$ from the energy gives~\eqref{eq:stationenergycoercive}.

Now assume~\eqref{hyp:M}. The inequality of Gagliardo and Nirenberg on fixed mass spheres gives
\[
B_1\leq C_p T^{\frac{N(p-2)}{4s}},\qquad
B_2\leq C_q T^{\frac{N(q-2)}{4s}}.
\]
Both exponents are strictly below one by~\eqref{hyp:M}, proving~\eqref{eq:stationcoercivity} and its consequences. Finally testing each component against itself gives
\[
\lambda_1a\leq B_1+\varepsilon\{\gamma_1D(u,u)+\beta D(u,v)\},\qquad
\lambda_2b\leq B_2+\varepsilon\{\gamma_2D(v,v)+\beta D(u,v)\}.
\]
The HLS inequality bounds the Hartree interactions on the bounded $H^s$ set. The positive lower bounds for $a,b$ give the frequency upper bounds.
\end{proof}

\section{Global compactness for the critical Hartree interaction}\label{sec:global}

For the global compactness principle we refer to Struwe~\cite{Struwe} and, in fractional Sobolev spaces, to Palatucci and Pisante~\cite{PP}. For a coupled Hartree system with the ordinary Laplacian and a quadratic Hartree power, see Gao, Liu, Moroz and Yang~\cite[Lemma 4.2]{GLMY}. In the present radial problem, compactness on a fixed annulus permits us to extract the two components at the same scale. We first bound the action of a critical profile from below.

Write $\mathfrak t(W)=\|W\|_{\dot\X}^2=\sum_j[W_j]_s^2$. Let $C_S$ and $C_\eta$ be the best constants in
\[
 \|f\|_P^2\leq C_S[f]_s^2,\qquad
 |B_\eta(f,g)|\leq C_\eta\|f\|_{t_\eta}\|g\|_{t_\eta}.
\]
Set
\[
 F(x)=\gamma_1 x^h+2\beta[x(1-x)]^{h/2}+\gamma_2(1-x)^h,\qquad
 \Lambda=\max_{0\leq x\leq1}F(x)>0.
\]
For $W\ne0$, taking $x=[W_1]_s^2/\mathfrak t(W)$ gives
\begin{equation}\label{eq:sharpH}
 H(W)\leq C_\eta C_S^h F(x)\mathfrak t(W)^h\leq C_\eta C_S^h\Lambda \mathfrak t(W)^h.
\end{equation}
A critical profile satisfies $(-\Delta)^s W_j=\varepsilon T_j(W)$, where $T_j$ is the Hartree derivative defined in Section~\ref{sec:preliminaries}. The equations hold for arbitrary tests by rotation averaging. Testing by $W$ gives $\mathfrak t(W)=\varepsilon H(W)$, so that $\varepsilon>0$ and
\begin{equation}\label{eq:bubblecost}
 \begin{aligned}
 \mathfrak t(W)&\geq d_\varepsilon^{\rm crit}
       :=(\varepsilon C_\eta C_S^h\Lambda)^{-1/(h-1)},\\
 \mathcal J_\varepsilon(W)&=\frac{h-1}{2h}\mathfrak t(W)
       \geq c_\varepsilon^{\rm crit}:=\frac{h-1}{2h}d_\varepsilon^{\rm crit}.
 \end{aligned}
\end{equation}
We set $d_0^{\rm crit}=c_0^{\rm crit}=+\infty$.

We next give the splitting of the Hartree derivative. Put $P'=P/(P-1)$.

\begin{lemma}\label{lem:splitT}
Suppose $z_n\to z$ almost everywhere and $(z_n)$ is bounded in $(L^P)^2$. With $w_n=z_n-z$ one has
\begin{align}
 T(z_n)&=T(z)+T(w_n)+o(1)\quad\text{in }(L^{P'})^2,\label{eq:splitT}\\
 T(w_n)&\rightharpoonup0\quad\text{in }(L^{P'})^2.\label{eq:weakT}
\end{align}
For every $j,k$ and $\sigma,\tau$ as in Theorem~\ref{thm:global},
\begin{align*}
 \|z_{j,n}^\sigma\|_P^P&=\|z_j^\sigma\|_P^P+\|w_{j,n}^\sigma\|_P^P+o(1),\\
 D(z_{j,n}^\sigma,z_{k,n}^\tau)
 &=D(z_j^\sigma,z_k^\tau)+D(w_{j,n}^\sigma,w_{k,n}^\tau)+o(1).
\end{align*}
\end{lemma}
\begin{proof}
For one entry write $f_n=f+v_n$. If $0<b<a\leq P$, then
$\||f|^{a-b}|v_n|^b\|_{P/a}\to0$. Indeed, $|v_n|^{bP/a}$ tends weakly to zero in $L^{a/b}$ by boundedness and almost everywhere convergence, and $|f|^{(a-b)P/a}$ is in the dual space. For any of the functions
\[
 G(t)=(t^\sigma)^P,\quad (t^\sigma)^h,\quad |t|^h,\quad |t|^{h-2}t
\]
of degree $a>1$, the mean value theorem gives
\[
 |G(f+v_n)-G(f)-G(v_n)|
 \leq C\bigl(|f|^{a-1}|v_n|+|f||v_n|^{a-1}\bigr).
\]
Thus the difference tends to zero in $L^{P/a}$. This proves the first signed identity. The second follows by bilinearity of $B_\eta$ and weak convergence of $(w_{j,n}^\sigma)^h$ to zero in $L^{t_\eta}$.

Put $t=t_\eta=P/h$, $t'=t/(t-1)$, $b=P/(h-1)$ and $g(v)=|v|^{h-2}v$. Then $1/P'=1/t'+1/b$. For the potentials
\[
 \Phi_k=K_\eta*|z_k|^h,\qquad V_{k,n}=K_\eta*|w_{k,n}|^h
\]
we have $\Phi_k\in L^{t'}$ and $V_{k,n}\rightharpoonup0$ in $L^{t'}$ by~\eqref{eq:HLS}. Since $V_{k,n}\geq0$, its integral on any bounded ball tends to zero. Interpolation gives $V_{k,n}\to0$ locally in $L^{P'}$, as $1<P'<t'$. Also $g(w_{j,n})\to0$ locally in $L^{P'}$ and in $L^t$ by almost everywhere convergence and boundedness in $L^b$, with $b>\max\{t,P'\}$. Approximating $\Phi_k$ in $L^{t'}$ and $g(z_j)$ in $L^b$ by bounded functions of compact support gives
\[
 \|\Phi_k g(w_{j,n})\|_{P'}+\|V_{k,n}g(z_j)\|_{P'}\to0.
\]
The product $V_{k,n}g(w_{j,n})$ is bounded in $L^{P'}$ and converges to zero against bounded tests of compact support by the local $L^t$ convergence. This proves~\eqref{eq:weakT} by density. The splittings of $|f_n|^h$ and $g(f_n)$ in $L^t$ and $L^b$, respectively, now give~\eqref{eq:splitT} by H\"older's inequality.
\end{proof}

For $k\in\mathbb Z$ set $A_k=\{x:2^k<|x|<2^{k+1}\}$.
\begin{lemma}\label{lem:annuli}
The restriction of $\dot H^s_{\rm rad}(\R^N)$ to any bounded annulus away from the origin is compact in $L^P$. Moreover
\begin{equation}\label{eq:annular}
 \|f\|_P^P\leq C[f]_s^2\sup_{k\in\mathbb Z}\|f\|_{L^P(A_k)}^{P-2}
 \qquad(f\in\dot H^s_{\rm rad}(\R^N)).
\end{equation}
The radial embedding
\begin{equation}\label{eq:radial}
 H^s_{\rm rad}(\R^N)\hookrightarrow L^r(\R^N),\qquad 2<r<P,
\end{equation}
is compact.
\end{lemma}
\begin{proof}
For $f(x)=v(|x|)$ the $H^s(1,2)$ norm of $v$ is bounded by $C\|f\|_{H^s(A_0)}$, where the latter norm uses the double integral over $A_0\times A_0$ for $s<1$. Indeed, for $1<r,t<2$ and $r\ne t$, integration over $|\theta-\omega|\leq|r-t|$ gives
\[
 \int_{\mathbb S^{N-1}}\int_{\mathbb S^{N-1}}
 \frac{\mathrm d\theta\,\mathrm d\omega}{|r\theta-t\omega|^{N+2s}}
 \geq c|r-t|^{-1-2s}.
\]
For $s=1$ use the radial derivative. Since $1/P=1/2-s/N>1/2-s$, the one dimensional embedding into $L^P(1,2)$ is compact. The local $L^2$ norm is controlled by the homogeneous norm by Sobolev's inequality. This proves the compactness assertion, with the same argument on any fixed annulus.

Write $[f]_{s,A_k}^2$ for the kinetic form restricted to $A_k\times A_k$, or for $\int_{A_k}|\nabla f|^2$ when $s=1$. Rescaling the preceding bound gives
\[
 \|f\|_{L^P(A_k)}^2\leq C\left([f]_{s,A_k}^2+2^{-2sk}\|f\|_{L^2(A_k)}^2\right).
\]
Summing and using the Hardy inequality yields
\[
 \sum_k\|f\|_{L^P(A_k)}^2
 \leq C\left([f]_s^2+\int_{\R^N}\frac{|f(x)|^2}{|x|^{2s}}\dd\right)
 \leq C[f]_s^2.
\]
Here $N>2s$. For $0<s<1$ see~\cite[Theorem 1.1]{FSHardy}, and for $s=1$ use the classical Hardy inequality. Taking the supremum in the remaining $P-2$ powers proves~\eqref{eq:annular}.

To obtain~\eqref{eq:radial}, recall the compactness argument for radial functions of Lions~\cite{Lions}. On the radial unit ball of $H^s$, $\|f\|_{L^P(A_k)}$ tends to zero uniformly as $k\to+\infty$. Otherwise, for some $k_n\to+\infty$ and $f_n$ in this ball, $\mathcal D_{2^{k_n}}f_n$ would have $L^P(A_0)$ norm bounded away from zero. These dilates have bounded homogeneous norm and $L^2$ norm at most $2^{-sk_n}$, contradicting compactness on $A_0$. The preceding sum estimate gives
\[
 \int_{|x|>2^K}|f(x)|^P\dd
 \leq C[f]_s^2\sup_{k\geq K}\|f\|_{L^P(A_k)}^{P-2}\to0
\]
uniformly on the same ball. Interpolating with $L^2$ and using local compactness on bounded balls proves~\eqref{eq:radial}.
\end{proof}

\begin{proof}[Proof of Theorem~\ref{thm:global}]
\emph{Step 1. The weak limit.}
Passing to a subsequence, we have $U_n\rightharpoonup U$ in $\X$, $U_n\to U$ almost everywhere and $u_{j,n}\to u_j$ in $L^{r_j}$ by~\eqref{eq:radial}. By boundedness and~\eqref{eq:HLS}, replacing $(\lambda_n,\varepsilon_n)$ by $(\lambda,\varepsilon)$ in~\eqref{eq:globalPS} changes the derivative by $o(1)$ in $\X^*$. Lemma~\ref{lem:splitT} gives $T(U_n)\rightharpoonup T(U)$ in $(L^{P'})^2$. Passing to the limit gives the two equations for radial tests. Averaging an arbitrary test over $O(N)$ with its probability Haar measure leaves the pairing unchanged, so the equations hold for all tests.

\emph{Step 2. Extraction of the critical profiles.}
The maps $\mathcal D_\rho$ are isometries on $\dot\X$ and on $(L^P)^2$. For a fixed $W\in\dot\X$,
\begin{equation}\label{eq:weakdilation}
 \mathcal D_\rho W\rightharpoonup0\quad\text{in }\dot\X
       \quad\text{as }\rho\to0\text{ or }\rho\to\infty .
\end{equation}
Indeed, for a profile and a test with Fourier supports in compact annuli the supports become disjoint. Approximation in the weighted Fourier norm gives~\eqref{eq:weakdilation}.

Start with $V_n^0=U_n-U$. After $a$ extractions put
\[
 V_n^a=U_n-U-\sum_{\ell=1}^a\mathcal D_{\rho_{\ell,n}}W^\ell.
\]
The inclusion $\X\hookrightarrow\dot\X$ gives $V_n^0\rightharpoonup0$ in $\dot\X$. Inductively $V_n^a$ tends weakly to zero in $\dot\X$, as does $\mathcal D_{1/\rho_{\ell,n}}V_n^a$ for each $\ell\leq a$. If $\|V_n^a\|_P\to0$ we stop. Otherwise, after passage to a subsequence,~\eqref{eq:annular} gives an integer $k_n$ such that the $L^P(A_{k_n})$ norm of one entry is bounded away from zero. Set $\rho_n=2^{-k_n}$. By Lemma~\ref{lem:annuli} there is a pair $W\ne0$ such that
\[
 \mathcal D_{1/\rho_n}V_n^a\rightharpoonup W\quad\text{in }\dot\X
\]
with strong convergence in $L^P$ on each fixed annulus and almost everywhere, by a diagonal extraction.

All scales are dyadic. A bounded ratio of two scales with bounded reciprocal would be constant on a subsequence. The weak convergence to zero at each preceding scale, including scale one, thus forces separation from all these scales. By~\eqref{eq:weakdilation} the rescaled original sequence $\mathcal D_{1/\rho_n}U_n$ has the same weak limit $W$, and by annular compactness the same almost everywhere limit after extraction. The alternative $\rho_n\to0$ is impossible since
$\|\mathcal D_{1/\rho_n}U_n\|_2=\rho_n^s\|U_n\|_2$ would tend to zero. Hence $\rho_n\to\infty$.

Let $\phi$ be a smooth radial test pair of compact support. Test~\eqref{eq:globalPS} by $\mathcal D_{\rho_n}\phi$. These tests are bounded in $\X$ and
\[
 \|\mathcal D_{\rho_n}\phi_j\|_t
     =\rho_n^{(N-2s)/2-N/t}\|\phi_j\|_t\to0
     \quad(t=2,r_j).
\]
The frequency and local power terms tend to zero. The kinetic and Hartree pairings satisfy
\[
 \mathfrak a_s(u_{j,n},\mathcal D_{\rho_n}\phi_j)
   =\mathfrak a_s(\mathcal D_{1/\rho_n}u_{j,n},\phi_j),\qquad
 \langle T(U_n),\mathcal D_{\rho_n}\phi\rangle
   =\langle T(\mathcal D_{1/\rho_n}U_n),\phi\rangle .
\]
Lemma~\ref{lem:splitT} applied to this rescaled sequence gives $\mathcal J_\varepsilon'(W)=0$ by density. Define $W^{a+1}=W$, $\rho_{a+1,n}=\rho_n$. Subtracting $\mathcal D_{\rho_n}W$ preserves weak convergence to zero at the earlier scales by~\eqref{eq:weakdilation} and gives it at the new scale by construction. In each component this gives
\[
 [V_{j,n}^a]_s^2=[W_j]_s^2+[V_{j,n}^{a+1}]_s^2+o(1).
\]
The initial weak convergence gives $[u_{j,n}]_s^2=[u_j]_s^2+[V_{j,n}^0]_s^2+o(1)$. For $\varepsilon>0$, summing these identities up to any fixed number $a$ of extractions gives
\[
 a d_\varepsilon^{\rm crit}\leq\sum_{\ell=1}^a\mathfrak t(W^\ell)
 \leq\limsup_n\mathfrak t(U_n)
\]
by~\eqref{eq:bubblecost}. Thus the procedure stops after finitely many steps. At $\varepsilon=0$ the first extraction would already contradict $W\ne0$. We obtain
\begin{equation}\label{eq:finiteprofiles}
 \|V_n^L\|_P\to0,\qquad
 [u_{j,n}]_s^2=[u_j]_s^2+\sum_{\ell=1}^L[W_j^\ell]_s^2+[V_{j,n}^L]_s^2+o(1).
\end{equation}

\emph{Step 3. Splitting of the nonlinear terms.}
Apply Lemma~\ref{lem:splitT} first to $U_n$ and then to $\mathcal D_{1/\rho_{a+1,n}}V_n^a$ at each extraction. In the latter variables the difference from the limit is exactly $\mathcal D_{1/\rho_{a+1,n}}V_n^{a+1}$. The signed critical integrals and $D$ are invariant under common dilation. Their contributions from $V_n^L$ tend to zero by~\eqref{eq:finiteprofiles} and~\eqref{eq:HLS}. This gives~\eqref{eq:signedcritical} and~\eqref{eq:signedhartree}. In the derivative splitting use
\[
 T(\mathcal D_\rho V)(x)=\rho^{(N+2s)/2}T(V)(\rho x).
\]
The right hand side preserves the $L^{P'}$ norm. Since $\|T(V_n^L)\|_{P'}\leq C\|V_n^L\|_P^{2h-1}$, the finitely many splittings give
\begin{equation}\label{eq:multipleT}
 T(U_n)=T(U)+\sum_{\ell=1}^L T(\mathcal D_{\rho_{\ell,n}}W^\ell)
                 +o(1)\quad\text{in }(L^{P'})^2 .
\end{equation}

For each $\ell$ choose smooth radial $W^{\ell,b}\to W^\ell$ in $\dot\X$, supported in $1/M_b<|x|<M_b$ with $M_b\uparrow\infty$. Such pairs are dense since cutting a smooth compactly supported function off near the origin at radius $r$ costs $O(r^{N/2-s})$ in the homogeneous norm, by rescaling. For $L>0$ choose $b=b(n)\to\infty$ so slowly that
\[
 \max_\ell\frac{M_{b(n)}}{\rho_{\ell,n}}\to0,\qquad
 M_{b(n)}^2\min\left\{\frac{\rho_{\ell,n}}{\rho_{k,n}},
                             \frac{\rho_{k,n}}{\rho_{\ell,n}}\right\}\to0
 \quad(\ell\ne k).
\]
This is possible by the separation of the finitely many scales. Set
$B_n^\ell=\mathcal D_{\rho_{\ell,n}}W^{\ell,b(n)}$. Their supports are eventually disjoint and contained in a ball of radius tending to zero. The $L^P$ bounds and H\"older's inequality give $\|B_n^\ell\|_2\to0$. Also
\[
 \|B_n^\ell-\mathcal D_{\rho_{\ell,n}}W^\ell\|_{\dot\X}\to0,\qquad
 \|(-\Delta)^s B_n^\ell-\varepsilon T(B_n^\ell)\|_{(\dot H^{-s})^2}\to0 .
\]
The second assertion follows from the profile equation and~\eqref{eq:HLS}--\eqref{eq:power3}, which give continuity of $T$ from $(L^P)^2$ to $(L^{P'})^2$. The same estimates permit the replacement of the dilated profiles by $B_n^\ell$ in~\eqref{eq:multipleT}.

\emph{Step 4. The remainder and the masses.}
Put $R_n=U_n-U-\sum_\ell B_n^\ell$. It is bounded and weakly null in $\X$, since each $B_n^\ell$ is bounded there and tends to zero in $L^2$. By~\eqref{eq:finiteprofiles},
$\|R_n-V_n^L\|_{\dot\X}\to0$ and $\|R_n\|_P\to0$. Interpolation gives convergence to zero in $L^t$ for $2<t<P$. The local powers converge strongly in $L^{r_j/(r_j-1)}$. Subtracting the equations for $U$ and the approximating profiles from~\eqref{eq:globalPS}, and using~\eqref{eq:multipleT}, gives
\begin{equation}\label{eq:linearremainder}
 ((-\Delta)^s+\lambda_j)R_{j,n}\to0\quad\text{in }H^{-s}.
\end{equation}
Here the frequency terms of the $B_n^\ell$ tend to zero in $L^2$, and rotation averaging extends the residual estimate to all tests.

Pass to a subsequence on which $\|R_{j,n}^\sigma\|_2^2\to \nu_{j,\sigma}$. On a fixed ball $R_{j,n}\to0$ in $L^2$ by local compactness. On the complement the $L^2$ distance between $(u_j+R_{j,n})^\sigma$ and $R_{j,n}^\sigma$ is bounded by the $L^2$ norm of $u_j$ there. Letting first $n$ and then the radius tend to infinity, and recalling that the $B_n^\ell$ vanish in $L^2$, proves~\eqref{eq:signedmasses}. Testing~\eqref{eq:linearremainder} by $R_{j,n}$ yields
\[
 [R_{j,n}]_s^2+\lambda_j\|R_{j,n}\|_2^2=o(1).
\]
For $\lambda_j>0$ this proves $R_{j,n}\to0$ in $H^s$. For every real $\lambda_j$ it gives $[R_{j,n}]_s^2=\lambda_j^-\nu_j+o(1)$. This and~\eqref{eq:finiteprofiles} prove~\eqref{eq:kineticdefect}. The local powers converge and~\eqref{eq:signedhartree} gives the splitting of $H$. The kinetic contribution of $R_n$ cancels its frequency contribution to the action, proving~\eqref{eq:actiondefect} and~\eqref{eq:energydefect}. The strong convergence criterion follows from~\eqref{eq:signedmasses} and~\eqref{eq:kineticdefect} by weak convergence and positivity of $\mathfrak t(W^\ell)$.

\emph{Step 5. The two signs at a negative frequency.}
Suppose $\lambda_j<0$ and put $\kappa=(-\lambda_j)^{1/(2s)}$. By~\eqref{eq:linearremainder},
\[
 \int_{\R^N}\frac{(|\xi|^{2s}-\kappa^{2s})^2}{1+|\xi|^{2s}}
           |\widehat R_{j,n}(\xi)|^2\,\mathrm d\xi\to0 .
\]
Outside any fixed neighborhood of the sphere $|\xi|=\kappa$ the weight dominates a positive multiple of $1+|\xi|^{2s}$. Cutting the Fourier transform down to $||\xi|-\kappa|\leq\delta_n$ with $\delta_n\downarrow0$ sufficiently slowly gives real radial functions $g_n$ such that
$\|R_{j,n}-g_n\|_{H^s}\to0$ and $\|(-\Delta-\kappa^2)g_n\|_2\to0$. Write $v_n(r)=r^{(N-1)/2}g_n(r)$. The radial Laplacian gives
\[
 -v_n''-\kappa^2v_n+\frac{(N-1)(N-3)}{4r^2}v_n
       =r^{(N-1)/2}(-\Delta-\kappa^2)g_n .
\]
On $(1,\infty)$ the potential term tends to zero in $L^2$ by local convergence and the uniform $L^2$ bound on $v_n$. Put $f_n=v_n''+\kappa^2 v_n$ and $a=\pi/\kappa$. Variation of constants gives
\[
 v_n(r+a)+v_n(r)=\frac1\kappa\int_0^a\sin(\kappa(a-t))f_n(r+t)\,\mathrm dt.
\]
The right hand side tends to zero in $L^2(1,\infty)$. Taking positive parts compares $v_n^+(\cdot+a)$ with $v_n^-$ in this space. The mass on $(0,1+a)$ tends to zero. Returning to radial coordinates and using $\|R_{j,n}-g_n\|_2\to0$ proves $\nu_{j,+}=\nu_{j,-}$.

\emph{Step 6. The Pohozaev identity and the signed kinetic energies.}
By Lemma~\ref{lem:globalpohozaev}, $\mathcal P_\varepsilon(U)=0$. Combining~\eqref{eq:kineticdefect},~\eqref{eq:signedhartree} and $\mathfrak t(W^\ell)=\varepsilon H(W^\ell)$ gives
\[
 \mathcal P_{\varepsilon_n}(U_n)
 =\mathcal P_\varepsilon(U)+\sum_{j=1}^2\lambda_j^-\nu_j+o(1).
\]
Under either hypothesis in part (iii) the nonnegative sum vanishes. Thus $\lambda_j\nu_j=0$ and $[R_{j,n}]_s\to0$. This proves~\eqref{eq:energyprofiles} and~\eqref{eq:stronghomogeneous}.

For each component use~\eqref{eq:kineticsplit} in the form
$[w]_s^2=[w^+]_s^2+[w^-]_s^2+2C_w$. Each of the three nonnegative terms has lower limit at least the sum of its values at the weak limit and the corresponding profiles. Indeed the rescaled sign parts are bounded in $\dot H^s$ and their weak limits at each scale are the sign parts of the respective limits by annular compactness. In fact, with $F_{j,n}^\sigma=u_j^\sigma+\sum_\ell\mathcal D_{\rho_{\ell,n}}(W_j^\ell)^\sigma$, weak convergence at each scale and~\eqref{eq:weakdilation} give
\[
 0\leq[u_{j,n}^\sigma-F_{j,n}^\sigma]_s^2
 =[u_{j,n}^\sigma]_s^2-[u_j^\sigma]_s^2
   -\sum_{\ell=1}^L[(W_j^\ell)^\sigma]_s^2+o(1).
\]
For $s<1$ restrict both variables in~\eqref{eq:crosspositive} to the annulus $1/M<|x|<M$ and to its images under $x\mapsto x/\rho_{\ell,n}$, taking the two variables in the same annulus. For fixed $M>1$ these annuli are eventually disjoint. After the change of variables in each integral, Fatou's lemma and then $M\to\infty$ give the lower bound for $C_w$. At $s=1$ this term vanishes. Since~\eqref{eq:kineticdefect} gives equality for the sum of the three terms, equality holds for each of them. This proves~\eqref{eq:signedkinetic}.
\end{proof}

\section{Fixed frequency nodal action minimization}\label{sec:fixed}
The sign bounds and the fiber maximum give a Palais--Smale sequence near every minimizing sequence.

\begin{lemma}\label{lem:signs}
Fix the sublevel $L$ and its threshold $\varepsilon_0$ as in Lemma~\ref{lem:bounds}. Let $\lambda_n\in K$, $0\leq\varepsilon_n\leq\varepsilon_0$, and $z_n\in\Neh_{\lambda_n,\varepsilon_n}$ have actions at most $L$. Every weak limit of $(z_n)$ in $\X$ has all four sign parts nonzero. The conclusion also holds for sequences whose distance in $\X$ from these points tends to zero.
\end{lemma}
\begin{proof}
By Lemma~\ref{lem:bounds} and~\eqref{eq:radial}, a weakly convergent subsequence converges strongly in $L^p\times L^q$. The pointwise inequality $|f^\sigma-g^\sigma|\leq|f-g|$ gives strong convergence of each sign part in its corresponding exponent. Consequently, the bounds in~\eqref{eq:bounds} give
\[
\mu_1\|u^\sigma\|_p^p\geq c,\qquad
\mu_2\|v^\sigma\|_q^q\geq c,\qquad \sigma\in\{+,-\}.
\]
The same argument applies to sequences whose distance from the nodal points tends to zero in $\X$.
\end{proof}

For a radial pair $z=(u,v)\in\X$ with $u^\pm,v^\pm\ne0$ and $t=(t_1,t_2,t_3,t_4)\in[0,\infty)^4$, put
\[
\Gamma_z(t)=(t_1u^+-t_2u^-,t_3v^+-t_4v^-),\qquad
J_z(t)=\A_{\lambda,\varepsilon}(\Gamma_z(t)).
\]
Use the ordered notation $A_1=A_{u,+},A_2=A_{u,-},A_3=A_{v,+},A_4=A_{v,-}$, and the corresponding order for $B_i$. Let $p_1=p_2=p$, $p_3=p_4=q$. The interaction along the fiber is $H_z(t)=H(\Gamma_z(t))$. Since the positive and negative parts of each component have disjoint supports, it expands as
\[
\begin{aligned}
H_z(t)={}&\gamma_1\bigl(t_1^{2h}D(u^+,u^+)
+2t_1^ht_2^hD(u^+,u^-)+t_2^{2h}D(u^-,u^-)\bigr)\\
&+\gamma_2\bigl(t_3^{2h}D(v^+,v^+)
+2t_3^ht_4^hD(v^+,v^-)+t_4^{2h}D(v^-,v^-)\bigr)\\
&+2\beta\bigl(t_1^ht_3^hD(u^+,v^+)+t_1^ht_4^hD(u^+,v^-)\\
&\hspace{17mm}+t_2^ht_3^hD(u^-,v^+)+t_2^ht_4^hD(u^-,v^-)\bigr).
\end{aligned}
\]
Consequently
\begin{equation}\label{eq:fiber}
\begin{aligned}
J_z(t)={}&\frac12(A_1t_1^2+A_2t_2^2+A_3t_3^2+A_4t_4^2)
+C_ut_1t_2+C_vt_3t_4\\
&-\frac{B_1t_1^p+B_2t_2^p}{p}
-\frac{B_3t_3^q+B_4t_4^q}{q}
-\frac\varepsilon{2h}H_z(t).
\end{aligned}
\end{equation}

\begin{lemma}\label{lem:fiber}
For $z\in\Neh_{\lambda,\varepsilon}$ with $\lambda\in K$ and $\A_{\lambda,\varepsilon}(z)\leq L$ as in Lemma~\ref{lem:bounds}, and for sufficiently small $\varepsilon$, $J_z$ has exactly one critical point in $(0,\infty)^4$. It is $\one=(1,1,1,1)$ and is the unique global maximum on $[0,\infty)^4$. There are uniform constants $\kappa,\rho>0$ such that
\begin{equation}\label{eq:fibergap}
D^2J_z(\one)\leq-\rho I_4,\qquad
J_z(\one)-J_z(t)\geq\kappa|t-\one|^2
\quad\bigl(t\in[\frac12,\frac32]^4\bigr).
\end{equation}
Here $I_4$ is the identity matrix on $\R^4$.
\end{lemma}
\begin{proof}
\emph{Step 1: bounds for positive critical points and global maxima.}
The positive quadratic cross terms are bounded by $C|t|^2$. All coefficients of $H_z$ are nonnegative. Since $B_i\geq c$ and $p_i>2$, $J_z(t)\to-\infty$ as $|t|\to\infty$, uniformly in the stated class. A global maximum exists. If its $i$th coordinate is zero, adding a small positive coordinate produces
\[
C_*t_it_j+\frac12A_it_i^2-\frac{B_i}{p_i}t_i^{p_i}
-O(\varepsilon t_i^h)-O(\varepsilon t_i^{2h}),
\]
where $j$ is the opposite sign in the same component and $C_*$ is $C_u$ or $C_v$. This is positive for small $t_i>0$, since $C_*\geq0$, $A_i>0$, and $p_i,h>2$. Hence every global maximum is interior.

At any positive critical point, the $i$th equation, divided by $t_i$, is
\begin{equation}\label{eq:critamp}
A_i+C_*\frac{t_j}{t_i}
=B_it_i^{p_i-2}+\frac{\varepsilon}{2h\,t_i}\partial_iH_z(t).
\end{equation}
Choose $i$ so that $t_i=\max_j t_j$. The last term is nonnegative. Hence
\[
c t_i^{p_i-2}\leq B_it_i^{p_i-2}\leq A_i+C_*\leq C,
\qquad \max_j t_j=t_i\leq T.
\] Each monomial in $H_z$ involving $t_i$ is either $t_i^{2h}$ or $t_i^ht_j^h$. Consequently its divided derivative is bounded by $C_Tt_i^{h-2}$. For any coordinate,~\eqref{eq:critamp} gives
\[
c\leq A_i\leq C t_i^{p_i-2}+\varepsilon C_Tt_i^{h-2}.
\]
Taking $\varepsilon\leq1$, the right hand side tends to zero uniformly as $t_i\downarrow0$. Therefore $t_i\geq\delta>0$. Every positive critical point belongs to $[\delta,T]^4$.

\emph{Step 2: squared amplitudes.}
Set $x_i=t_i^2$ and $j_z(x)=J_z(\sqrt{x_1},\ldots,\sqrt{x_4})$. On a compact positive box containing $[\delta^2,T^2]^4$ and $[\frac14,\frac94]^4$, the Hessian of the power terms satisfies
\[
\begin{aligned}
&D^2\left(-\frac{B_1x_1^{p/2}+B_2x_2^{p/2}}{p}
-\frac{B_3x_3^{q/2}+B_4x_4^{q/2}}{q}\right)[\xi,\xi]\\
&=-\frac{p-2}{4}\left(B_1x_1^{\frac p2-2}\xi_1^2+B_2x_2^{\frac p2-2}\xi_2^2\right)
 -\frac{q-2}{4}\left(B_3x_3^{\frac q2-2}\xi_3^2+B_4x_4^{\frac q2-2}\xi_4^2\right)
\leq-c_0|\xi|^2.
\end{aligned}
\]
The fractional cross term contributes a negative semidefinite form, since
\[
D^2(C\sqrt{xy})[(a,b),(a,b)]
=-\frac{C\sqrt{xy}}4\left(\frac ax-\frac by\right)^2\leq0.
\]
The Hessian of $H_z(\sqrt{x})$ is uniformly bounded on this box by the double integral bounds in Lemma~\ref{lem:bounds}. Hence $D^2j_z\leq-\frac{c_0}{2}I_4$ when $\varepsilon$ is small enough. There is at most one critical point in the box. All positive critical points lie there, and $\one$ is one by the four nodal constraints. It is the unique positive critical point and therefore the unique global maximum.

At $t=\one$, the change of variables and stationarity give $D^2J_z(\one)=4D^2j_z(\one)$. Taylor's formula along the segment from $\one$ to $x=(t_i^2)$ yields
\[
J_z(\one)-J_z(t)\geq\frac{c_0}4\bigl((t_1^2-1)^2+(t_2^2-1)^2
+(t_3^2-1)^2+(t_4^2-1)^2\bigr)
\geq\frac{c_0}4|t-\one|^2
\]
on $[\frac12,\frac32]^4$. This proves both assertions in~\eqref{eq:fibergap}.
\end{proof}

\begin{lemma}\label{lem:PS}
Let $z_n\in\Neh_{\lambda,\varepsilon}$ satisfy
$m_\varepsilon(\lambda)\leq\A_{\lambda,\varepsilon}(z_n)\leq m_\varepsilon(\lambda)+r_n^2$ with $r_n\downarrow0$. Under the preceding smallness restrictions, there are $y_n\in\X$ such that
\begin{equation}\label{eq:PS}
\A_{\lambda,\varepsilon}(y_n)\to m_\varepsilon(\lambda),\qquad
\|\A_{\lambda,\varepsilon}'(y_n)|_\X\|_{\X^*}\to0,\qquad
\|y_n-z_n\|_\X\to0.
\end{equation}
Every attained minimizer is a critical point of the restricted action.
\end{lemma}
\begin{proof}
Write $A=\A_{\lambda,\varepsilon}|_\X$, $m=m_\varepsilon(\lambda)$, and $\mathcal Q=[\frac12,\frac32]^4$. We may discard finitely many terms so that $A(z_n)\leq L$ and take $r_n>0$, increasing $r_n$ by $1/n$ if necessary. All curves $\Gamma_{z_n}(\mathcal Q)$ lie in a fixed ball. Their four sign norms in $L^p,L^q$ have uniform positive lower bounds. The Sobolev embeddings and the pointwise truncation inequality therefore give an open set $\mathcal U\subset\X$ containing a fixed neighborhood of these curves, on which all four signs are nonzero.

\emph{Step 1: the topological constraint.}
Let $G=(G_{u,+},G_{u,-},G_{v,+},G_{v,-})$. Direct amplitude differentiation gives
\[
G(\Gamma_{z_n}(t))=\diag(t)\nabla J_{z_n}(t).
\]
By Lemma~\ref{lem:fiber}, its unique zero on $\mathcal Q$ is $\one$, and its derivative there is the negative definite matrix $D^2J_{z_n}(\one)$. The matrix has four negative eigenvalues, and therefore
\[
\det D^2J_{z_n}(\one)>0,\qquad
\deg(G\circ\Gamma_{z_n},\operatorname{int}\mathcal Q,0)=1.
\] Any continuous map $\widetilde\Gamma:\mathcal Q\to\mathcal U$ agreeing with $\Gamma_{z_n}$ on the boundary has the same degree after composition with $G$. Indeed, $G$ is continuous on $\X$, and the straight homotopy between the two maps has fixed boundary. Thus $\widetilde\Gamma$ meets $\Neh_{\lambda,\varepsilon}$, so
\begin{equation}\label{eq:barrier}
\max_{t\in\mathcal Q}A(\widetilde\Gamma(t))\geq m.
\end{equation}

\emph{Step 2: a descent with cutoffs.}
The gap in~\eqref{eq:fibergap} implies, for large $n$,
\[
\max_{\partial\mathcal Q}A(\Gamma_{z_n})\leq m+r_n^2-\frac\kappa4<m-2r_n^2.
\]
Suppose that no point satisfies simultaneously
\begin{equation}\label{eq:nearPS}
|A(y)-m|\leq2r_n^2,\quad
\dist(y,\Gamma_{z_n}(\mathcal Q))\leq2r_n,\quad
\|A'(y)\|\leq8r_n.
\end{equation}
On the open band defined by the first two strict inequalities the gradient norm is larger than $8r_n$. Choose Lipschitz cutoffs equal to one on $|A-m|\leq r_n^2$ and distance at most $r_n$, and equal to zero outside the larger band. Multiply the negative unit Hilbert space gradient $-\frac{\nabla A}{\|\nabla A\|}$ by these cutoffs and extend by zero. Lemma~\ref{lem:lipschitz} makes this a bounded vector field that is Lipschitz on a neighborhood of each point. Its flow has speed at most one, decreases $A$, and fixes the boundary curve.

Flow for time $\frac{r_n}{2}$. Starting from the curve, the distance cutoff stays one. While the energy remains between $m-r_n^2$ and $m+r_n^2$, its derivative is less than $-8r_n$. It crosses the lower level within time at most $\frac{r_n}{4}$. Points already below that level stay below it. Thus the deformed curve has maximum at most $m-r_n^2$. For large $n$ it remains in $\mathcal U$, contradicting~\eqref{eq:barrier}. There is a point $y_n$ satisfying~\eqref{eq:nearPS}.

\emph{Step 3: proximity to $z_n$.}
Choose $t_n\in\mathcal Q$ with $\|y_n-\Gamma_{z_n}(t_n)\|\leq2r_n$. On the fixed ball, let $L_R$ be a Lipschitz constant for $A'$. Taylor's inequality at $y_n$ gives
\[
|A(\Gamma_{z_n}(t_n))-A(y_n)|
\leq8r_n(2r_n)+\frac{L_R}2(2r_n)^2\leq Cr_n^2.
\]
Combining this with~\eqref{eq:nearPS} and the minimizing bound, we get
$J_{z_n}(\one)-J_{z_n}(t_n)\leq Cr_n^2$. The quadratic gap gives $|t_n-\one|\leq Cr_n$. The four sign norms in $H^s$ are uniformly bounded, so
\[
\|y_n-z_n\|\leq2r_n+\|\Gamma_{z_n}(t_n)-\Gamma_{z_n}(\one)\|\leq Cr_n.
\]
This proves~\eqref{eq:PS}. Apply the same construction to the constant sequence $z_n=z$ if $z$ is an attained minimizer. Then $y_n\to z$ and $A'(y_n)\to0$, so $A'(z)=0$.
\end{proof}

\begin{proof}[Proof of Theorem~\ref{thm:fixed}]
Choose a compact positive rectangle $K'$ containing $K$ in its interior. Fix $L>L_0+1$ as in Lemma~\ref{lem:bounds} for $K'$. Choose $\varepsilon_K>0$ so that the estimates of Lemmas~\ref{lem:bounds} and~\ref{lem:fiber} hold on $K'$ for $0\leq\varepsilon<\varepsilon_K$. Fix such a parameter pair $(\lambda,\varepsilon)$ and let $(z_n)$ be a minimizing sequence on $\Neh_{\lambda,\varepsilon}$. Discarding finitely many terms we may suppose that the actions are less than $L$. In view of~\eqref{eq:coercive}, $(z_n)$ is bounded in $\X$. Choose $r_n\downarrow0$ with $\A_{\lambda,\varepsilon}(z_n)-m_\varepsilon(\lambda)\leq r_n^2$. Lemma~\ref{lem:PS} gives a sequence $(y_n)$ satisfying~\eqref{eq:PS}.

Apply Theorem~\ref{thm:global} to $(y_n)$ and denote its weak limit by $z$. By~\eqref{eq:PS}, $z$ is also the weak limit of the corresponding subsequence of $(z_n)$. Lemma~\ref{lem:signs} gives all four signs of $z$. Testing the limiting equations by these sign parts gives $z\in\Neh_{\lambda,\varepsilon}$. Hence~\eqref{eq:actiondefect} yields
\[
 m_\varepsilon(\lambda)
 =\A_{\lambda,\varepsilon}(z)+\sum_{\ell=1}^{L_*}\mathcal J_\varepsilon(W^\ell)
 \geq m_\varepsilon(\lambda)+\sum_{\ell=1}^{L_*}\mathcal J_\varepsilon(W^\ell),
\]
where $L_*$ is the number of critical profiles. By~\eqref{eq:bubblecost} there are none. Both limiting frequencies are positive, so~\eqref{eq:signedmasses} and~\eqref{eq:kineticdefect} give $y_n\to z$ in $\X$. Thus $z_n\to z$ in $\X$ and $\A_{\lambda,\varepsilon}(z)=m_\varepsilon(\lambda)$.

Lemma~\ref{lem:PS} gives criticality in $\X$ for every minimizer. At a radial point $z$, rotation invariance gives
\[
 \langle\A'_{\lambda,\varepsilon}(z),\varphi\rangle
 =\langle\A'_{\lambda,\varepsilon}(z),\overline\varphi\rangle=0
\]
for every test pair $\varphi$, where $\overline\varphi$ is its average over $O(N)$. Conversely, testing a radial nodal solution against $(u^+,0),(-u^-,0),(0,v^+),(0,-v^-)$ places it on~\eqref{eq:Nehari}. This proves the least action identity. Positivity follows from~\eqref{eq:coercive} and~\eqref{eq:bounds}.
\end{proof}

\begin{proof}[Proof of Corollary~\ref{cor:fixed-compactness}]
Let $z$ be a minimizer at $(\lambda,\varepsilon)$. The derivative in $t$ of the four constraints at $\Gamma_z(\one)$ is $D^2J_z(\one)$. Its inverse is uniformly bounded by Lemma~\ref{lem:fiber}. In a fixed neighborhood of $\one$ the first two amplitude derivatives of the constraints and their parameter derivatives are uniformly bounded by~\eqref{eq:bounds} and the formula for $J_z$. To see that the projection radius is uniform, denote the perturbed constraint map in $t$ by $G_{\rm new}$ and write $M=D^2J_z(\one)$. On a ball of radius $d$ around $\one$ the map $t\mapsto t-M^{-1}G_{\rm new}(t)$ has derivative bounded by $C(d+|\delta\lambda|+|\delta\varepsilon|)$. Its displacement at $\one$ is at most $C(|\delta\lambda|+|\delta\varepsilon|)$. Choose $d<1/2$ and then the parameter increments so that the derivative bound is below $1/2$ and this displacement is below $d/2$. The map contracts the closed ball into itself. Its fixed point satisfies
\[
 t=\one+O(|\delta\lambda|+|\delta\varepsilon|),\qquad
 \Gamma_z(t)\in\Neh_{\lambda+\delta\lambda,\varepsilon+\delta\varepsilon}.
\]
Evaluating the new action at this pair gives
\begin{equation}\label{eq:projectupper}
 m_{\varepsilon+\delta\varepsilon}(\lambda+\delta\lambda)
 \leq m_\varepsilon(\lambda)+C(|\delta\lambda|+|\delta\varepsilon|).
\end{equation}

Let $z_n$ be minimizers at $(\lambda_n,\varepsilon_n)\to(\lambda,\varepsilon)$. Theorem~\ref{thm:fixed} and~\eqref{eq:coercive} give~\eqref{eq:globalPS} and boundedness. As in the proof of that theorem, Lemma~\ref{lem:signs} and the limiting equations put the weak limit $z_*$ on $\Neh_{\lambda,\varepsilon}$. Along the subsequence in Theorem~\ref{thm:global},~\eqref{eq:projectupper} gives
\[
 m_\varepsilon(\lambda)\geq\lim_n m_{\varepsilon_n}(\lambda_n)
 =\A_{\lambda,\varepsilon}(z_*)+\sum_{\ell=1}^{L_*}\mathcal J_\varepsilon(W^\ell)
 \geq m_\varepsilon(\lambda).
\]
Thus $z_*$ is a minimizer and no critical profile occurs. The positive frequencies give strong convergence in $\X$. The argument applies to every subsequence, proving convergence of the levels. For fixed $\varepsilon$, interchanging the two frequencies in~\eqref{eq:projectupper} gives the Lipschitz estimate. The choice of $K'$ in the proof of Theorem~\ref{thm:fixed} permits this comparison also near the boundary of $K$.
\end{proof}

\section{Prescribed masses and global least stationary energy}\label{sec:mass}
The scalar mass law and a localization estimate for the frequencies yield the prescribed mass states and their least energy characterization.

\begin{lemma}\label{lem:scalar}
For $2<r<2_s^*$ and $\mu,\ell>0$, the scalar nodal minimum $d_{r,\mu}(\ell)$ is positive and attained. Every minimizer is a radial nodal action ground state. If
$\sigma_r=\frac{2}{r-2}-\frac{N}{2s}$, then
\begin{equation}\label{eq:scalarlaw}
d_{r,\mu}(\ell)=d_{r,\mu}(1)\ell^{1+\sigma_r},\qquad
\|w\|_2^2=2(1+\sigma_r)d_{r,\mu}(1)\ell^{\sigma_r}
\end{equation}
for every minimizer $w$ at frequency $\ell$.
\end{lemma}
\begin{proof}
At $\varepsilon=0$ the vector nodal set is the product of the two scalar nodal sets. Both scalar infima are finite and positive: the two amplitude version of~\eqref{eq:uncoupledfiber} gives nonemptiness, while the scalar form of~\eqref{eq:coercive} gives a positive lower bound. Theorem~\ref{thm:fixed} gives attainment of their sum. Each component must minimize its scalar action; otherwise a scalar competitor would lower the sum. Choosing $p=r$ and $\mu_1=\mu$ proves the assertion for any $r,\mu$. The same theorem gives the full scalar equation, and Corollary~\ref{cor:fixed-compactness} gives compactness along positive frequency sequences.

For a scalar function $w$, define
\[
w_\ell(x)=\ell^{\frac1{r-2}}w(\ell^{\frac1{2s}}x).
\]
Direct changes of variables give
\begin{align*}
[w_\ell]_s^2&=\ell^{1+\sigma_r}[w]_s^2,&
\ell\|w_\ell\|_2^2&=\ell^{1+\sigma_r}\|w\|_2^2,\\
\|w_\ell\|_r^r&=\ell^{1+\sigma_r}\|w\|_r^r,&
C_{w_\ell}&=\ell^{1+\sigma_r}C_w.
\end{align*}
The map bijects the two nodal sets, and
\[
I_{r,\mu,\ell}(w_\ell)=\ell^{1+\sigma_r}I_{r,\mu,1}(w).
\]
Taking infima proves the first identity in~\eqref{eq:scalarlaw}.

Its derivative determines the mass of each minimizer. Given a minimizer $w$ at $\ell$, vary the frequency to $\ell+\delta$ and project its two signs by the implicit function theorem. The amplitude changes are $O(|\delta|)$, and the first amplitude derivatives of the action vanish. Hence
\[
d_{r,\mu}(\ell+\delta)\leq d_{r,\mu}(\ell)+\frac\delta2\|w\|_2^2+O(\delta^2).
\]
The explicit level is differentiable. Divide by positive $\delta$ and let $\delta\downarrow0$ to get $d_{r,\mu}'(\ell)\leq\frac12\|w\|_2^2$. Divide by negative $\delta$ and let $\delta\uparrow0$ to get the opposite inequality. Differentiating the first identity proves the second one.
\end{proof}

The scalar mass identities give the following decoupled mass functions:
\begin{equation}\label{eq:M0}
M_1^0(\ell)=2(1+\sigma_1)d_1\ell^{\sigma_1},\qquad
M_2^0(\ell)=2(1+\sigma_2)d_2\ell^{\sigma_2}.
\end{equation}
The Sobolev subcritical inequalities give $1+\sigma_j>0$. If $\sigma_1\sigma_2\ne0$, solving $M_1^0(\lambda_1^0)=a$ and $M_2^0(\lambda_2^0)=b$ yields the frequencies in~\eqref{eq:lambda0}.

The following comparison will be used for the mass selection and the asymptotic expansion.
\begin{lemma}\label{lem:perturbation}
Uniformly for $\lambda\in K$ and small $\varepsilon\geq0$,
\begin{equation}\label{eq:leveldifference}
m_0(\lambda)=d_1\lambda_1^{1+\sigma_1}+d_2\lambda_2^{1+\sigma_2},
\qquad |m_\varepsilon(\lambda)-m_0(\lambda)|\leq C_K\varepsilon.
\end{equation}
If $\varepsilon_n\to0$, $\lambda_n\to\lambda\in K$, and $z_n$ minimizes $m_{\varepsilon_n}(\lambda_n)$, then a subsequence converges strongly to a product of scalar radial nodal action ground states at $\lambda$.
\end{lemma}
\begin{proof}
The first identity follows from Lemma~\ref{lem:scalar}. Starting from a minimizer at $\varepsilon=0$, the uniform amplitude projection in the proof of Corollary~\ref{cor:fixed-compactness} produces a point of $\Neh_{\lambda,\varepsilon}$ with amplitudes $\one+O(\varepsilon)$. The Hartree integral is uniformly bounded, so its action differs from $m_0(\lambda)$ by $O(\varepsilon)$. This gives $m_\varepsilon\leq m_0+C_K\varepsilon$.

Conversely, projecting a minimizer at $\varepsilon$ onto $\Neh_{\lambda,0}$ gives amplitudes $\one+O(\varepsilon)$ and $m_0\leq m_\varepsilon+C_K\varepsilon$. Together these bounds prove~\eqref{eq:leveldifference}.

For the last assertion, take a compact positive rectangle containing $K$ in its interior. Corollary~\ref{cor:fixed-compactness} on this rectangle gives strong convergence along a subsequence to a minimizer at $(\lambda,0)$. At zero coupling the two constraints for each component are independent of the other component and the actions add. Lemma~\ref{lem:scalar} therefore gives the assertion.
\end{proof}

\begin{lemma}\label{lem:envelope}
For every minimizer $z=(u,v)$ at $(\lambda,\varepsilon)$ and every sufficiently small frequency increment $k=(k_1,k_2)$ with $\lambda+k\in K$,
\begin{equation}\label{eq:envelope}
m_\varepsilon(\lambda+k)\leq m_\varepsilon(\lambda)
+\frac12(k_1\|u\|_2^2+k_2\|v\|_2^2)+C|k|^2.
\end{equation}
The constant is uniform for the minimizers and the parameters in the preceding compact ranges.
\end{lemma}
\begin{proof}
By Lemma~\ref{lem:fiber} and the uniform sign bounds, the amplitude Jacobian at $(k,t)=(0,\one)$ has a uniformly bounded inverse, and the frequency derivatives are uniformly bounded. The implicit function theorem gives $t(k)=\one+O(|k|)$ such that $\Gamma_z(t(k))\in\Neh_{\lambda+k,\varepsilon}$.

Since $\nabla J_z(\one)=0$, Taylor expansion gives
\[
\A_{\lambda,\varepsilon}(\Gamma_z(t(k)))=\A_{\lambda,\varepsilon}(z)+O(|k|^2).
\]
The disjoint supports of the sign parts give
\[
\|(\Gamma_z(t(k)))_j\|_2^2=\|u_j\|_2^2+O(|k|),\qquad j=1,2,
\]
where $(u_1,u_2)=(u,v)$.
The exact action difference between the two frequencies is one half the frequency increment times these two masses. Taking the infimum at the new frequency proves~\eqref{eq:envelope}.
\end{proof}

\begin{lemma}\label{lem:exactmass}
If $\lambda\in\operatorname{int}K$ minimizes $F_{\varepsilon,a,b}$ on a neighborhood of $\lambda$, then every minimizer of $m_\varepsilon(\lambda)$ has masses $(a,b)$. Moreover, $m_\varepsilon$ is differentiable at $\lambda$ and $2\nabla m_\varepsilon(\lambda)=(a,b)$.
\end{lemma}
\begin{proof}
Fix any minimizer $(u,v)$ at $\lambda$. Minimality on a neighborhood and~\eqref{eq:envelope} yield
\begin{equation}\label{eq:squeeze}
0\leq F_{\varepsilon,a,b}(\lambda+k)-F_{\varepsilon,a,b}(\lambda)
\leq\frac12k_1(\|u\|_2^2-a)+\frac12k_2(\|v\|_2^2-b)+C|k|^2.
\end{equation}
Taking $k=(\pm t,0)$ and $k=(0,\pm t)$, dividing by $t>0$ and letting $t\downarrow0$ gives
\[
\|u\|_2^2=a,\qquad \|v\|_2^2=b.
\]
Substitution into~\eqref{eq:squeeze} yields
\[
0\leq m_\varepsilon(\lambda+k)-m_\varepsilon(\lambda)-\frac12(ak_1+bk_2)\leq C|k|^2.
\]
This establishes differentiability and the gradient formula.
\end{proof}

We now compare scalar stationary energies for both signs of $\sigma_r$. This comparison will also be used in Section~\ref{sec:supercritical}. For $2<r<2_s^*$ with $r\ne p_c$, the scalar energy is
\[
E_{r,\mu}(w)=\frac12[w]_s^2-\frac\mu r\|w\|_r^r.
\]
Write $d=d_{r,\mu}(1)$ and $\sigma=2/(r-2)-N/(2s)\ne0$. The Sobolev subcritical condition gives $1+\sigma>0$. Define
\begin{equation}\label{eq:scalarnormalizedenergy}
e_{r,\mu}(m)=-\sigma d\left(\frac{m}{2(1+\sigma)d}\right)^{\frac{1+\sigma}{\sigma}}.
\end{equation}
This is the least energy among scalar radial nodal solutions of mass $m$ at any positive frequency. Indeed, for any such solution $w$ at frequency $\ell$, the scalar Nehari and Pohozaev identities give
\[
\|w\|_2^2=\frac{2(1+\sigma)}\ell I_{r,\mu,\ell}(w),\qquad
E_{r,\mu}(w)=-\sigma I_{r,\mu,\ell}(w).
\]
Rescale $w$ to frequency one and denote its action there by $d_w\geq d$. Then
\[
m=2(1+\sigma)d_w\ell^\sigma,\qquad
E_{r,\mu}(w)=-\sigma\left(\frac{m}{2(1+\sigma)}\right)^{\frac{1+\sigma}{\sigma}}d_w^{-1/\sigma}.
\]
For $t>0$, the derivative of $-\sigma t^{-1/\sigma}$ is $t^{-1/\sigma-1}>0$. Thus $d_w\geq d$ gives $E_{r,\mu}(w)\geq e_{r,\mu}(m)$ for either sign of $\sigma$. In particular $e_{r,\mu}(m)<0$ for $r<p_c$ and $e_{r,\mu}(m)>0$ for $r>p_c$. Equality holds precisely when the rescaled profile is a scalar nodal action minimizer. Scaling a minimizer supplies equality for every $m>0$.

\begin{lemma}\label{lem:allfrequencylocalization}
Assume~\eqref{hyp:H} and~\eqref{hyp:M} and let $\mathcal M$ be the mass rectangle fixed in the introduction. Set
\[
e_1(a)=e_{p,\mu_1}(a),\qquad e_2(b)=e_{q,\mu_2}(b),\qquad e_0(a,b)=e_1(a)+e_2(b).
\]
There exist $\delta>0$, $\varepsilon_0>0$ and $0<l<L$ such that every $U\in\mathcal K_{a,b}^{\rm nod}(\varepsilon)$ with $(a,b)\in\mathcal M$, $0\leq\varepsilon<\varepsilon_0$ and
\begin{equation}\label{eq:lowenergywindow}
\E_\varepsilon(U)\leq e_0(a,b)+\delta
\end{equation}
has both frequencies in $[l,L]$.
\end{lemma}
\begin{proof}
Choose $\delta>0$ such that $4\delta\leq\min\{-e_1(a),-e_2(b):(a,b)\in\mathcal M\}$. Lemma~\ref{lem:globalpohozaev} bounds the $H^s$ norms and both frequencies from above, uniformly for $\varepsilon\leq1$. If the claimed lower bound failed near zero coupling, there would be solutions $U_n=(u_n,v_n)$ satisfying~\eqref{eq:lowenergywindow}, with $\varepsilon_n\to0$ and at least one frequency tending to zero. Write $u_{1,n}=u_n$ and $u_{2,n}=v_n$. Extract a subsequence such that
\[
(a_n,b_n)\to(a,b)\in\mathcal M,\quad
\lambda_{j,n}\to\ell_j\geq0,\quad
U_n\rightharpoonup(w_1,w_2)\text{ in }\X.
\]
Theorem~\ref{thm:global} applies with $\varepsilon=0$ and $\lambda=(\ell_1,\ell_2)$. There are no critical profiles and~\eqref{eq:stronghomogeneous} gives $[u_{j,n}-w_j]_s\to0$. The limiting equations are
\begin{equation}\label{eq:decoupledfrequency}
 (-\Delta)^s w_j+\ell_j w_j=\mu_j|w_j|^{r_j-2}w_j,\qquad j=1,2.
\end{equation}
If $\ell_j=0$, testing by $w_j$ and applying Lemma~\ref{lem:globalpohozaev} to the scalar solution with the other entry zero gives
\[
 [w_j]_s^2=\mu_j\|w_j\|_{r_j}^{r_j}
 =\delta_{r_j}\mu_j\|w_j\|_{r_j}^{r_j},\qquad
 \delta_{r_j}=\frac{N(r_j-2)}{2sr_j}<1.
\]
Thus $w_j=0$ and the kinetic and power terms of this component tend to zero.

If $\ell_j>0$, Theorem~\ref{thm:global} gives $\nu_j=0$ in~\eqref{eq:signedmasses}. Hence $u_{j,n}\to w_j$ in $H^s$ with the full limiting mass. To prove that both signs persist, put $A_{j,\pm}=[u_{j,n}^\pm]_s^2+\lambda_{j,n}\|u_{j,n}^\pm\|_2^2$. Testing with the corresponding signed parts and using~\eqref{eq:HLS} and boundedness gives
\[
\mu_j\|u_{j,n}^\pm\|_{r_j}^{r_j}\geq A_{j,\pm}-C\varepsilon_n A_{j,\pm}^{h/2}\geq\tfrac12 A_{j,\pm},\qquad
\mu_j\|u_{j,n}^\pm\|_{r_j}^{r_j}\leq C A_{j,\pm}^{r_j/2}.
\]
Since $r_j>2$, both sign integrals are bounded away from zero. The limit is therefore nodal and has energy at least $e_j(m)$, where $m=a$ for $j=1$ and $m=b$ for $j=2$.

Relabel the components so that $\ell_1=0$. By~\eqref{eq:energyprofiles}, the limiting energy is at least $e_2(b)$ if $\ell_2>0$. If $\ell_2=0$, it is zero and hence also at least $e_2(b)$. On the other hand,~\eqref{eq:lowenergywindow} gives
\[
\limsup_{n\to\infty}\E_{\varepsilon_n}(U_n)
\leq e_1(a)+e_2(b)+\delta\leq e_2(b)-3\delta,
\]
a contradiction.
\end{proof}

\begin{samepage}
\begin{proposition}\label{prop:mass-selection}
Assume~\eqref{hyp:H} and~\eqref{hyp:M}. There exist a compact rectangle $K\Subset(0,\infty)^2$ and $\varepsilon_{\mathcal M}>0$ such that, for every $(a,b)\in\mathcal M$ and $0\leq\varepsilon<\varepsilon_{\mathcal M}$, the following statements hold.
\begin{enumerate}
\item The function $F_{\varepsilon,a,b}$ attains its minimum on $K$, and every minimizer $\lambda_\varepsilon$ lies in $\operatorname{int}K$. The action level is differentiable at $\lambda_\varepsilon$, with
\begin{equation}\label{eq:gradient}
2\nabla m_\varepsilon(\lambda_\varepsilon)=(a,b).
\end{equation}
Every action minimizer at $\lambda_\varepsilon$ solves~\eqref{eq:system}, has masses $(a,b)$, and is a radial nodal action ground state at that frequency.
\item The infimum of the energy on $\mathcal K_{a,b}^{\rm nod}(\varepsilon)$ is attained, and
\begin{equation}\label{eq:globalnodalenergy}
-\infty<e_\varepsilon^{\rm nod}(a,b)
=\min_{\lambda\in K}F_{\varepsilon,a,b}(\lambda)<0.
\end{equation}
The complete set of energy minimizers equals
\[
\bigcup_{\lambda\in\operatorname*{argmin}_{K}F_{\varepsilon,a,b}}
\{U\in\Neh_{\lambda,\varepsilon}:\A_{\lambda,\varepsilon}(U)=m_\varepsilon(\lambda)\}.
\]
\end{enumerate}
\end{proposition}
\end{samepage}
The frequency comparison first identifies the prescribed masses. The preceding energy and frequency bounds then give the comparison with all radial nodal standing waves at positive frequencies.
\begin{proof}
Under~\eqref{hyp:M}, $\sigma_1,\sigma_2>0$. Hence the functions in~\eqref{eq:M0} increase continuously from zero to infinity. Choose $0<\ell_j<L_j$, $j=1,2$, so that
\begin{align*}
M_1^0(\ell_1)&<a_-,&M_1^0(L_1)&>a_+,\\
M_2^0(\ell_2)&<b_-,&M_2^0(L_2)&>b_+.
\end{align*}
Let $K=[\ell_1,L_1]\times[\ell_2,L_2]$. By~\eqref{eq:F},~\eqref{eq:M0} and~\eqref{eq:leveldifference},
\[
\partial_{\lambda_1}F_{0,a,b}=\frac{M_1^0(\lambda_1)-a}{2},
\qquad
\partial_{\lambda_2}F_{0,a,b}=\frac{M_2^0(\lambda_2)-b}{2}.
\]
They vanish exactly at the point $\lambda^0$ in~\eqref{eq:lambda0}, which is the unique minimum. These points stay a positive uniform distance from $\partial K$. The Hessian is diagonal, with entries
\[
d_j\sigma_j(1+\sigma_j)\lambda_j^{\sigma_j-1}>0,
\]
so $D^2F_{0,a,b}\geq c I_2$ on $K$ for some $c>0$ independent of $(a,b)\in\mathcal M$. Thus there is $\delta_{\rm bd}>0$ such that
\begin{equation}\label{eq:boundarygap}
\min_{\partial K}F_{0,a,b}\geq F_{0,a,b}(\lambda^0)+\delta_{\rm bd}
\end{equation}
uniformly over all target masses.

Choose $\varepsilon_{\mathcal M}$ to satisfy all restrictions for $K$ in Theorem~\ref{thm:fixed}, and also $2C_K\varepsilon_{\mathcal M}<\delta_{\rm bd}$. By continuity the perturbed function attains its minimum on $K$. On $\partial K$,~\eqref{eq:leveldifference} and~\eqref{eq:boundarygap} give
\[
F_{\varepsilon,a,b}(\lambda)
\geq F_{\varepsilon,a,b}(\lambda^0)+\delta_{\rm bd}-2C_K\varepsilon
>F_{\varepsilon,a,b}(\lambda^0).
\]
Every minimizer $\lambda_\varepsilon$ lies in $\operatorname{int}K$. By Lemma~\ref{lem:exactmass},
\[
\|u\|_2^2=a,\qquad \|v\|_2^2=b,\qquad
2\nabla m_\varepsilon(\lambda_\varepsilon)=(a,b)
\]
for every action minimizer at that frequency. Theorem~\ref{thm:fixed} gives the weak equations and the least action property.

Strong convexity and minimality imply
\begin{equation}\label{eq:freqrateproof}
\frac c2|\lambda_\varepsilon-\lambda^0|^2
\leq F_{0,a,b}(\lambda_\varepsilon)-F_{0,a,b}(\lambda^0)
\leq2C_K\varepsilon.
\end{equation}
The estimate is uniform over $(a,b)\in\mathcal M$ and over the minimizing frequencies.

We now compare the energy with that of every radial nodal standing wave at positive frequencies. Let $K$ be the rectangle chosen above. Let $\delta_*,l,L$ be the constants supplied by Lemma~\ref{lem:allfrequencylocalization}. Choose a larger compact positive rectangle $\widehat K$ containing $K$ and $[l,L]^2$ in its interior. Apply the fixed frequency existence and uniform level comparison theorems on $\widehat K$, decreasing the common coefficient threshold accordingly.

The decoupled function $F_{0,a,b}$ has its unique global minimum at $\lambda^0(a,b)$ on the entire positive frequency quadrant, with value $e_0(a,b)$. These points remain uniformly inside $K$. Compactness therefore gives a uniform positive gap
\[
\inf_{\widehat K\setminus\operatorname{int}K}F_{0,a,b}>e_0(a,b)+c_0
\]
for some $c_0>0$. Uniform convergence $F_{\varepsilon,a,b}\to F_{0,a,b}$ on $\widehat K$ shows that all minimizers on $\widehat K$ lie in $\operatorname{int}K$ and
\[
\min_{\widehat K}F_{\varepsilon,a,b}=\min_KF_{\varepsilon,a,b}=:e_*.
\]
The construction above supplies a stationary nodal pair with the exact masses and energy $e_*$. Also $e_*=e_0(a,b)+O(\varepsilon)$, so $e_*<0$ and $e_*\leq e_0(a,b)+\delta_*$ for small $\varepsilon$.

Let $W\in\mathcal K_{a,b}^{\rm nod}(\varepsilon)$ satisfy $\E_\varepsilon(W)\leq e_*$. Lemma~\ref{lem:allfrequencylocalization} puts its frequency $\lambda(W)$ in $\widehat K$. Since $W$ solves the equation, all four nodal Nehari identities hold, and hence
\[
\begin{split}
\E_\varepsilon(W)
&=\A_{\lambda(W),\varepsilon}(W)-\frac{a\lambda_1(W)+b\lambda_2(W)}2\\
&\geq m_\varepsilon(\lambda(W))-\frac{a\lambda_1(W)+b\lambda_2(W)}2
\geq\min_{\widehat K}F_{\varepsilon,a,b}=e_*.
\end{split}
\]
This proves global attainment. If equality holds, both inequalities must be equalities: $W$ is an action minimizer at its own frequency, and that frequency minimizes $F$ on $\widehat K$, hence on $K$. Conversely every action minimizer at a selected frequency has the exact masses and energy $e_*$. This proves the set equality.
\end{proof}

\begin{proof}[Proof of Theorem~\ref{thm:mass}]
Every radial nodal action ground state belongs to $\Neh_{\lambda,\varepsilon}$ by testing the equations against its four sign parts. Theorem~\ref{thm:fixed} identifies these ground states with the minimizers of the action on $\Neh_{\lambda,\varepsilon}$. Proposition~\ref{prop:mass-selection} gives all assertions, including the prescribed masses and the characterization of the least energy states.
\end{proof}

\begin{proof}[Proof of Corollary~\ref{cor:mass-asymptotic}]
Estimate~\eqref{eq:freqrateproof} gives $\lambda_\varepsilon\to\lambda^0$ uniformly over $\mathcal M$ and the minimizing frequencies. Fix $(a,b)$, choose $\varepsilon_n\downarrow0$, and let $U_n$ be any sequence of action ground states at the selected frequencies $\lambda_{\varepsilon_n}$. By Lemma~\ref{lem:perturbation}, a subsequence converges strongly in $H^s(\R^N)^2$ to a pair of scalar radial nodal action ground states at $\lambda^0$. The prescribed masses pass to the limit by strong $L^2$ convergence.
\end{proof}

\section{Prescribed masses with a mass supercritical power}\label{sec:supercritical}
Scalar nondegeneracy and action compactness yield a prescribed mass branch in the mass supercritical range.

\begin{proposition}\label{prop:scalar-near-one}
Fix $N=3$, $2<r<6$ and $\mu>0$. There exists $s_r<1$ such that, for every $s\in(s_r,1]$, the scalar radial nodal action minimizer $w_s$ of $I_{r,\mu,1}$ is unique up to multiplication by $-1$, and
\[
\ker_{H^s_{\rm rad}}\bigl((-\Delta)^s+1-(r-1)\mu|w_s|^{r-2}\bigr)=\{0\}.
\]
The same assertion holds at any fixed positive frequency by scaling. The threshold may be chosen depending on $r$ alone, since the coefficient $\mu$ is removed by multiplying the profile by $\mu^{-1/(r-2)}$.
\end{proposition}
\begin{proof}
For fixed $r,\mu$, write $d_s$ in this proof for the scalar nodal level at frequency one and order $s$. At $s=1$ a radial nodal minimizer has exactly two nodal domains. Indeed, the restriction of the profile to each nodal domain, extended by zero, belongs to $H^1$. Testing the equation by this restriction gives the Nehari identity on that domain. Retaining one positive and one negative domain would therefore give an admissible competitor, and each discarded domain would lower the action by $(1/2-1/r)\mu$ times its positive $L^r$ integral. Each zero at positive radius is simple by uniqueness for the radial equation. The profile thus has exactly one node.

After multiplication by $\mu^{1/(r-2)}$, its radial equation is the one considered by Tang~\cite{Tang2026} with power exponent $r-1\in(1,5)$. Fix the sign to make the central value positive. Tang proves uniqueness for one node and verifies divergence in absolute value of the variation with respect to the central value at infinity~\cite[Theorem 1, Lemma 3.1(b) and Section 5.8]{Tang2026}. A radial $H^1$ kernel vector is regular at the origin by elliptic regularity and has zero radial derivative there. The linear radial initial value problem therefore identifies it with a multiple of this variation. A nonzero multiple cannot be in $L^2$. Since the potential is bounded and vanishes at infinity, it is compact from $H^1_{\rm rad}$ to $H^{-1}_{\rm rad}$ by cutoff and local compactness. Hence the linearization is an isomorphism between these spaces.

Fix $t,s_0$ with $1/2<t<s_0<1$ and $r<2_t^*$. Set $Y=H^t_{\rm rad}$, $R_s=(( -\Delta)^s+1)^{-1}$ and $\Phi_s(w)=w-R_s(\mu|w|^{r-2}w)$. The power map is $C^1$ from $Y$ to $H^{-t}_{\rm rad}$, and
\[
\|R_s-R_1\|_{H^{-t}\to H^t}
=\sup_{\xi}(1+|\xi|^2)^t\left|\frac1{1+|\xi|^{2s}}-\frac1{1+|\xi|^2}\right|\longrightarrow0.
\]
Indeed the convergence is uniform on bounded frequency balls, while the tail is bounded uniformly by a multiple of $|\xi|^{2t-2s_0}$. If $w_1$ is the nodal minimizer at $s=1$, $D\Phi_1(w_1)=I-R_1V_1$, with $V_1=(r-1)\mu|w_1|^{r-2}$, is a compact perturbation of the identity. Indeed, the potential is compact from $Y$ to $H^{-t}_{\rm rad}$ by the same cutoff argument. A kernel element belongs to $H^2$ by the resolvent equation since $V_1$ is bounded. It vanishes by the preceding radial result. Thus the parameter dependent implicit function theorem gives a unique nearby solution $w_s\in Y$, with $w_s\to w_1$ in $Y$, and $D\Phi_s(w_s)$ remains invertible. The equation improves $w_s$ to $H^{2s-t}\subset H^s$.

It remains to show that this nearby branch contains every nodal action minimizer. Let $s_n\uparrow1$ with $s_n\geq s_0$ and let $v_n$ be arbitrary scalar radial nodal minimizers at frequency one. Project the two sign parts of $w_1$ onto the nodal Nehari set at $s_n$ by two amplitudes tending to one. This is possible by the finite dimensional implicit function theorem: at $s=1$ the amplitude Jacobian is diagonal and strictly negative. Continuity of the quadratic form then yields $\limsup_n d_{s_n}\leq d_1$. Testing the equation against $v_n$ gives
\[
\|v_n\|_{s_n,1}^2=\mu\|v_n\|_r^r,\qquad
d_{s_n}=\left(\frac12-\frac1r\right)\mu\|v_n\|_r^r,
\]
so $v_n$ is uniformly bounded in $H^{s_0}$. The two sign constraints and a uniform Sobolev inequality give $\|v_n^\pm\|_r\geq c>0$. Radial compactness yields $v_n\to v$ in $L^r$ along a subsequence. The nonlinearities therefore converge in $H^{-t}$, and the resolvent identity gives strong $H^t$ convergence and the equation $v=R_1(\mu|v|^{r-2}v)$. In particular $v\in H^{2-t}\subset H^1$ and both its signs survive. Its action is the limit of $d_{s_n}$ and is at least $d_1$; the upper bound forces equality. By uniqueness at $s=1$, $v=\pm w_1$.

Thus all minimizers at $s$ sufficiently close to one, after changing sign if needed, enter the implicit function neighborhood and coincide with $w_s$. Finally a radial kernel vector of the linearization at $w_s$ also lies in the kernel of the invertible $D\Phi_s(w_s)$, so it vanishes. This proves the proposition.
\end{proof}

\begin{proposition}\label{prop:supercritical-compactness}
Assume~\eqref{hyp:H} and~\eqref{hyp:U}, and suppose that $p,q\ne p_c$. Write $(r_1,r_2)=(p,q)$ and $e_j(m)=e_{r_j,\mu_j}(m)$, with $e_{r,\mu}$ defined in~\eqref{eq:scalarnormalizedenergy}. Let $(a_n,b_n)\to(a,b)$ in $(0,\infty)^2$, $\varepsilon_n\downarrow0$, and let $U_n=(u_n,v_n)\in\mathcal K^{\rm nod}_{a_n,b_n}(\varepsilon_n)$ satisfy
\[
\limsup_{n\to\infty}\E_{\varepsilon_n}(U_n)\leq e_1(a)+e_2(b).
\]
Then, along a subsequence, $U_n$ converges strongly in $H^s(\R^3)^2$ to a pair of scalar radial nodal action minimizers with masses $(a,b)$. Their frequencies are the values $\lambda^0$ in~\eqref{eq:lambda0}, and the frequencies of $U_n$ converge to $\lambda^0$.
\end{proposition}
\begin{proof}
Write $u_{1,n}=u_n$, $u_{2,n}=v_n$, $m_{1,n}=a_n$ and $m_{2,n}=b_n$. For $j=1,2$, put
\[
T_{j,n}=[u_{j,n}]_s^2,\quad B_{j,n}=\mu_j\|u_{j,n}\|_{r_j}^{r_j},\quad
\delta_j=\frac{3(r_j-2)}{2sr_j},\quad
\alpha_j=\frac{3(r_j-2)}{4s}.
\]
Set $T_n=T_{1,n}+T_{2,n}$. By~\eqref{eq:globalpohozaev},
\begin{align}
T_n&=\delta_1B_{1,n}+\delta_2B_{2,n}+\varepsilon_nH(U_n),\label{eq:supercrit-pohoz}\\
\E_{\varepsilon_n}(U_n)
&=\left(\frac{\delta_1}{2}-\frac1p\right)B_{1,n}
 +\left(\frac{\delta_2}{2}-\frac1q\right)B_{2,n}
 +\frac{h-1}{2h}\varepsilon_nH(U_n).\label{eq:supercrit-energy}
\end{align}
The Gagliardo and Nirenberg inequality and the bounded masses give $B_{j,n}\leq C T_{j,n}^{\alpha_j}$. A power is mass supercritical exactly when $\alpha_j>1$; in that case $\delta_j/2-1/r_j>0$.

If both powers are mass supercritical, the two identities above give $\E_{\varepsilon_n}(U_n)\geq cT_n$ for some $c>0$. Otherwise one power is mass subcritical and the other is mass supercritical. Denote their indices by $j_-$ and $j_+$, respectively. Since $H\geq0$, choose
\[
0<c\leq\min\left\{\frac12-\frac1{r_{j_+}\delta_{j_+}},\frac{h-1}{2h}\right\}.
\]
Equations~\eqref{eq:supercrit-pohoz} and~\eqref{eq:supercrit-energy} then yield
\[
\E_{\varepsilon_n}(U_n)\geq cT_n-CB_{j_-,n}
\geq cT_n-CT_n^{\alpha_{j_-}},\qquad \alpha_{j_-}<1.
\]
The assumed upper energy bound therefore bounds $T_n$ in both cases. Together with the mass bounds this gives boundedness in $H^s(\R^3)^2$. Testing each equation by its component and using the HLS inequality shows that the two positive frequencies are bounded above.

After passing to a subsequence, let $\lambda_{j,n}\to\ell_j\geq0$. Each $U_n$ is a full weak solution, so its action derivative vanishes. We apply Theorem~\ref{thm:global}(iii) with $\varepsilon=0$ and $\lambda=(\ell_1,\ell_2)$. There are no critical profiles and $\ell_j\nu_j=0$. Thus we obtain a pair $(w_1,w_2)$ solving~\eqref{eq:decoupledfrequency} and
\[
 [u_{j,n}-w_j]_s\to0,\qquad
 \ell_j\|u_{j,n}-w_j\|_2^2\to0,\qquad
 \E_{\varepsilon_n}(U_n)\to\sum_{j=1}^2 E_{r_j,\mu_j}(w_j).
\]
If $\ell_j=0$, the scalar identity in the proof of Lemma~\ref{lem:allfrequencylocalization} uses only $r_j<2_s^*$ and gives $w_j=0$. Hence $T_{j,n}\to0$.

This is impossible if $r_j>p_c$. Indeed, the Gagliardo and Nirenberg and HLS inequalities give, with $k\ne j$,
\[
T_{j,n}\leq C T_{j,n}^{\alpha_j}
+C\varepsilon_n\left(T_{j,n}^{h}+T_{j,n}^{h/2}T_{k,n}^{h/2}\right).
\]
Both components of $U_n$ change sign, so $T_{j,n}>0$. Dividing by $T_{j,n}$ and using $\alpha_j>1$ and $h>2$ gives a contradiction as $n\to\infty$. Thus any component with zero limiting frequency must be mass subcritical. There can be at most one such component.

When $\ell_j>0$, the convergence is strong in $H^s$ and the limiting mass is $a$ or $b$ according to the component. The sign estimates in the proof of Lemma~\ref{lem:allfrequencylocalization} use only $2<r_j<2_s^*$, $h>2$, $\varepsilon_n\to0$, the uniform $H^s$ bound and the positive lower bound on $\lambda_{j,n}$. They therefore apply here and give both signs in $w_j$. Its scalar energy is at least the corresponding value in~\eqref{eq:scalarnormalizedenergy}.

It remains to exclude the vanishing mass subcritical component. If $\ell_{j_-}=0$, then $T_{j_-,n}\to0$ and $\|u_{j_-,n}\|_{r_{j_-}}\to0$, whereas $\ell_{j_+}>0$ by the preceding argument. The critical interaction tends to zero, and consequently
\[
\lim_{n\to\infty}\E_{\varepsilon_n}(U_n)
=E_{r_{j_+},\mu_{j_+}}(w_{j_+})\geq e_{j_+}(m_{j_+}).
\]
Here $(m_1,m_2)=(a,b)$. But $e_{j_-}(m_{j_-})<0$, contrary to the assumed upper bound by $e_1(a)+e_2(b)$. Thus both limiting frequencies are positive, and both components converge strongly with their masses and signs.

The sum of the two limiting scalar energies is at most $e_1(a)+e_2(b)$, while each is at least its corresponding scalar minimum. Equality must hold in both comparisons. The equality case in~\eqref{eq:scalarnormalizedenergy} shows that $w_1,w_2$ are scalar nodal action minimizers. Their masses and the scalar mass law determine their frequencies as $\lambda^0$ in~\eqref{eq:lambda0}.
\end{proof}

The scalar nondegeneracy also gives the following conditional result for every admissible fractional order, including orders outside the range covered by Proposition~\ref{prop:scalar-near-one}.
\begin{proposition}\label{prop:conditional-supercritical}
Assume~\eqref{hyp:H} and~\eqref{hyp:U}, and suppose that $p,q\ne p_c$. For $j=1,2$, let $w_j$ be a scalar radial nodal action minimizer of $I_{r_j,\mu_j,1}$, where $(r_1,r_2)=(p,q)$. Assume that each $w_j$ is unique up to sign and
\[
\ker_{H^s_{\rm rad}(\R^3)}\bigl((-\Delta)^s+1-(r_j-1)\mu_j|w_j|^{r_j-2}\bigr)=\{0\}.
\]
For every compact positive mass rectangle $\mathcal M$ there exists $\varepsilon_{\mathcal M}>0$ such that, for $(a,b)\in\mathcal M$ and $0\leq\varepsilon<\varepsilon_{\mathcal M}$, a radial nodal action ground state with masses $(a,b)$ and positive frequencies exists and attains $e_\varepsilon^{\rm nod}(a,b)$. Its frequencies converge uniformly to~\eqref{eq:lambda0} as $\varepsilon\downarrow0$.
\end{proposition}
\begin{proof}
Write $(r_1,r_2)=(p,q)$ and $(m_1,m_2)=(a,b)$. Since $r_j\ne2+4s/3$, we have $\sigma_j\ne0$. The Sobolev subcritical inequalities also give $1+\sigma_j>0$, so the two limiting frequencies in~\eqref{eq:lambda0} are well defined and positive. Scaling the scalar minimizer $w_j$ to frequency $\lambda_j^0$ gives
\[
w_{j,0}(x)=(\lambda_j^0)^{\frac1{r_j-2}}
 w_j\bigl((\lambda_j^0)^{\frac1{2s}}x\bigr),\qquad
\|w_{j,0}\|_2^2=m_j,
\]
where the mass identity follows from~\eqref{eq:scalarlaw}.

Let $L_{j,0}$ be the radial linearization at $w_{j,0}$. Scaling transfers the assumed triviality of its kernel from frequency one to $\lambda_j^0$. Its potential is a compact perturbation of $(-\Delta)^s+\lambda_j^0$ from $H^s_{\rm rad}$ to $H^{-s}_{\rm rad}$, because the scalar profile is bounded and tends to zero at infinity. The Fredholm alternative therefore makes $L_{j,0}$ an isomorphism between these spaces.

Consider the stationary equations together with the two mass constraints as a map from $\X\times\mathbb R^2$ to $\X^*\times\mathbb R^2$. The map is continuously differentiable by the power estimates and Lemma~\ref{lem:lipschitz}. At $\varepsilon=0$, its derivative with respect to profiles and frequencies is the direct sum of the two maps
\[
(\xi,\nu)\longmapsto
\bigl(L_{j,0}\xi+\nu w_{j,0},\ 2\langle w_{j,0},\xi\rangle\bigr).
\]
To verify that each block is invertible, first apply the implicit function theorem to the scalar equation with the frequency as parameter. Its solution branch agrees, by uniqueness near $w_{j,0}$, with the continuously scaled profiles
\[
w_{j,\lambda}(x)=\lambda^{\frac1{r_j-2}}
 w_j\bigl(\lambda^{\frac1{2s}}x\bigr).
\]
Differentiating this branch at $\lambda_j^0$ gives a vector $z_j\in H^s_{\rm rad}$ such that
\[
L_{j,0}z_j=-w_{j,0},\qquad
2\langle w_{j,0},z_j\rangle
=\frac{\mathrm d}{\mathrm d\lambda}\bigg|_{\lambda=\lambda_j^0}
  \|w_{j,\lambda}\|_2^2
=\frac{\sigma_jm_j}{\lambda_j^0}\ne0.
\]
Here the last equality follows by differentiating the scalar mass law. Explicitly, given $(f,c)\in H^{-s}_{\rm rad}\times\mathbb R$, the equations
$L_{j,0}\xi+\nu w_{j,0}=f$ and $2\langle w_{j,0},\xi\rangle=c$ have the unique solution
\[
\nu=\frac{c-2\langle w_{j,0},L_{j,0}^{-1}f\rangle}
 {\sigma_jm_j/\lambda_j^0},\qquad
\xi=L_{j,0}^{-1}f+\nu z_j.
\]
The implicit function theorem thus produces, for small nonnegative $\varepsilon$, a stationary pair $U_\varepsilon$ at positive frequencies $\lambda_\varepsilon$, with both prescribed masses and
\[
U_\varepsilon\longrightarrow U_0=(w_{1,0},w_{2,0})
\quad\text{in }\X,\qquad
\lambda_\varepsilon\longrightarrow\lambda^0.
\]
Continuity of truncation preserves the four nonzero signs near $U_0$. For each component choose one representative of the two scalar minimizers at frequency one, and scale it to the frequency in~\eqref{eq:lambda0}. The resulting graph of $(U_0,\lambda^0)$ over $\mathcal M$ is compact. At each mass pair the implicit function theorem, with $(a,b,\varepsilon)$ as parameters, gives a local graph, which agrees at $\varepsilon=0$ with the fixed choice by local uniqueness. Cover $\mathcal M$ by finitely many smaller parameter neighborhoods whose closures lie in the original ones. Each graph converges uniformly to its zero coupling values on these closures. If agreement on overlaps failed for arbitrarily small $\varepsilon$, a sequence of offending masses would converge along a subsequence to a common mass pair. Both graph values would converge to the same point of the zero coupling graph, in contradiction with local uniqueness there. This gives a common threshold and uniform convergence.

It remains to identify $U_\varepsilon$ as an action minimizer. Choose a compact rectangle of positive frequencies containing all $\lambda^0(a,b)$, $(a,b)\in\mathcal M$, in its interior. For sufficiently small $\varepsilon$, Theorem~\ref{thm:fixed} supplies an action minimizer at $\lambda_\varepsilon$. Suppose, along a sequence with $\varepsilon\to0$ and masses in $\mathcal M$, that these minimizers do not approach the corresponding $U_0$ up to independent sign changes. After passing to a subsequence, the masses and frequencies converge. Lemma~\ref{lem:perturbation} then gives strong convergence to a product of scalar nodal action minimizers at the limiting frequencies. The assumed scalar uniqueness and the scaling law identify this product with $U_0$ up to independent signs, a contradiction.

The stationary equation at fixed frequencies has profile derivative $\operatorname{diag}(L_{1,0},L_{2,0})$ at $U_0$. The implicit function theorem therefore gives a unique solution in a neighborhood of $U_0$ at each nearby frequency. The action and equations are invariant under independent sign changes of the components, so the minimizer can be placed in this neighborhood and must equal $U_\varepsilon$. Hence $U_\varepsilon$ is a radial nodal action ground state with the required masses.

We now compare its energy with that of every radial nodal stationary solution with the same masses and positive frequencies. Suppose that the comparison fails uniformly over $\mathcal M$. There are $\varepsilon_n\downarrow0$, $(a_n,b_n)\to(a,b)$ in $\mathcal M$, branch states $U_n$, and competitors $W_n\in\mathcal K^{\rm nod}_{a_n,b_n}(\varepsilon_n)$ such that
\[
\E_{\varepsilon_n}(W_n)<\E_{\varepsilon_n}(U_n).
\]
The uniform convergence of the branch gives $U_n\to U_0$ in $\X$, and the energy of $U_0$ is $e_1(a)+e_2(b)$ by~\eqref{eq:scalarnormalizedenergy}. Proposition~\ref{prop:supercritical-compactness} therefore gives, along a subsequence, strong convergence of $W_n$ to a product of scalar nodal action minimizers with masses $(a,b)$, and convergence of their frequencies to $\lambda^0(a,b)$. Scalar uniqueness identifies that product with $U_0$ after independent changes of sign.

Both $U_n$ and the sign adjusted $W_n$ then solve the stationary equations with the same masses $(a_n,b_n)$ and parameter $\varepsilon_n$, and both lie in the implicit function neighborhood of $(U_0,\lambda^0(a,b))$. The uniqueness part of the mass constrained implicit function theorem gives $W_n=U_n$ up to those sign changes. Their energies are equal, a contradiction. Thus $U_\varepsilon$ has least energy, uniformly for masses in $\mathcal M$.
\end{proof}

\begin{proof}[Proof of Theorem~\ref{thm:mass-supercritical}]
For fixed $3<p,q<6$, choose $s_*<1$ larger than the two thresholds of Proposition~\ref{prop:scalar-near-one} and larger than $3/4$, $3/2-3/p$ and $3/2-3/q$. For the stated values of $s$ and $\eta$, conditions~\eqref{hyp:H} and~\eqref{hyp:U} hold. By Proposition~\ref{prop:scalar-near-one}, the scalar minimizers have the uniqueness and radial nondegeneracy required in Proposition~\ref{prop:conditional-supercritical}. We obtain a normalized nodal action ground state attaining the least stationary energy.

Fix $s,\eta$ and choose a compact positive rectangle $K$ containing $\lambda^0(\mathcal M)$ in its interior. By the uniform frequency convergence in Proposition~\ref{prop:conditional-supercritical}, there exists $\varepsilon_1>0$ such that all constructed frequencies belong to $K$ for $\varepsilon<\varepsilon_1$. Reduce the existence threshold to the minimum of that threshold, $\varepsilon_1$ and $\varepsilon_K^{\rm inst}$ from Theorem~\ref{thm:unconditional}. The normalized profiles are then action minimizers to which the escape conclusion~\eqref{eq:unconditionalescape} applies.
\end{proof}

\section{Quantitative estimates}\label{sec:quantitative}

We compare coupled and decoupled minimizers in both directions. Amplitude projection controls the comparison error, and compactness identifies the limiting profiles.

\begin{proof}[Proof of Theorem~\ref{thm:quantitative}]
\emph{Step 1: compactness and continuity of the coefficient.}
By Corollary~\ref{cor:fixed-compactness}, the sets of decoupled minimizers are compact in $\X$, including along converging frequency sequences. For $j=1,2$, with $(r_1,r_2)=(p,q)$, define
\[
(S_{j,\ell}w)(x)=\ell^{1/(r_j-2)}w(\ell^{1/(2s)}x).
\]
Lemma~\ref{lem:scalar} shows that $S_{j,\ell}$ maps $\mathcal G_{r_j,\mu_j}(1)$ bijectively onto $\mathcal G_{r_j,\mu_j}(\ell)$. Dilations are strongly continuous on $H^s$, jointly with the profile and uniformly on compact sets. Thus every $U\in\mathcal G_0(\lambda)$ can be approximated strongly by $U_n\in\mathcal G_0(\lambda_n)$ whenever $\lambda_n\to\lambda$. Continuity of $H$ in $\X$ now proves both existence of the maximum and continuity of $\mathcal C$: limits of maximizing profiles give the upper bound, and the scaled image of a maximizing profile gives the lower bound. Positivity follows from $\beta>0$ and $D(u,v)>0$ for two nonzero components.

\emph{Step 2: projection errors are of second order.}
Let $U_0\in\mathcal G_0(\lambda)$ maximize $H$. The uniform four amplitude projection gives $t_\varepsilon=\one+O(\varepsilon)$ with $\Gamma_{U_0}(t_\varepsilon)\in\Neh_{\lambda,\varepsilon}$. The first amplitude derivative of $\A_{\lambda,0}$ vanishes at $U_0$, so bounded second derivatives and the Lipschitz bound for $H$ yield
\begin{equation}\label{eq:firstorderupper}
m_\varepsilon(\lambda)
\leq\A_{\lambda,\varepsilon}(\Gamma_{U_0}(t_\varepsilon))
=m_0(\lambda)-\frac{\varepsilon}{2h}\mathcal C(\lambda)+O_K(\varepsilon^2).
\end{equation}
Conversely, let $U$ be any minimizer at $(\lambda,\varepsilon)$, and project it to $\widetilde U=\Gamma_U(\widetilde t)\in\Neh_{\lambda,0}$ with $\widetilde t=\one+O(\varepsilon)$. The exact identity $\A_{\lambda,0}=\A_{\lambda,\varepsilon}+\varepsilon H/(2h)$ and criticality give
\[
\A_{\lambda,0}'(U)=\frac{\varepsilon}{2h}H'(U).
\]
Since $\|\widetilde U-U\|_\X=O(\varepsilon)$, Taylor's inequality gives
\[
\A_{\lambda,0}(\widetilde U)
=\A_{\lambda,0}(U)+O_K(\varepsilon^2)
=m_\varepsilon(\lambda)+\frac{\varepsilon}{2h}H(U)+O_K(\varepsilon^2).
\]
It follows that
\begin{equation}\label{eq:firstorderlower}
m_\varepsilon(\lambda)
\geq m_0(\lambda)-\frac{\varepsilon}{2h}H(U)-C_K\varepsilon^2.
\end{equation}
All constants are uniform by the sign bounds, the inverse amplitude Hessian bound and the bounded action sublevels.

\emph{Step 3: selection of limiting profiles.}
Compactness in Lemma~\ref{lem:perturbation} and continuity of $\mathcal C$ imply
\begin{equation}\label{eq:Hartreeupperlimit}
H(U)\leq\mathcal C(\lambda)+o_K(1)
\end{equation}
uniformly over the perturbed minimizers. For $\varepsilon>0$, combining~\eqref{eq:firstorderupper} and~\eqref{eq:firstorderlower} gives
\[
H(U)\geq\mathcal C(\lambda)-C_K\varepsilon.
\]
Thus $H(U)-\mathcal C(\lambda)\to0$ uniformly, which proves the selection statement. Substituting~\eqref{eq:Hartreeupperlimit} in~\eqref{eq:firstorderlower} and using~\eqref{eq:firstorderupper} proves~\eqref{eq:firstorderaction}.

\end{proof}

\begin{proof}[Proof of Corollary~\ref{cor:energy-expansion}]
We improve the frequency estimate and obtain the first order energy expansion. Write $F_\varepsilon=F_{\varepsilon,a,b}$. Expansion~\eqref{eq:firstorderaction} gives
\[
F_\varepsilon(\lambda)=F_0(\lambda)
-\frac{\varepsilon}{2h}\mathcal C(\lambda)+o_K(\varepsilon).
\]
The Hessian of $F_0$ is uniformly positive on the frequency rectangle used in Theorem~\ref{thm:mass}. Its unique minimizer is $\lambda^0$, while $\lambda_\varepsilon\to\lambda^0$ uniformly. The inequality $F_\varepsilon(\lambda_\varepsilon)\leq F_\varepsilon(\lambda^0)$ and the expansion of $F_\varepsilon$ give
\[
0\leq c|\lambda_\varepsilon-\lambda^0|^2
\leq F_0(\lambda_\varepsilon)-F_0(\lambda^0)
\leq\frac{\varepsilon}{2h}
\bigl(\mathcal C(\lambda_\varepsilon)-\mathcal C(\lambda^0)\bigr)
+o_K(\varepsilon)=o(\varepsilon),
\]
where uniform continuity of $\mathcal C$ gives the last equality. Thus $F_0(\lambda_\varepsilon)=F_0(\lambda^0)+o(\varepsilon)$ uniformly over $\mathcal M$. Since the selected states have exactly the prescribed masses,
\[
\E_\varepsilon(U_\varepsilon)=F_\varepsilon(\lambda_\varepsilon)
=F_0(\lambda^0)-\frac{\varepsilon}{2h}\mathcal C(\lambda^0)+o(\varepsilon).
\]
By~\eqref{eq:lambda0} and~\eqref{eq:leveldifference},
\[
F_0(\lambda^0)
=-\frac{\sigma_1a\lambda_1^0}{2(1+\sigma_1)}
-\frac{\sigma_2b\lambda_2^0}{2(1+\sigma_2)}.
\]
Together with~\eqref{eq:globalnodalenergy}, this proves~\eqref{eq:firstorderenergy}. The selection of limiting profiles follows from the action comparison above.
\end{proof}

\section{Fixed critical coefficients and small comparable masses}\label{sec:fixedcoeff}
A common scaling converts small comparable masses into masses in a fixed rectangle and makes the critical coefficient small. We compute its effect on the equation and the nodal action before transferring the complete characterization of least energy through the resulting bijections.

\begin{proof}[Proof of Theorem~\ref{thm:fixedcoeff}]
Put
\begin{equation}\label{eq:scalingparameters}
\sigma=\frac{2}{r-2}-\frac{N}{2s}>0,\qquad
\theta=\frac{2h-2}{r-2}-\frac{N-\eta}{2s}-1.
\end{equation}
The critical relation $(N-2s)h=2N-\eta$ implies
\begin{equation}\label{eq:thetaidentity}
\begin{split}
\theta
&=(h-1)\left(\frac{2}{r-2}-\frac{N-2s}{2s}\right)\\
&=(h-1)(1+\sigma)>0.
\end{split}
\end{equation}
For a scale $\rho>0$ and a pair $(u,v)$, define
\begin{equation}\label{eq:scalingmap}
U(x)=\rho^{\frac1{r-2}}u(\rho^{\frac1{2s}}x),\qquad
V(x)=\rho^{\frac1{r-2}}v(\rho^{\frac1{2s}}x).
\end{equation}
This is a linear bijection of $H^s(\R^N)^2$ preserving radiality and each nonzero sign. Its effect on the two masses is
\begin{equation}\label{eq:massscaling}
\|U\|_2^2=\rho^\sigma\|u\|_2^2,\qquad
\|V\|_2^2=\rho^\sigma\|v\|_2^2.
\end{equation}

\emph{Step 1: transformation of the equation.}
Write $y=\rho^{\frac1{2s}}x$. The left side transforms according to
\[
(-\Delta)^sU+\rho\lambda_1U
=\rho^{\frac1{r-2}+1}\bigl(( -\Delta)^su+\lambda_1u\bigr)(y).
\]
For the power term,
\[
|U|^{r-2}U=\rho^{\frac{r-1}{r-2}}|u|^{r-2}u(y),\qquad
\frac{r-1}{r-2}=1+\frac1{r-2}.
\] For the convolution, substitution in its defining integral gives
\[
(K_\eta*|U|^h)(x)
=\rho^{\frac h{r-2}-\frac{N-\eta}{2s}}(K_\eta*|u|^h)(y).
\]
Multiplication by $|U|^{h-2}U$ produces the exponent
$\frac{2h-1}{r-2}-\frac{N-\eta}{2s}$, which exceeds $1+\frac1{r-2}$ by $\theta$. The same computation applies to the cross convolution and to the second equation. Hence a solution at frequencies $\lambda$ and coefficient $\varepsilon=\rho^\theta$ is carried to a solution at frequencies $\rho\lambda$ with coefficient one.

\emph{Step 2: preservation of the entire nodal minimum.}
The quadratic and power terms scale by $\rho^{1+\sigma}$ as in the proof of Lemma~\ref{lem:scalar}. The Hartree term satisfies
\[
H(U,V)=\rho^{\frac{2h}{r-2}-\frac{2N-\eta}{2s}}H(u,v)
=\rho^{1+\sigma+\theta}H(u,v).
\]
Therefore
\begin{equation}\label{eq:actionscaling}
\A_{\rho\lambda,1}(U,V)=\rho^{1+\sigma}\A_{\lambda,\rho^\theta}(u,v).
\end{equation}
The scaling commutes with sign truncation and with sign amplitude variations. Differentiating~\eqref{eq:actionscaling} in any one of the four amplitudes shows that each nodal constraint is multiplied by $\rho^{1+\sigma}$. Thus the map in~\eqref{eq:scalingmap} is a bijection from $\Neh_{\lambda,\rho^\theta}$ onto $\Neh_{\rho\lambda,1}$. In particular,
\begin{equation}\label{eq:minscaling}
m_1(\rho\lambda)=\rho^{1+\sigma}m_{\rho^\theta}(\lambda).
\end{equation}

\emph{Step 3: the target masses.}
Let $m=a+b$, set $A=\frac am$, $B=\frac bm$, and choose
\[
\rho=m^{\frac1\sigma},\qquad \varepsilon=\rho^\theta=m^{\frac\theta\sigma}.
\]
Condition~\eqref{eq:smallmasscone} places $(A,B)$ in the fixed compact rectangle $[\delta,1-\delta]^2$. Choose $K_\delta$ and the coefficient threshold from Theorem~\ref{thm:mass} on this rectangle. Since $\theta/\sigma>0$, the required smallness of $\varepsilon=\rho^\theta$ holds for $0<m<m_\delta$ with $m_\delta$ sufficiently small. Theorem~\ref{thm:mass} gives a nodal action minimizer with masses $(A,B)$ at positive frequencies $\lambda$. Equations~\eqref{eq:massscaling} and~\eqref{eq:minscaling} show that $(U,V)$ has masses $(a,b)$ and is a radial nodal action minimizer at frequencies $\rho\lambda$ for the fixed coefficient system.

\emph{Step 4: least stationary energy.}
Denote the scaling map by $T_\rho$. The equation transformation and its inverse give the bijection
\begin{equation}\label{eq:stationaryscalingbijection}
T_\rho:\mathcal K_{A,B}^{\rm nod}(\varepsilon)
\longrightarrow\mathcal K_{a,b}^{\rm nod}(1).
\end{equation}
For every pair $W$, the energy transformation is
\[
\E_1(T_\rho W)=\rho^{1+\sigma}\E_\varepsilon(W).
\]
Consequently
\begin{equation}\label{eq:fixedcoeffenergyscaling}
e_1^{\rm nod}(a,b)=\rho^{1+\sigma}e_\varepsilon^{\rm nod}(A,B).
\end{equation}
By Theorem~\ref{thm:mass}, the selected pair at masses $(A,B)$ has least stationary energy. The bijection above transfers that property to the pair at masses $(a,b)$, completing the proof.
\end{proof}

\begin{proof}[Proof of Corollary~\ref{cor:fixedcoeffcharacterization}]
Use the scaling parameters and $K_\delta$ from the proof of Theorem~\ref{thm:fixedcoeff}. Since $a=\rho^\sigma A$, $b=\rho^\sigma B$,~\eqref{eq:minscaling} gives
\begin{equation}\label{eq:frequencyfunctionscaling}
F_{1,a,b}(\rho\lambda)
=\rho^{1+\sigma}F_{\varepsilon,A,B}(\lambda).
\end{equation}
Consequently,
\[
\operatorname*{argmin}_{\rho K_\delta}F_{1,a,b}
=\rho\operatorname*{argmin}_{K_\delta}F_{\varepsilon,A,B}.
\]
Proposition~\ref{prop:mass-selection}(ii), together with~\eqref{eq:fixedcoeffenergyscaling} and~\eqref{eq:frequencyfunctionscaling}, proves~\eqref{eq:fixedcoeffenergyvalue}.

The stationary bijection~\eqref{eq:stationaryscalingbijection} and the nodal Nehari bijection used for~\eqref{eq:minscaling} preserve energy ordering and action minimizers. Together with~\eqref{eq:frequencyfunctionscaling}, they transfer the characterization and prescribed masses in Proposition~\ref{prop:mass-selection}(ii) to the fixed coefficient problem.
\end{proof}

\section{The critical Hartree evolution in the radial energy space}\label{sec:evolutiontheory}
For complex pairs we define $\E_\varepsilon$ by~\eqref{eq:action} and~\eqref{eq:energy}, using the complex Sobolev norms and the moduli in~\eqref{eq:D}. We work over the real scalars when differentiating a functional of complex variables. We impose, in addition to~\eqref{hyp:H},
\begin{equation*}\tag{$D_{\rm flow}$}\label{hyp:Dloc}
\begin{gathered}
N\in\{2,3\},\quad
\max\left\{\frac N4,\frac{N}{2N-1}\right\}<s\leq1,\quad N>2s,\\
2s<\eta<\min\{N,4s,6s-N\},\qquad 3<p,q<2_s^*.
\end{gathered}
\end{equation*}
These conditions give $h>3$. Write $|D|^s=(-\Delta)^{s/2}$. Set
\begin{equation}\label{eq:dynexps}
\begin{gathered}
Q=2h,\qquad R=\frac{2Nh}{Nh-2s},\qquad
R_*=\frac{NR}{N-sR}=\frac{2Nh}{2N-\eta-2s},\\
Q_j=\frac{4s r_j}{N(r_j-2)}\quad(j=1,2).
\end{gathered}
\end{equation}
These exponents satisfy $\frac{2s}{Q}+\frac{N}{R}=\frac N2$ and $\frac{2s}{Q_j}+\frac{N}{r_j}=\frac N2$. They are finite, with $Q,Q_j>2$, $sR<N$, and $W^{s,R}\hookrightarrow L^{R_*}$.
For a bounded interval $I$ and a pair $Z=(z_1,z_2)$, define
\[
\begin{aligned}
\|Z\|_{S(I)}&=\|z_1\|_{L^Q(I;W^{s,R})}+\|z_2\|_{L^Q(I;W^{s,R})},\\
\|Z\|_{Y(I)}&=\|z_1\|_{L^{Q_1}(I;W^{s,p})}+\|z_2\|_{L^{Q_2}(I;W^{s,q})}.
\end{aligned}
\]
Let $S(I)$ and $Y(I)$ be the spaces of pairs for which the corresponding norms are finite. For a compact interval $I$, equip
\[
X(I)=\left\{Z\in C(I;H^s_{\rm rad}(\R^N;\mathbb C)^2):
\|Z\|_{S(I)}+\|Z\|_{Y(I)}<\infty\right\}
\]
with norm $\|Z\|_{C(I;H^s\times H^s)}+\|Z\|_{S(I)}+\|Z\|_{Y(I)}$.

\begin{theorem}\label{thm:lwp}
Assume~\eqref{hyp:H} and~\eqref{hyp:Dloc}. Every initial datum $\Psi_0\in H^s_{\rm rad}(\R^N;\mathbb C)^2$ generates a maximal solution of~\eqref{eq:evolution} on an open interval $(-T_-,T_+)$ containing zero, with $\Psi\in X(I)$ on every compact subinterval $I$. The solution is unique in this class. On every such interval the solution map is Lipschitz on a neighborhood of each initial datum and continuously differentiable over the real scalars. Both component masses and $\mathcal E_\varepsilon$ are conserved. If $T_+<\infty$, then
\begin{equation}\label{eq:continuation}
\sup_{0\leq t<T_+}\|\Psi(t)\|_{H^s\times H^s}=\infty
\quad\hbox{or}\quad
\|\Psi\|_{S([0,T_+))}=\infty.
\end{equation}
For $s=1$ the same conclusions hold without the radial restriction.
\end{theorem}

Write $U_s(t)=e^{-\mathrm it(-\Delta)^s}$ and let a prime denote the conjugate exponent. Use the sum space
\[
 \mathcal N(I)=
 L^{Q'}(I;W^{s,R'})^2+
 \prod_{j=1}^2 L^{Q_j'}(I;W^{s,r_j'}),
\]
with the infimum of the sums of the two norms over all decompositions. For $0<s<1$ we take radial data and radial forcing throughout the linear estimates. Since $2s>2N/(2N-1)$, the pairs in~\eqref{eq:dynexps} satisfy the lossless radial estimates of Guo and Wang~\cite{GW}. In particular, each input pair may be combined with each output pair. Applying these estimates to $(1-\Delta)^{s/2}$ of each component gives, for $t_0\in I$,
\begin{equation}\label{eq:dynstrichartz}
\begin{aligned}
 \|U_s(t-t_0)Z_0\|_{X(I)}&\leq C\|Z_0\|_{H^s\times H^s},\\
 \left\|\int_{t_0}^t U_s(t-\tau)F(\tau)\,\mathrm d\tau\right\|_{X(I)}
 &\leq C\|F\|_{\mathcal N(I)}.
\end{aligned}
\end{equation}
The constants are independent of $I$ and $t_0$. For $s=1$ the classical Schr\"odinger estimates give the same bounds on the full spaces, with $H^1$ in place of $H^1_{\rm rad}$ in $X(I)$.

Write the Hartree nonlinearity, without its factor $\varepsilon$, as
\[
\mathcal T_j(Z)=\bigl(\gamma_jK_\eta*|z_j|^h+\beta K_\eta*|z_k|^h\bigr)|z_j|^{h-2}z_j,
\qquad \{j,k\}=\{1,2\}.
\]
Set $\mathcal T(Z)=(\mathcal T_1(Z),\mathcal T_2(Z))$. For pairs $Z,W$ with finite $S(I)$ norms, we use the critical Hartree estimates as in~\cite{AR}
\begin{align}
\|\mathcal T(Z)\|_{L^{Q'}W^{s,R'}}&\leq C\|Z\|_{S(I)}^{2h-1},\label{eq:criticaldyn}\\
\|\mathcal T(Z)-\mathcal T(W)\|_{L^{Q'}W^{s,R'}}
&\leq C\bigl(\|Z\|_{S(I)}+\|W\|_{S(I)}\bigr)^{2h-2}\|Z-W\|_{S(I)}.
\label{eq:criticaldyndiff}
\end{align}
We give the exponent calculation explicitly. Let $a_\eta=\frac{2N}{\eta-2s}$ and $b_\eta=\frac{2N}{\eta}$. The HLS inequality, the fractional product and chain rules give
\begin{align*}
\|K_\eta*|z|^h\|_{a_\eta}&\leq C\|z\|_{R_*}^h,\\
\||D|^s(K_\eta*|z|^h)\|_{b_\eta}
&\leq C\||D|^s(|z|^h)\|_{\frac{2N}{2N-\eta}}
\leq C\|z\|_{R_*}^{h-1}\||D|^sz\|_R.
\end{align*}
Indeed
\[
\frac h{R_*}-\frac{N-\eta}{N}=\frac1{a_\eta}>0,\qquad
\frac{h-1}{R_*}+\frac1R=\frac{2N-\eta}{2N},
\]
so all HLS INEQUALITY input exponents are strictly larger than one. For $G(z)=|z|^{h-2}z$, the two derivative placements obey
\begin{equation}\label{eq:dynamicproductexponents}
\frac1{a_\eta}+\frac{h-2}{R_*}+\frac1R=\frac1{R'},\qquad
\frac1{b_\eta}+\frac{h-1}{R_*}=\frac1{R'}.
\end{equation}
The first identity handles a derivative on $G$; the second handles a derivative on the convolution. For the zero order term use one outside factor in $L^R$ and the others in $L^{R_*}$. H\"older in time uses
$\frac{2h-1}{Q}=\frac1{Q'}$. These estimates give~\eqref{eq:criticaldyn}. We derive~\eqref{eq:criticaldyndiff} below by integrating the real derivative. We use the fractional product and chain rules as in~\cite{KPV,Fujiwara}.

For later use we record the real directional derivative of the critical nonlinearity. Put
\[
P_j(Z)=\gamma_j K_\eta*|z_j|^h+\beta K_\eta*|z_k|^h,
\qquad \{j,k\}=\{1,2\}.
\]
For a complex direction $H=(h_1,h_2)$, set
\[
\dot P_j(Z)[H]=hK_\eta*\left(\gamma_j|z_j|^{h-2}\operatorname{Re}(\overline z_jh_j)
+\beta|z_k|^{h-2}\operatorname{Re}(\overline z_kh_k)\right).
\]
Pointwise differentiation of the two factors gives the candidate derivative
\begin{equation}\label{eq:hartree-directional-derivative}
D\mathcal T_j(Z)[H]=\dot P_j(Z)[H]|z_j|^{h-2}z_j
+P_j(Z)\left(|z_j|^{h-2}h_j+(h-2)|z_j|^{h-4}z_j\operatorname{Re}(\overline z_jh_j)\right),
\end{equation}
where the last expression is extended continuously at $z_j=0$. The two derivative placements above and H\"older's inequality in time yield
\begin{equation}\label{eq:hartree-derivative-bound}
\|D\mathcal T(Z)[H]\|_{L^{Q'}(I;W^{s,R'})}
\le C\|Z\|_{S(I)}^{2h-2}\|H\|_{S(I)}.
\end{equation}
To prove continuity in operator norm, take $1<m\leq h$ and a continuously differentiable function $F:\mathbb C\to\mathbb R^d$, homogeneous of degree $m$ under positive dilations and smooth away from zero. Put
\[
 \alpha_m=\min\{1,m-1\},\qquad
 \frac1{\rho_m}=\frac1R+\frac{m-1}{R_*}.
\]
Here $\rho_m>1$, $R_*/m>1$ and $Q/m>1$, since
\[
 \frac1{\rho_m}\leq\frac{2N-\eta}{2N}<1,\qquad
 \frac m{R_*}\leq\frac{2N-\eta-2s}{2N}<1,\qquad
 \frac mQ\leq\frac12 .
\]
For $z,w\in W^{s,R}$ the estimate we need is
\begin{align}\label{eq:coefficient-difference}
\||D|^s(F(z)-F(w))\|_{\rho_m}
\le{}& C M^{m-1}\||D|^s(z-w)\|_R\\
&+C M^{m-1-\alpha_m}\|z-w\|_{R_*}^{\alpha_m}
 (\||D|^sz\|_R+\||D|^sw\|_R),\notag
\end{align}
where $M=\|z\|_{R_*}+\|w\|_{R_*}$. The case $M=0$ is interpreted by continuity. The same estimate holds componentwise for real matrix valued $F$. To see this, homogeneity gives
\[
|DF(\zeta)|\le C|\zeta|^{m-1},\quad
|DF(\zeta)-DF(\xi)|\le C(|\zeta|+|\xi|)^{m-1-\alpha_m}|\zeta-\xi|^{\alpha_m}.
\]
For $s=1$ the claim follows by the ordinary chain rule. For $0<s<1$ write $\Delta_y z(x)=z(x+y)-z(x)$ and set
\[
 A_y=|z(x)|+|w(x)|+|z(x+y)|+|w(x+y)|,\quad
 B_y=|(z-w)(x)|+|(z-w)(x+y)|.
\]
Integrating $DF$ along the two segments joining the endpoint values gives
\[
\begin{aligned}
 |\Delta_y(F(z)-F(w))(x)|
 &\leq C A_y^{m-1}|\Delta_y(z-w)(x)|\\
 &\quad+C A_y^{m-1-\alpha_m}B_y^{\alpha_m}|\Delta_y w(x)|.
\end{aligned}
\]
Let $d_0=\|z-w\|_{R_*}$. If $d_0>0$, the second weight is at most
\[
 C M^{m-1-\alpha_m}d_0^{\alpha_m}
 \left[\left(\frac{A_y}{M}\right)^{m-1}
       +\left(\frac{B_y}{d_0}\right)^{m-1}\right]
\]
by the weighted arithmetic and geometric mean inequality. For $d_0=0$ the difference vanishes. Each normalized weight in brackets is bounded by $V(x)+V(x+y)$ with $\|V\|_{R_*/(m-1)}\leq C$. For the first weight the same bound holds with norm at most $CM^{m-1}$.

Apply the dyadic square function estimate of Fujiwara~\cite[Corollary 2 and Section 3]{Fujiwara} to these increments. For a weight at $x$ one uses the unweighted estimate followed by H\"older's inequality. For a weight at $x+y$ one uses the weighted estimate with averaging exponent $1$, output exponent $\rho_m$ and input exponents $R_*/(m-1)$ and $R$. Their reciprocals add to $1/\rho_m<1$. The cancellation of each dyadic kernel permits replacing the function by its increment. This proves~\eqref{eq:coefficient-difference}, first for smooth functions and then by density. The zero order estimate is
\[
\|F(z)-F(w)\|_{R_*/m}\le C M^{m-1}\|z-w\|_{R_*}.
\]
After taking time norms, H\"older and $W^{s,R}\hookrightarrow L^{R_*}$ give, on every ball $\|z\|_{L^QW^{s,R}}+\|w\|_{L^QW^{s,R}}\le M_0$,
\begin{equation}\label{eq:coefficient-time-continuity}
\begin{aligned}
&\|F(z)-F(w)\|_{L^{Q/m}L^{R_*/m}}
+\||D|^s(F(z)-F(w))\|_{L^{Q/m}L^{\rho_m}}
\le C_{M_0}\bigl(d+d^{\alpha_m}\bigr),\\
&d=\|z-w\|_{L^QW^{s,R}}.
\end{aligned}
\end{equation}
Use~\eqref{eq:coefficient-time-continuity} for $|z|^h$, $G(z)$ and for the coefficients $A(z)=DG(z)$ and $B(z)=D(|z|^h)$. The last two have degrees $h-2$ and $h-1$. The strict condition $h>3$ puts all four degrees in $(1,h]$. On a ball $\|Z\|_S+\|W\|_S\le M_0$, their differences are controlled in the respective norms by $C_{M_0}(d+d^\alpha)$, where $d=\|Z-W\|_S$ and $\alpha=\min\{1,h-3\}$.

To check the four terms in the derivative, write $P_j(Z)$ as above and $\dot P_j(Z)[H]=K_\eta*(\gamma_j B(z_j)h_j+\beta B(z_k)h_k)$. In the difference $D\mathcal T_j(Z)[H]-D\mathcal T_j(W)[H]$, the factors are successively
\[
\begin{gathered}
(\dot P_j(Z)[H]-\dot P_j(W)[H])G(z_j),\qquad
\dot P_j(W)[H](G(z_j)-G(w_j)),\\
(P_j(Z)-P_j(W))A(z_j)h_j,\qquad
P_j(W)(A(z_j)-A(w_j))h_j.
\end{gathered}
\]
For instance, at each time the differentiated density in $\dot P_j(Z)[H]-\dot P_j(W)[H]$ is controlled by
\[
\begin{aligned}
 &\||D|^s((B(z)-B(w))h_j)\|_{t_\eta}\\
 &\quad\leq C\||D|^s(B(z)-B(w))\|_{\rho_{h-1}}\|h_j\|_{R_*}
       +C\|B(z)-B(w)\|_{R_*/(h-1)}\||D|^sh_j\|_R,
\end{aligned}
\]
since $1/\rho_{h-1}+1/R_*=(h-1)/R_*+1/R=1/t_\eta$. The undifferentiated density lies in $L^{R_*/h}$. Applying HLS INEQUALITY gives $L^{b_\eta}$ for the differentiated convolution and $L^{a_\eta}$ for the undifferentiated one. For the last outer factor we use
\[
\begin{aligned}
 &\||D|^s((A(z)-A(w))h_j)\|_{\rho_{h-1}}\\
 &\quad\leq C\||D|^s(A(z)-A(w))\|_{\rho_{h-2}}\|h_j\|_{R_*}
       +C\|A(z)-A(w)\|_{R_*/(h-2)}\||D|^sh_j\|_R .
\end{aligned}
\]
Here $1/\rho_{h-2}+1/R_*=1/\rho_{h-1}$. For the undifferentiated product one may put $h_j$ in $L^R$. In the terms containing $G(z)-G(w)$ we use
$\|G(z)-G(w)\|_{\rho_{h-1}}\leq C(\|z\|_{R_*}+\|w\|_{R_*})^{h-2}\|z-w\|_R$.
Since $1/\rho_{h-1}=1/R+(h-2)/R_*$, the outer product estimates use~\eqref{eq:dynamicproductexponents}. H\"older's inequality in time gives the same difference bound for each of the four products. Denote bounded linear maps by $\mathcal L(E,F)$ and set $\mathcal L(E)=\mathcal L(E,E)$. We have proved
\begin{equation}\label{eq:hartree-derivative-continuity}
\|D\mathcal T(Z)-D\mathcal T(W)\|_{\mathcal L(S(I),L^{Q'}W^{s,R'})}
\le C_{M_0}\bigl(d+d^\alpha\bigr).
\end{equation}
For smooth inputs, integrate the candidate derivative along $Z+\tau H$, $0\leq\tau\leq1$. By~\eqref{eq:hartree-derivative-bound} this gives~\eqref{eq:criticaldyndiff}. Density extends this identity to $S(I)$, since the derivatives converge in operator norm by~\eqref{eq:hartree-derivative-continuity} and the zero order products converge by HLS INEQUALITY and H\"older's inequality. Thus $\mathcal T:S(I)\to L^{Q'}W^{s,R'}$ is continuously Fr\'echet differentiable over the real scalars.
For the pointwise power nonlinearity $f_r(z)=|z|^{r-2}z$, where $r=p$ or $q$, the spatial estimate is
\[
\|f_r(z)\|_{W^{s,r'}}\leq C\|z\|_r^{r-2}\|z\|_{W^{s,r}}.
\]
With $Q_r=\frac{4sr}{N(r-2)}$ and
\[
\theta_r=1-\frac2{Q_r}
=1-\frac{N(r-2)}{2sr}>0,
\]
this gives, on an interval of length $T$,
\begin{equation}\label{eq:localdyn}
\|f_r(z)\|_{L^{Q_r'}W^{s,r'}}
\leq CT^{\theta_r}\|z\|_{L^\infty H^s}^{r-2}\|z\|_{L^{Q_r}W^{s,r}}.
\end{equation}
For the $j$th component write $X_j(I)=C(I;H^s)\cap L^{Q_r}(I;W^{s,r})$ with $r=r_j$, using radial functions when $s<1$. For $Df_r$ we use the spatial proof of~\eqref{eq:coefficient-difference} with both input exponents equal to $r$ and with $m=r-2>1$. The relevant output exponents for the coefficient and its fractional derivative are both $r/(r-2)$, and the output exponent after multiplication by a direction is $r/(r-1)$. All are strictly larger than one. In particular, on a ball of radius $M_0$ in $X_j(I)$, with $d_X=\|z-w\|_{X_j(I)}$ and $\alpha_r=\min\{1,r-3\}$,
\[
\begin{aligned}
 &\|Df_r(z)-Df_r(w)\|_{L^\infty L^{r/(r-2)}}
 +\||D|^s(Df_r(z)-Df_r(w))\|_{L^{Q_r}L^{r/(r-2)}}\\
 &\qquad\leq C_{M_0}\bigl(d_X+(d_X)^{\alpha_r}\bigr).
\end{aligned}
\]
Indeed $1/r+(m-1)/r=(r-2)/r$ for the differentiated coefficient. Place the differentiated factor in $L^{Q_r}_tL^r_x$ and bound the undifferentiated inputs in $L^\infty_t L^r_x$ by $H^s\hookrightarrow L^r$. Multiplication by a direction in $X_j(I)$ and the product rule then give
\[
 \|Df_r(z)-Df_r(w)\|_{\mathcal L(X_j(I),L^{Q_r'}W^{s,r'})}
 \leq C_{M_0}|I|^{\theta_r}\bigl(d_X+(d_X)^{\alpha_r}\bigr).
\]
The time factor follows from $1/Q_r'-1/Q_r=\theta_r$. The corresponding bound for $Df_r(z)$ is $C|I|^{\theta_r}\|z\|_{X_j(I)}^{r-2}$. Integrating along a segment proves continuous differentiability and gives the Lipschitz constant $C|I|^{\theta_r}M_0^{r-2}$ for $f_r$ on this ball.
\begin{proof}[Proof of Theorem~\ref{thm:lwp}]
The Duhamel map is
\[
\Phi(Z)(t)=U_s(t)\Psi_0+\mathrm i\int_0^t U_s(t-\tau)
\left(\bigl(\mu_j|z_j|^{r_j-2}z_j\bigr)_{j=1}^2+\varepsilon\mathcal T(Z)\right)(\tau)\,\mathrm d\tau.
\]
Fix $M>2C\|\Psi_0\|_{H^s\times H^s}+1$ and choose $0<\delta<\min\{1,M\}$ so that
$C\varepsilon(2\delta)^{2h-2}<\frac18$. The finite time exponent $Q$ and the homogeneous Strichartz bound imply
\[
\|U_s(t)\Psi_0\|_{S([0,T])}\longrightarrow0\quad(T\downarrow0).
\]
Choose $T$ such that this norm is below $\frac\delta2$, the sum of the Lipschitz constants for the power terms in~\eqref{eq:localdyn} is below $\frac18$, and their contributions to the $S$ norm are below $\frac\delta4$. On the closed ball with $X$ norm at most $M$ and $S$ norm at most $\delta$, estimates~\eqref{eq:dynstrichartz}-\eqref{eq:localdyn} show that $\Phi$ maps the ball into itself and contracts in the $X$ norm. Completeness gives the solution. The same contraction applies to nearby data and yields Lipschitz dependence. The fixed point is interior to both bounds. Since $\|D_Z\Phi\|<1$ there, the operator $1-D_Z\Phi$ has a bounded inverse. The implicit function theorem gives continuous real differentiability of the solution map.

Uniqueness on a longer common interval follows by subdividing it until both critical norms and the time factors for the power terms are small on every piece. Iteration and time reversal give a maximal interval. On each compact subinterval, finitely many such constructions give the stated dependence on the data. If the subinterval does not contain zero, first include the interval joining it to zero.

Suppose $T_+<\infty$ and both quantities in~\eqref{eq:continuation} are finite. Denote the uniform energy space norm bound by $B$. For $t_0<t<T_+$ put $I_t=[t_0,t]$. By~\eqref{eq:dynstrichartz},~\eqref{eq:criticaldyn} and~\eqref{eq:localdyn},
\[
\begin{aligned}
 \|\Psi\|_{Y(I_t)}
 &\leq CB+C\varepsilon\|\Psi\|_{S(I_t)}^{2h-1}\\
 &\quad+C\sum_{j=1}^2(T_+-t_0)^{\theta_{r_j}}B^{r_j-2}
                    \|\Psi\|_{Y(I_t)} .
\end{aligned}
\]
Choose $t_0$ so close to $T_+$ that the last term can be absorbed. Letting $t$ increase to $T_+$ gives a finite $Y$ norm on the remaining interval. Both nonlinear source norms on $[t_1,t_2]\subset[t_0,T_+)$ now tend to zero as $t_1,t_2\to T_+$ by absolute continuity. The Duhamel formula in~\eqref{eq:dynstrichartz} makes $U_s(-t)\Psi(t)$ Cauchy in $H^s\times H^s$. Strong continuity of the free group then yields a limit for $\Psi(t)$ at $T_+$. The local construction at that limit contradicts maximality.

For conservation, choose a real radial function $\chi\in C_c^\infty(\R^N)$ equal to one on the unit ball and zero outside the ball of radius two. Let $J_n$ have Fourier symbol $\chi(\xi/n)$, acting on both components. Write the focusing nonlinearity as
\[
 \mathcal F(Z)=(\mu_j f_{r_j}(z_j))_{j=1}^2+\varepsilon\mathcal T(Z).
\]
We solve the regularized equation with data $J_n\Psi_0$ and nonlinearity $J_n\mathcal F(J_n Z_n)$. Its Hamiltonian is
\[
 \E_{\varepsilon,n}(Z)
 =\frac12\sum_{j=1}^2[z_j]_s^2
  -\sum_{j=1}^2\frac{\mu_j}{r_j}\|J_n z_j\|_{r_j}^{r_j}
  -\frac{\varepsilon}{2h} H(J_n Z).
\]
Selfadjointness of $J_n$ gives the outer cutoff in the gradient. Both the data and the forcing have Fourier support in $|\xi|\leq2n$. On this subspace the kinetic operator is bounded and the equation is a locally Lipschitz ordinary differential equation in $L^2$. Indeed the cutoff maps $L^2$ into $H^s$ and $H^{-s}$ into $L^2$ for fixed $n$. The real chain rule gives
\[
 \frac{\mathrm d}{\mathrm dt}\E_{\varepsilon,n}(Z_n)
 =\operatorname{Re}\sum_{j=1}^2
 \int_{\R^N}\mathrm i\,\partial_t (Z_n)_j\,
                         \overline{\partial_t (Z_n)_j}\,\mathrm dx=0 .
\]
Independent phase invariance gives zero derivative of the Hamiltonian in each direction $\mathrm i (Z_n)_j$ separately. By the equation this is the vanishing of $\frac12\frac{\mathrm d}{\mathrm dt}\|(Z_n)_j\|_2^2$. These bounds also continue the regularized solutions globally for each fixed $n$.

On a compact interval of existence of $\Psi$, convolution by the scaled inverse Fourier transform of $\chi$ gives a uniform bound for $J_n$ on all the spatial spaces used above and strong convergence to the identity there. For finite time exponents this implies strong convergence in the mixed norms by dominated convergence. In $C(I;H^s)$ it follows from compactness of the image of a continuous trajectory on a compact interval. The assertion for $\mathcal N(I)$ follows by applying it to each part of a fixed decomposition.

Subdivide the interval so that the contraction estimates apply on each piece $I$ with the uniform operator bounds for $J_n$ included in the constants. This is possible since the $S$ norm of $\Psi$ is absolutely continuous and $\Psi$ is bounded in $C(I;H^s)$. More explicitly, the free solution starting at an endpoint $t_0$ is the difference between $\Psi$ and its Duhamel integral. Its $S(I)$ norm is small on sufficiently short pieces by~\eqref{eq:criticaldyn} and~\eqref{eq:localdyn}. For $Z_n(t_0)\to\Psi(t_0)$ the same ball therefore works for $Z_n$ once $n$ is large. On this ball,
\[
\begin{aligned}
 J_n\mathcal F(J_n Z_n)-\mathcal F(\Psi)
 ={}&J_n\bigl(\mathcal F(J_n Z_n)-\mathcal F(J_n\Psi)\bigr)\\
 &+J_n\bigl(\mathcal F(J_n\Psi)-\mathcal F(\Psi)\bigr)
 +(J_n-1)\mathcal F(\Psi).
\end{aligned}
\]
After applying the Duhamel operator, the first term is bounded in $X(I)$ by $\frac12\|Z_n-\Psi\|_{X(I)}$. The other two terms tend to zero in $\mathcal N(I)$ by strong convergence on the fixed functions $\Psi$ and $\mathcal F(\Psi)$ and continuity of $\mathcal F$. Absorption yields
\[
 \|Z_n-\Psi\|_{X(I)}
 \leq 2C\|Z_n(t_0)-\Psi(t_0)\|_{H^s\times H^s}+o(1).
\]
Starting at zero and iterating gives convergence on the compact interval in both time directions. Also $J_n Z_n\to\Psi$ in $C(I;H^s\times H^s)$. Sobolev embedding and~\eqref{eq:HLS} now give convergence of the regularized energies to $\E_\varepsilon(\Psi)$, while strong $L^2$ convergence passes both masses to the limit. All arguments at $s=1$ apply without a radial restriction.
\end{proof}

\section{Linearization and orbital instability}\label{sec:stability}
We use the complex space $\mathcal H=H^s(\R^N;\mathbb C)^2$, with $\|Z\|_{\mathcal H}^2=\|z_1\|_{H^s}^2+\|z_2\|_{H^s}^2$. For $U=(u,v)\in\mathcal H$, its orbit under phases and translations and its phase orbit are
\[
\begin{aligned}
\mathcal O(U)&=\left\{\left(e^{\mathrm i\theta_1}u(\cdot-y),e^{\mathrm i\theta_2}v(\cdot-y)\right):\theta_1,\theta_2\in\R,\ y\in\R^N\right\},\\
\mathcal O_{\rm ph}(U)&=\left\{\left(e^{\mathrm i\theta_1}u,e^{\mathrm i\theta_2}v\right):\theta_1,\theta_2\in\R\right\}.
\end{aligned}
\]
\begin{definition}\label{def:stability}
In a phase space where the Cauchy problem is well posed for short times, a standing wave is orbitally stable if for every $\delta>0$ there is $\rho>0$ such that initial distance less than $\rho$ from its symmetry orbit implies global forward existence and distance less than $\delta$ from that orbit for every positive time. Orbital instability means failure of this property. For $0<s<1$ under~\eqref{hyp:Dloc}, Theorem~\ref{thm:lwp} provides a radial flow for short times. The escape statement of Theorem~\ref{thm:unconditional} is measured in the full $H^s$ norm relative to the orbit under phases and translations and implies instability for any full space flow extending the radial flow. For $s=1$, Theorem~\ref{thm:lwp} provides the full space flow.
\end{definition}

We study the real and imaginary blocks of the action Hessian as in~\cite{GSS1,GSS2}.

For the stationary pair $(u_1,u_2)=(u,v)$, define
\[
P_j=\gamma_jK_\eta*|u_j|^h+\beta K_\eta*|u_k|^h,\qquad
 g_j=|u_j|^{h-2}u_j,\qquad \{j,k\}=\{1,2\}.
\]
By Lemma~\ref{lem:stationregular}, every radial stationary profile belongs to the spatial spaces defining $X(I)$ under~\eqref{hyp:Dloc}. Its standing wave is therefore a mild solution in $X(I)$, and uniqueness in Theorem~\ref{thm:lwp} identifies it with the evolution solution. For $s=1$ the same conclusion applies to nonradial profiles.

In the rotating frame write $\psi_j=e^{\mathrm i\lambda_jt}(u_j+a_j+\mathrm ib_j)$. Differentiation over real variables gives
\begin{equation}\label{eq:linearized}
\partial_t\binom{a}{b}=\mathcal B\binom{a}{b},\qquad
\mathcal B=\begin{pmatrix}0&L_-\\-L_+&0\end{pmatrix},
\end{equation}
where $L_-=\operatorname{diag}(L_{-,1},L_{-,2})$ has components
\begin{equation}\label{eq:Lminus}
(L_-b)_j=(-\Delta)^sb_j+\lambda_jb_j-\mu_j|u_j|^{r_j-2}b_j
-\varepsilon P_j|u_j|^{h-2}b_j,
\end{equation}
and the real block is
\begin{align}\label{eq:Lplus}
(L_+a)_j={}&(-\Delta)^sa_j+\lambda_ja_j-(r_j-1)\mu_j|u_j|^{r_j-2}a_j
-\varepsilon(h-1)P_j|u_j|^{h-2}a_j\notag\\
&-\varepsilon h g_j\bigl(\gamma_jK_\eta*(g_ja_j)+\beta K_\eta*(g_ka_k)\bigr).
\end{align}
\begin{theorem}\label{thm:spectralforms}
Let $(u,v)$ be one of the nodal action minimizers constructed above, at parameters for which the uniform negative amplitude Hessian has been proved in Section~\ref{sec:fixed}. The blocks~\eqref{eq:Lminus}-\eqref{eq:Lplus} define selfadjoint operators on real $L^2(\R^N)^2$ that are bounded below and have form domain $H^s(\R^N)^2$. Their essential spectra are $[\min\{\lambda_1,\lambda_2\},\infty)$, and each has finitely many negative eigenvalues. Write $n(L)$ for the number of negative eigenvalues of $L$, counted with multiplicity. Moreover
\[
L_-(u,0)=L_-(0,v)=0,\qquad n(L_+)\geq4.
\]
If $0<s<1$, then $n(L_-)\geq2$, including on the radial subspace. Under~\eqref{hyp:Dloc}, let $S(t)$ be the solution operator of~\eqref{eq:linearized} in the energy space. The derivative of the original flow $\Psi_0\mapsto\Psi(t)$ at $U$ satisfies, in complex coordinates,
\[
 D_{\Psi_0}\Psi(t)\big|_{\Psi_0=U}h
 =\bigl(e^{\mathrm i\lambda_1t}(S(t)h)_1,\,
        e^{\mathrm i\lambda_2t}(S(t)h)_2\bigr).
\]
This identity holds for radial perturbations when $0<s<1$ and for all perturbations when $s=1$.
\end{theorem}

We obtain the operators from the second variation of the action. Approximation of the fixed profiles by smooth compactly supported functions makes the perturbation forms compact relative to the free quadratic form. The nodal amplitude Hessian supplies the real negative directions, while the modulus perturbation supplies the imaginary ones.

\begin{proof}
For $U=(u,v)$ and real $a,b$, direct differentiation gives
\[
\mathcal A_{\lambda,\varepsilon}(U+a+\mathrm ib)
=\mathcal A_{\lambda,\varepsilon}(U)
+\frac12\langle L_+a,a\rangle+\frac12\langle L_-b,b\rangle
+o(\|a\|_{H^s}^2+\|b\|_{H^s}^2).
\]
All forms are continuous on $H^s\times H^s$, by HLS inequality and Sobolev embedding. Their nonlinear parts depend continuously, in the operator norm from $H^s$ to $H^{-s}$, on the fixed profiles in $H^s$. This follows by expanding the differences in the power terms and the two factors in each Hartree term, exactly as in the critical derivative estimates in Section~\ref{sec:preliminaries}.

Approximate $u,v$ in $H^s$ by real smooth compactly supported profiles. For these profiles the multiplication terms have bounded compact support. The nonlocal terms have compactly supported outside factors and kernel $|x-y|^{-\eta}$ on a fixed bounded product set. Cutting away $|x-y|<\delta$ gives a compact operator with bounded kernel on $L^2$; the removed part tends to zero in operator norm by the Schur estimate $C\delta^{N-\eta}$. Thus the approximating perturbations are compact from the form domain to its dual, by Rellich compactness on bounded sets. Norm approximation proves form compactness for the original profiles. It also implies that for every $d>0$ the absolute perturbation form is bounded by $d\|z\|_{H^s}^2+C_d\|z\|_2^2$. The form representation theorem and compact perturbation theorem therefore give the stated selfadjoint realizations, essential spectra and finite negative counts.

The stationary equations give the two kernel vectors of $L_-$. The amplitude Hessian in Section~\ref{sec:fixed} is negative definite on the four dimensional space generated by $(u^+,0)$, $(-u^-,0)$, $(0,v^+)$, $(0,-v^-)$. These are real perturbations, so its quadratic form is the restriction of $L_+$. Hence $n(L_+)\geq4$.

For the imaginary block, testing~\eqref{eq:Lminus} against $u$ gives $\langle L_{-,1}u,u\rangle=0$. All potential terms have the same value on $u$ and $|u|$, whereas their kinetic terms differ by $-4C_u$. Consequently
\[
\langle L_{-,1}|u|,|u|\rangle=-4C_u<0,\qquad
\langle L_{-,2}|v|,|v|\rangle=-4C_v<0
\]
when $0<s<1$. The diagonal structure of $L_-$ gives a two dimensional negative space. Finally differentiating the fixed point equation in Theorem~\ref{thm:lwp}, and applying the rotating frame change of variables, proves the mild variational equation~\eqref{eq:linearized}.
\end{proof}

Write $n_{\rm rad}(L)$ and $\ker_{\rm rad}L$ for the negative index and kernel of the restriction to real radial $L^2$. The unqualified notation $n(L)$ in Theorem~\ref{thm:spectralforms} refers to the full space.

\begin{theorem}\label{thm:exactrealindex}
Under the assumptions of Theorem~\ref{thm:spectralforms}, every nodal action minimizer satisfies
\begin{equation}\label{eq:exactrealindex}
n_{\rm rad}(L_+)=4.
\end{equation}
For every scalar radial nodal action minimizer $w$ of $I_{r,\mu,\ell}$, with $2<r<2_s^*$, its real Hessian
\[
\mathcal L_{+,w}=(-\Delta)^s+\ell-(r-1)\mu|w|^{r-2}
\]
satisfies $n_{\rm rad}(\mathcal L_{+,w})=2$.
\end{theorem}
\begin{proof}
Set $A=\A_{\lambda,\varepsilon}|_\X$, let $U=(u,v)$ be a minimizer, and write $Q=A''(U)$. Define the continuous sign vectors
\[
e_1(z)=(z_1^+,0),\quad e_2(z)=(-z_1^-,0),\quad
e_3(z)=(0,z_2^+),\quad e_4(z)=(0,-z_2^-),
\]
so that $G_i(z)=A'(z)[e_i(z)]$. In this proof $e_i=e_i(U)$ and $Ea=a_1e_1+a_2e_2+a_3e_3+a_4e_4$. By criticality, $A'(U)=0$. The $C^2$ property of $A$ and continuity of the sign vectors imply
\begin{equation}\label{eq:constraintderivative}
G_i(U+\xi)=Q[\xi,e_i]+o(\|\xi\|_\X).
\end{equation}
Indeed, subtract $Q[\xi,e_i]$ and use
\[
\bigl(A'(U+\xi)-Q[\xi,\cdot]\bigr)[e_i(U+\xi)]
+Q[\xi,e_i(U+\xi)-e_i(U)]=o(\|\xi\|_\X).
\]
This establishes differentiability at $U$.

Let $M=(Q[e_j,e_i])_{i,j=1}^4$. Lemma~\ref{lem:fiber} says that $M=D^2J_U(\one)$ is negative definite. Thus $V=E\R^4$ is a four dimensional negative space. Define
\[
T=\{\xi\in\X:Q[\xi,e_i]=0\text{ for }1\leq i\leq4\}.
\]
The invertibility of $M$ gives the direct sum $\X=V\oplus T$, orthogonal with respect to $Q$. Explicitly, for $f\in\X$ solve $Ma=(Q[f,e_i])_{i=1}^4$ and put $f_T=f-Ea$. Then $f_T\in T$, and uniqueness follows from invertibility of $M$. This proves that $T$ has codimension exactly four.

We claim that $Q[\xi,\xi]\geq0$ on $T$. Suppose instead that some $\xi\in T$ has $Q[\xi,\xi]<0$. For $t>0$ consider the continuous map
\[
F_t(a)=G(U+t\xi+Ea)=Ma+R_t(a),\qquad |a|\leq t.
\]
Equation~\eqref{eq:constraintderivative} gives
$\sup_{|a|\leq t}|R_t(a)|=o(t)$. If $c_M>0$ is the smallest singular value of $M$, then $|Ma|\geq c_M t$ on $|a|=t$. For small $t$, the homotopy $Ma+\theta R_t(a)$ has no boundary zero, so
\[
\deg(F_t,B_t(0),0)=\operatorname{sgn}\det M\ne0.
\]
There exists $a_t$ with $|a_t|<t$ and $F_t(a_t)=0$; the equation also gives $a_t=o(t)$. All four signs of $U+t\xi+Ea_t$ remain nonzero by continuity, and hence this point lies on $\Neh_{\lambda,\varepsilon}$. Taylor expansion at the critical point yields
\[
A(U+t\xi+Ea_t)
=A(U)+\frac{t^2}{2}Q[\xi,\xi]+o(t^2)<A(U),
\]
a contradiction. Therefore $Q\geq0$ on the space of codimension four $T$. Any negative definite subspace of dimension greater than four would intersect $T$ nontrivially. Together with the negative space $V$ this proves~\eqref{eq:exactrealindex}.

For the scalar problem, repeat the argument with the two sign vectors $w^+$ and $-w^-$. The required negative amplitude form is explicit. With $B_\pm=\mu\|w^\pm\|_r^r>0$, the scalar nodal identities give
\begin{equation}\label{eq:scalaramplitudemorse}
\langle\mathcal L_{+,w}(a w^+-b w^-),a w^+-b w^-\rangle
=-(r-2)(B_+a^2+B_-b^2)-C_w(a-b)^2<0
\end{equation}
for $(a,b)\ne(0,0)$. The degree argument now has two constraints, and gives the upper bound two.
\end{proof}

\begin{theorem}\label{thm:scalarimaginary}
Let $w$ be any scalar radial nodal action minimizer of $I_{r,\mu,\ell}$ and define
\[
\mathcal L_{-,w}=(-\Delta)^s+\ell-\mu|w|^{r-2}.
\]
For every $0<s\leq1$ in~\eqref{hyp:H},
\begin{equation}\label{eq:scalarimaginary}
n_{\rm rad}(\mathcal L_{-,w})=1,\qquad
\ker_{\rm rad}\mathcal L_{-,w}=\operatorname{span}\{w\}.
\end{equation}
Consequently, at $\varepsilon=0$ the two component imaginary block satisfies
\begin{equation}\label{eq:decoupledimaginary}
n_{\rm rad}(L_-)=2,\qquad
\ker_{\rm rad}L_-=\operatorname{span}\{(u,0),(0,v)\}.
\end{equation}
\end{theorem}
\begin{proof}
The form compactness argument in Theorem~\ref{thm:spectralforms} applies to each scalar block and its radial restriction. Its essential spectrum starts at $\ell>0$, so its nonpositive spectral space is finite dimensional. The equation for $w$ gives $\mathcal L_{-,w}w=0$.

For $0<s<1$, the modulus calculation in the proof of Theorem~\ref{thm:spectralforms}, applied at $\varepsilon=0$, gives a radial negative direction. If $s=1$, the scalar nodal identity gives $\langle\mathcal L_{-,w}w^+,w^+\rangle=0$. If the radial form had no negative eigenvalues, it would be nonnegative, and a vector with zero quadratic form would belong to its kernel. Rotational averaging extends this radial weak kernel equation to all test functions. Hence
\[
(-\Delta+\ell)w^+=\mu(w^+)^{r-1}.
\]
The resolvent of $-\Delta+\ell$ has a strictly positive kernel, as follows by integrating its positive heat kernel against $e^{-\ell t}\,\mathrm dt$. Since $w^+\ne0$, this identity forces $w^+>0$ almost everywhere, contradicting $w^-\ne0$. Thus $n_{\rm rad}(\mathcal L_{-,w})\geq1$ also for $s=1$.

Now let $Z$ be the direct sum of the negative eigenspace and the kernel of $\mathcal L_{-,w}$ in radial $L^2$. For $0\ne f\in Z$, put $V_w=\mu|w|^{r-2}$. Since
\[
\langle\mathcal L_{-,w}f,f\rangle\leq0,\qquad
\int_{\R^N}V_w f^2\dd
\geq[f]_s^2+\ell\|f\|_2^2>0,
\]
the exact form identity gives
\begin{equation}\label{eq:strictblockcomparison}
\langle\mathcal L_{+,w}f,f\rangle
=\langle\mathcal L_{-,w}f,f\rangle
-(r-2)\int_{\R^N}V_w f^2\dd<0.
\end{equation}
Theorem~\ref{thm:exactrealindex} now implies
\[
n_{\rm rad}(\mathcal L_{-,w})+
\dim\ker_{\rm rad}\mathcal L_{-,w}
=\dim Z\leq n_{\rm rad}(\mathcal L_{+,w})=2.
\]
Both terms on the left are at least one, proving~\eqref{eq:scalarimaginary}. The direct sum of the two scalar blocks gives~\eqref{eq:decoupledimaginary}.
\end{proof}

\begin{corollary}\label{cor:imaginarypersistence}
For every compact frequency rectangle $K$, after decreasing the smallness threshold in Theorem~\ref{thm:fixed}, every minimizer at $\lambda\in K$ and $0\leq\varepsilon<\varepsilon_K$ satisfies
\begin{equation}\label{eq:imaginarypersistence}
n_{\rm rad}(L_-)=2,\qquad
\ker_{\rm rad}L_-=\operatorname{span}\{(u,0),(0,v)\}.
\end{equation}
\end{corollary}
\begin{proof}
If the assertion were false arbitrarily close to zero, choose offending minimizers $U_n$ with $\varepsilon_n\downarrow0$ and, after extraction, $\lambda_n\to\lambda\in K$. Corollary~\ref{cor:fixed-compactness} and Lemma~\ref{lem:perturbation} give $U_n\to U_0$ strongly in $\X$, with $U_0$ a decoupled minimizer. The potentials converge in form norm from $H^s_{\rm rad}$ to $H^{-s}_{\rm rad}$; the critical part tends to zero because it is $\varepsilon_n$ times a uniformly bounded form. The relative compactness estimates give a common lower bound and, after a fixed positive shift, uniformly coercive forms. For the resolvent argument, let $T_n:H^s_{\rm rad}\to H^{-s}_{\rm rad}$ be the form operator of $L_{-,n}+c$, for one sufficiently large fixed $c$. Uniform coercivity gives uniformly bounded inverses, and
\[
T_n^{-1}-T_0^{-1}=T_n^{-1}(T_0-T_n)T_0^{-1}
\longrightarrow0
\quad\hbox{in }\mathcal L(H^{-s}_{\rm rad},H^s_{\rm rad}).
\]
Composing with the continuous inclusions of $L^2$ and into $L^2$ gives norm resolvent convergence on radial $L^2$.

The limiting operator has exactly two negative eigenvalues, counted with multiplicity, and a two dimensional zero eigenspace by~\eqref{eq:decoupledimaginary}. Zero is separated from the rest of its spectrum. Choose $\delta>0$ so that the spectral projection on $(-\delta,\delta)$ has rank two, and so that all negative eigenvalues lie below $-\delta$. Take disjoint closed contours around the zero cluster and all negative eigenvalues of the limit, with their crossings of the real axis in resolvent gaps. The corresponding projections are given by
\[
\mathsf P_n=\frac1{2\pi\mathrm i}\int_\Gamma(\zeta-L_{-,n})^{-1}\,\mathrm d\zeta.
\]
Resolvent convergence is uniform on each contour, so $\|\mathsf P_n-\mathsf P_0\|\to0$. Projections at distance less than one in operator norm have the same finite rank: restriction of either projection to the range of the other is injective. Both ranks are therefore two for large $n$. The common lower bound and uniform resolvent convergence on the remaining compact real gaps below a fixed positive level exclude additional negative eigenvalues outside these clusters. The exact phase vectors $(u_n,0)$ and $(0,v_n)$ already give two independent zero eigenvectors. They exhaust the cluster near zero, leaving exactly two negative eigenvalues and no additional kernel. This contradiction proves uniformity on $K$.
\end{proof}

\begin{lemma}\label{lem:scalarmassindex}
Assume the geometric conditions on $N,s,\eta$ in~\eqref{hyp:Dloc}, and let $w$ be a scalar radial nodal action minimizer with exponent $3<r<2_s^*$. On
\[
\{f\in H^s_{\rm rad}(\R^N;\R):\langle w,f\rangle_{L^2}=0\},
\]
the negative index of the form of $\mathcal L_{+,w}$ is two if $r>2+4s/N$, and one if $r<2+4s/N$. At $r=2+4s/N$ it is at least one. \end{lemma}
\begin{proof}
\emph{Step 1: the scaling derivative belongs to the form domain.}
The scalar version of Lemma~\ref{lem:stationregular} gives boundedness, continuity, vanishing at infinity, and $w\in H^{2s}$. Since $s>1/2$, each $\partial_{x_k}w$ belongs to $L^2$. Differentiation in distributions gives
\[
\bigl(( -\Delta)^s+\ell\bigr)\partial_{x_k}w
=(r-1)\mu|w|^{r-2}\partial_{x_k}w.
\]
The coefficient is bounded, hence $\partial_{x_k}w\in H^{2s}$. The potentials $-\mu|w|^{r-2}$ and $-(r-1)\mu|w|^{r-2}$ both tend to zero. For $s<1$, applying the bound state decay estimate in~\cite[Lemma C.2]{FLS} separately to $w$ and its nonzero derivatives gives
\[
|w(x)|+|\nabla w(x)|\leq C(1+|x|)^{-N-2s}.
\]
For $s=1$, the same eigenfunction equations with bounded potentials tending to zero give exponential decay, by the usual exterior comparison with an exponential supersolution. In either case $x\cdot\nabla w\in L^2$.

The Fourier multiplier identity
\[
(-\Delta)^s(x\cdot\nabla w)
=x\cdot\nabla(( -\Delta)^s w)+2s(-\Delta)^s w
\]
holds in distributions. Consequently
\[
\bigl(( -\Delta)^s+\ell\bigr)(x\cdot\nabla w)
=(r-1)\mu|w|^{r-2}(x\cdot\nabla w)+2s(-\Delta)^s w.
\]
Every term on the right is in $L^2$, so $x\cdot\nabla w\in H^{2s}$. In particular the frequency scaling below is differentiable in $H^s$. For instance this also follows directly by integrating
\[
w(e^t x)-w(x)=\int_0^t (x\cdot\nabla w)(e^\tau x)\,\mathrm d\tau
\]
in $H^s$ and using strong continuity of dilations.

\emph{Step 2: compute the derivative and its quadratic form.}
For $\omega>0$ define the exact family
\[
w_\omega(x)=\left(\frac\omega\ell\right)^{1/(r-2)}
w\left(\left(\frac\omega\ell\right)^{1/(2s)}x\right).
\]
It solves the scalar equation at frequency $\omega$, and $w_\ell=w$. Its derivative at $\omega=\ell$ is
\begin{equation}\label{eq:scalingspectralvector}
z_w=\frac{w}{(r-2)\ell}+\frac{x\cdot\nabla w}{2s\ell},
\qquad \mathcal L_{+,w}z_w=-w.
\end{equation}
Differentiating the mass scaling law~\eqref{eq:scalarlaw}, with $\sigma_r$ from Lemma~\ref{lem:scalar}, gives
\begin{equation}\label{eq:scalingmasspairing}
\langle w,z_w\rangle=\frac{\sigma_r}{2\ell}\|w\|_2^2,
\qquad
\langle\mathcal L_{+,w}z_w,z_w\rangle
=-\frac{\sigma_r}{2\ell}\|w\|_2^2.
\end{equation}

\emph{Step 3: separate the mass direction.}
If $\sigma_r\ne0$, every radial $f\in H^s$ has the unique decomposition
\[
f=f_0+c z_w,\qquad
c=\frac{\langle w,f\rangle}{\langle w,z_w\rangle},
\qquad \langle w,f_0\rangle=0.
\]
Equation~\eqref{eq:scalingspectralvector} gives
$\langle\mathcal L_{+,w}z_w,f_0\rangle=-\langle w,f_0\rangle=0$, and therefore
\[
\langle\mathcal L_{+,w}f,f\rangle
=\langle\mathcal L_{+,w}f_0,f_0\rangle
-c^2\frac{\sigma_r}{2\ell}\|w\|_2^2.
\]
The full radial index is two by Theorem~\ref{thm:exactrealindex}. If $r>2+4s/N$, then $\sigma_r<0$ and the last term is positive for $c\ne0$; imposing the mass constraint removes no negative direction. If $r<2+4s/N$, then $\sigma_r>0$ and the removed direction is negative; the remaining index is one. At the critical exponent, intersecting the two dimensional negative amplitude space in~\eqref{eq:scalaramplitudemorse} with the single mass hyperplane still leaves a negative subspace of dimension at least one.
\end{proof}

For a two component profile $U=(u,v)$ define the real radial Hilbert space
\[
\mathcal Y_U=\{(a_1,a_2)\in L^2_{\rm rad}(\R^N;\R)^2:
\langle u,a_1\rangle=\langle v,a_2\rangle=0\}.
\]
Let $P_U$ be its $L^2$ orthogonal projection, so explicitly
\begin{equation}\label{eq:massprojection}
P_U(a_1,a_2)=\left(a_1-\frac{\langle u,a_1\rangle}{\|u\|_2^2}u,
a_2-\frac{\langle v,a_2\rangle}{\|v\|_2^2}v\right).
\end{equation}
In the next proposition, $A$ is the selfadjoint operator associated with the form of $L_+$ restricted to $\mathcal Y_U\cap\X$, and $B=L_-|_{\mathcal Y_U}$. Thus $A=P_U L_+$ on its operator domain.

\begin{proposition}\label{prop:realmode}
Assume~\eqref{hyp:Dloc} and let $U$ be a minimizer for which Corollary~\ref{cor:imaginarypersistence} holds. If the constrained real form has $n(A)>2$, then the full radial linearized generator $\mathcal B$ has a real eigenvalue $\sigma>0$.
\end{proposition}
The proof compares the constrained real and imaginary Hessians through a selfadjoint operator pencil. After establishing the spectral decomposition and compactness needed for the pencil, we use the index gap to find a zero of the pencil and restore the phase components to obtain an eigenvector of the original generator.

\begin{proof}
\emph{Step 1: bounded difference and the imaginary spectral decomposition.}
By Corollary~\ref{cor:imaginarypersistence}, $\mathcal Y_U=(\ker_{\rm rad}L_-)^\perp$. The zero eigenvalue is isolated since the essential spectrum starts at a positive frequency. Thus $0\notin\sigma(B)$ and $n(B)=2$. In particular, $B^{-1}$ is bounded. The space $\mathcal Y_U$ decomposes into two subspaces invariant under $B$: its negative eigenspace, which has dimension two, and a positive spectral subspace on which $B\geq c>0$.

The difference of the uncompressed blocks is
\begin{align*}
((L_--L_+)a)_j={}&(r_j-2)\mu_j|u_j|^{r_j-2}a_j
+\varepsilon(h-2)P_j|u_j|^{h-2}a_j\\
&+\varepsilon h g_j\bigl(\gamma_jK_\eta*(g_ja_j)
+\beta K_\eta*(g_ka_k)\bigr).
\end{align*}
Lemma~\ref{lem:stationregular} gives bounded $u_j,P_j$ and $g_j\in L^2\cap L^\infty$. Thus the multiplication terms are bounded on $L^2$. Split the integral kernel into $|x-y|<1$ and $|x-y|\geq1$. The near part is bounded on $L^2$ by Young's inequality because $\eta<N$. The square of the far kernel is bounded by $|g_j(x)|^2|g_k(y)|^2$, so the far part is Hilbert--Schmidt. Hence
\[
W=P_U(L_--L_+)|_{\mathcal Y_U}
\]
is bounded and selfadjoint on $\mathcal Y_U$. On this space $A=B-W$. To verify compactness at the form level, write $\iota:\mathcal Y_U\cap\X\to\X$ for the inclusion with the $H^s$ norm on its domain. For $f,g\in\mathcal Y_U\cap\X$,
\[
 \langle W f,g\rangle
 =\langle (L_--L_+)\iota f,\iota g\rangle .
\]
The difference $L_--L_+:\X\to\X^*$ is compact by the profile approximation in Theorem~\ref{thm:spectralforms}. Consequently $\iota^*(L_--L_+)\iota$ is compact into $(\mathcal Y_U\cap\X)^*$. The shifted form norm of $B$ is equivalent to the $H^s$ norm, so $W$ is form compact relative to $B$. Since $\mathcal Y_U$ reduces $L_-$ and $W$ is bounded on $\mathcal Y_U$, the operator domains agree,
\[
D(A)=D(B)=\mathcal Y_U\cap H^{2s}_{\rm rad}(\R^N;\R)^2.
\]
The equality $A=P_UL_+$ on this domain follows by testing against $\mathcal Y_U\cap\X$.

\emph{Step 2: a selfadjoint pencil loses a negative direction.}
For $t\geq0$ consider
\begin{equation}\label{eq:indefinitepencil}
A+tB^{-1}=B+tB^{-1}-W.
\end{equation}
Write $\lambda_* =\min\{\lambda_1,\lambda_2\}>0$. The essential spectrum of $B$ lies in $[\lambda_*,\infty)$; removing the finite dimensional phase kernel changes no essential spectrum. Spectral calculus gives $b+t/b\geq\lambda_*$ there. The form domain of $B+tB^{-1}$ is unchanged and its shifted form norm is equivalent to that of $B$, so the form compactness of $W$ still applies. Consequently the essential spectrum of the pencil stays in $[\lambda_*,\infty)$, and its nonpositive spectrum is discrete with finite multiplicities.

Denote the pencil by $T(t)$. Since $B^{-1}$ is bounded, $T(t)$ is norm resolvent continuous and has a common lower bound on bounded parameter intervals. Its negative index is finite and constant on each connected set where zero lies in the resolvent set, by the spectral projection argument in Corollary~\ref{cor:imaginarypersistence}.

Choose the negative spectral subspace of $A$, on which $\langle Af,f\rangle\leq-c_A\|f\|_2^2$ for some $c_A>0$. For $0<t<c_A/\|B^{-1}\|$ this subspace is still negative for $T(t)$, so $n(T(t))\geq n(A)>2$. For large $t$, spectral calculus on the positive spectral subspace of $B$ gives
\[
\langle(B+tB^{-1}-W)f,f\rangle
\geq(2\sqrt t-\|W\|)\|f\|_2^2>0
\]
once $2\sqrt t>\|W\|$. This subspace has codimension two, so $n(T(t))\leq2$ for large $t$. If zero never belonged to the spectrum for $t>0$, continuity and the positive essential spectral gap would make the negative index constant on $(0,\infty)$. The two different counts contradict this. Therefore some $t_*>0$ has a nonzero kernel vector $a\in\mathcal Y_U$.

\emph{Step 3: restore the phase components of the eigenvector.}
Set $\sigma=\sqrt{t_*}$ and define
\begin{equation}\label{eq:restorephase}
b=\sigma B^{-1}a-\sigma^{-1}(1-P_U)L_+a.
\end{equation}
The second term belongs to $\operatorname{span}\{(u,0),(0,v)\}=\ker_{\rm rad}L_-$. The kernel equation for the pencil reads
\[
P_UL_+a=-t_*B^{-1}a.
\]
Consequently the two unprojected equations are
\[
L_-b=\sigma a,\qquad
-L_+a=t_*B^{-1}a-(1-P_U)L_+a=\sigma b.
\]
All vectors belong to the required operator domains: the blocks are bounded $L^2$ perturbations of the free operator, their domains are $H^{2s}$, and $P_U$ preserves $H^{2s}$. Furthermore $\operatorname{diag}(L_+,L_-)(a,b)=(-\sigma b,\sigma a)\in H^s\times H^s$, so the vector also belongs to the generator domain in the energy space realization. Thus $(a,b)$ is a nonzero eigenvector of $\mathcal B$ with eigenvalue $\sigma>0$.
\end{proof}

\begin{lemma}\label{lem:phaseslice}
Assume~\eqref{hyp:H} and~\eqref{hyp:Dloc}. Let $U=(u_1,u_2)\in H^s_{\rm rad}(\R^N;\R)^2$ be a stationary solution at positive frequencies, with both components nonzero. Regard $\mathcal H_{\rm rad}=H^s_{\rm rad}(\R^N;\mathbb C)^2$ as a real Hilbert space. For $Z=(z_1,z_2)\in\mathcal H_{\rm rad}$, write
\[
\begin{aligned}
m_1&=\|u_1\|_2^2,& m_2&=\|u_2\|_2^2,\\
c_1(Z)&=\int_{\R^N}z_1(x)u_1(x)\,\mathrm dx,&
c_2(Z)&=\int_{\R^N}z_2(x)u_2(x)\,\mathrm dx.
\end{aligned}
\]
On the open set where $c_1(Z)\ne0$ and $c_2(Z)\ne0$, define the phase normalization map by
\begin{equation}\label{eq:phaseprojection}
\mathcal R(Z)=\left(
\frac{\overline{c_1(Z)}}{|c_1(Z)|}z_1,
\frac{\overline{c_2(Z)}}{|c_2(Z)|}z_2\right).
\end{equation}
Its image is the slice $\Sigma=\{Z:c_j(Z)\in(0,\infty),\ j=1,2\}$. It fixes $\Sigma$, is smooth over the real scalars, and is invariant under the two independent phases. Its derivative at $U$ is
\begin{equation}\label{eq:phaseprojectionderivative}
Q_{\rm ph}h=\left(
h_1-\mathrm i u_1\frac{\operatorname{Im}c_1(h)}{m_1},\quad
h_2-\mathrm i u_2\frac{\operatorname{Im}c_2(h)}{m_2}\right).
\end{equation}
Thus $Q_{\rm ph}$ is a bounded projection onto
$T=\{h:\operatorname{Im}c_j(h)=0,\ j=1,2\}$, with kernel
$\mathcal P=\operatorname{span}_{\R}\{(\mathrm i u_1,0),(0,\mathrm i u_2)\}$.
In real coordinates it is $(a,b)\mapsto(a,P_Ub)$.

Let $\Phi_t$ be the rotating frame flow for short times at this stationary profile and let $S(t)=D\Phi_t(U)$. Wherever the flow compositions are defined, set
\begin{equation}\label{eq:projectedtimemap}
F_t(Z)=\mathcal R(\Phi_t(Z)),\qquad Z\in\Sigma.
\end{equation}
Let $\widehat S(t)$ be the induced group on $\mathcal H_{\rm rad}/\mathcal P$, and let $\jmath:T\to\mathcal H_{\rm rad}/\mathcal P$ be the map $h\mapsto[h]$. Then $\jmath$ is a bounded isomorphism, $F_{t+r}=F_t\circ F_r$, $F_t(U)=U$, and
\begin{equation}\label{eq:quotientconjugacy}
DF_t(U)=Q_{\rm ph}S(t)|_T,\qquad
\jmath\,DF_t(U)=\widehat S(t)\jmath.
\end{equation}
Finally there is a constant $C$ on a sufficiently small neighborhood of the phase orbit such that
\begin{equation}\label{eq:phaseorbitcomparison}
\operatorname{dist}(Z,\mathcal O_{\rm ph}(U))
\leq\|\mathcal R(Z)-U\|_{H^s}
\leq C\operatorname{dist}(Z,\mathcal O_{\rm ph}(U)).
\end{equation}
\end{lemma}
\begin{proof}
Since $c_j(U)=m_j>0$, all formulas are defined near $U$ and its phase orbit. The identity $c_j(\mathcal R(Z))=|c_j(Z)|$ proves the slice assertion. Differentiating $\overline c/|c|$ at the positive real number $m_j$ gives $-\mathrm i\operatorname{Im}(\mathrm dc)/m_j$, proving~\eqref{eq:phaseprojectionderivative}. The same formula proves the stated range, kernel, and direct sum $\mathcal H_{\rm rad}=T\oplus\mathcal P$.

Writing $g_\theta Z=(e^{\mathrm i\theta_1}z_1,e^{\mathrm i\theta_2}z_2)$, we have $\mathcal R(g_\theta Z)=\mathcal R(Z)$. Phase equivariance and uniqueness give $\Phi_t(g_\theta Z)=g_\theta\Phi_t(Z)$. Hence
\[
\mathcal R(\Phi_t(\mathcal R(W)))=\mathcal R(\Phi_t(W)),
\qquad F_t\circ F_r=F_{t+r}.
\]

Every phase translate of $U$ is stationary in the rotating frame. Differentiating this assertion gives $S(t)p=p$ for $p\in\mathcal P$. Thus $S(t)$ descends to the quotient and
\[
Q_{\rm ph}S(t)Q_{\rm ph}=Q_{\rm ph}S(t).
\]
The chain rule gives the first identity in~\eqref{eq:quotientconjugacy}; taking equivalence classes gives its second identity. The inverse of $\jmath$ is $[h]\mapsto Q_{\rm ph}h$, well defined and bounded in the quotient norm. In particular, for $M=DF_\tau(U)$,
\[
M^k=Q_{\rm ph}S(k\tau)|_T\qquad(k\geq0).
\]

For the distance comparison, $\mathcal R(Z)$ is a phase translate of $Z$, proving the first inequality. Choose phases minimizing $\|Z-g_\theta U\|$; they exist by compactness of the phase torus. After applying $g_{-\theta}$, this point is close to $U$ and has the same projected representative. Smoothness gives a Lipschitz estimate on a sufficiently small neighborhood
$\|\mathcal R(g_{-\theta}Z)-\mathcal R(U)\|\leq C\|g_{-\theta}Z-U\|$, proving the second inequality.
\end{proof}
The nonlinear argument requires growth estimates in the energy norm. We verify the energy space hypotheses of the Hamiltonian theory, including its domain condition at the entire kernel of the Hessian, before applying the phase projection.

\begin{lemma}\label{lem:hamiltonianhypotheses}
Assume~\eqref{hyp:H} and~\eqref{hyp:Dloc}, and let $U=(u,v)\in\X$ be a stationary profile at positive frequencies. Set
\[
\mathcal Z=H^s_{\rm rad}(\R^N;\R)^4,\qquad
\mathcal H_0=L^2_{\rm rad}(\R^N;\R)^4,\qquad
\mathcal Z^*=H^{-s}_{\rm rad}(\R^N;\R)^4.
\]
With the duality induced by the $L^2$ pairing, define
\[
\begin{gathered}
\mathcal L=\operatorname{diag}(L_+,L_-):\mathcal Z\longrightarrow\mathcal Z^*,
\qquad J_0(a,b)=(b,-a),\\
J:D(J)=\mathcal Z\subset\mathcal Z^*\longrightarrow\mathcal Z,
\qquad Jf=J_0f.
\end{gathered}
\]
The pair $(J,\mathcal L)$ satisfies (H1)--(H3) of~\cite[Section 2.1]{LZ}. In particular, its generator has the domain
\begin{equation}\label{eq:hamiltoniandomain}
D(\mathcal B)=\{z\in\mathcal Z:\mathcal Lz\in\mathcal Z\},
\qquad \mathcal B=J\mathcal L,
\end{equation}
and generates a strongly continuous group on $\mathcal Z$ with the exponential trichotomy of~\cite[Theorem 2.2]{LZ}. This group equals the derivative at $U$ of the rotating frame nonlinear flow. \end{lemma}

\begin{proof}
\emph{Step 1: the operator in (H1).}
The space $D(J)=\mathcal Z$ is dense in $\mathcal Z^*$, since it contains the real radial smooth compactly supported functions. If $f_n\to f$ in $\mathcal Z^*$ and $Jf_n\to g$ in $\mathcal Z$, then $f_n=-J_0(Jf_n)\to-J_0g$ in $\mathcal Z$. The continuous embedding into $\mathcal Z^*$ gives $f=-J_0g\in\mathcal Z$ and $Jf=g$. Thus $J$ is closed.

For $f\in\mathcal Z^*$, membership in $D(J^*)$ means that some $w\in\mathcal Z$ satisfies
\[
\langle f,Jg\rangle=\langle g,w\rangle\qquad(g\in D(J)).
\]
Testing first on radial smooth functions gives $w=-J_0f$ as an identity in $\mathcal Z^*$. Hence $w\in\mathcal Z$ forces $f=J_0w\in\mathcal Z$. Conversely, if $f\in\mathcal Z$, the skew symmetry of the constant matrix $J_0$ gives this identity with $w=-J_0f$. Therefore
\begin{equation}\label{eq:hamiltonianadjoint}
D(J^*)=D(J)=\mathcal Z,\qquad J^*=-J.
\end{equation}
The adjoint here is the Banach space dual operator for $\mathcal Z^*\to\mathcal Z$, as in~\cite{LZ}.

\emph{Step 2: the bounded symmetric form and splitting in (H2).}
Write $D_j=(-\Delta)^s+\lambda_j$ and
\[
\mathcal L_0=\operatorname{diag}(D_1,D_2,D_1,D_2),
\qquad \mathcal V=\mathcal L-\mathcal L_0.
\]

\emph{(a) Boundedness and the operator realization.}
Lemma~\ref{lem:stationregular} gives $u_j,P_j\in L^\infty$ and $g_j\in L^2\cap L^\infty$. For $T_{jk}f=g_j(K_\eta*(g_kf))$, the kernel estimates in the proof of Proposition~\ref{prop:realmode} give boundedness on $L^2$. The multiplication terms are bounded, so $\mathcal V$ is bounded on $\mathcal H_0$. Kernel symmetry and the common coefficient of the two cross terms give $T_{jk}^*=T_{kj}$ and $\mathcal V^*=\mathcal V$. Thus
\[
|\langle\mathcal Lz,w\rangle|\leq C_U\|z\|_{\mathcal Z}\|w\|_{\mathcal Z},
\qquad \langle\mathcal Lz,w\rangle=\langle\mathcal Lw,z\rangle.
\]
The associated selfadjoint operator $\mathcal L_2$ on $\mathcal H_0$ satisfies
\begin{equation}\label{eq:hessianLtwo}
\mathcal L_2=\mathcal L_0+\mathcal V,\qquad
D(\mathcal L_2)=H^{2s}_{\rm rad}(\R^N;\R)^4.
\end{equation}
Both the free operator and the perturbation preserve radial functions.

\emph{(b) Finite index and a coercive positive space.}
The profile approximation in the proof of Theorem~\ref{thm:spectralforms} shows that $\mathcal V:\mathcal Z\to\mathcal Z^*$ is compact. That argument uses only a fixed $H^s$ profile and the HLS INEQUALITY estimates, so it applies to the present stationary state. Since $\lambda_*:=\min\{\lambda_1,\lambda_2\}>0$, the essential spectrum of $\mathcal L_2$ is bounded below by $\lambda_*$. The operator is bounded below, and its nonpositive spectrum therefore consists of finitely many eigenvalues of finite multiplicity.

Let $P_-,P_0$ be its $L^2$ spectral projections onto the negative spectrum and zero, and put $P_+=1-P_--P_0$. The ranges of $P_-$ and $P_0$ are finite dimensional subspaces of $H^{2s}$. In particular these projections are bounded on $\mathcal Z$, and
\begin{equation}\label{eq:hamiltoniansplitting}
\mathcal Z=\mathcal Z_-\oplus\ker\mathcal L\oplus\mathcal Z_+,
\qquad \mathcal Z_-=\operatorname{ran}P_-,\quad
\mathcal Z_+=P_+\mathcal Z,\quad \ker\mathcal L=\operatorname{ran}P_0.
\end{equation}
The kernel equality follows from the form representation: a weak null vector belongs to $D(\mathcal L_2)$ and is an operator null vector. The three summands are closed and orthogonal for both the $L^2$ pairing and the Hessian form. For $q_U(z)=\langle\mathcal Lz,z\rangle$, spectral calculus gives $q_U(z)<0$ on $\mathcal Z_-\setminus\{0\}$. There is also $c_0>0$ with $q_U(z)\geq c_0\|z\|_2^2$ on $\mathcal Z_+$, since zero is separated from the positive spectrum. Boundedness of $\mathcal V$ and positivity of the free frequencies give constants $c_1>0$ and $C_1\geq0$ such that
\[
q_U(z)\geq c_1\|z\|_{\mathcal Z}^2-C_1\|z\|_2^2
\qquad(z\in\mathcal Z).
\]
For $z\in\mathcal Z_+$ the two inequalities imply
\begin{equation}\label{eq:hamiltoniancoercivity}
q_U(z)\geq\frac{c_1}{1+C_1/c_0}\|z\|_{\mathcal Z}^2.
\end{equation}
This proves (H2.a)--(H2.b).

\emph{Step 3: the annihilator condition (H3).}
Choose an $L^2$ orthonormal basis $e_1,\ldots,e_m$ of $\ker\mathcal L$. If $f\in\mathcal Z^*$ vanishes on $\mathcal Z_-\oplus\mathcal Z_+$, decomposition~\eqref{eq:hamiltoniansplitting} gives, for every $z\in\mathcal Z$,
\[
\langle f,z\rangle=\langle f,P_0z\rangle
=\sum_{\ell=1}^m\langle f,e_\ell\rangle(e_\ell,z)_{L^2}.
\]
Thus, using the $L^2$ embedding into $\mathcal Z^*$,
\begin{equation}\label{eq:hamiltonianannihilator}
(\mathcal Z_-\oplus\mathcal Z_+)^{\rm ann}
=\operatorname{span}\{e_1,\ldots,e_m\}\subset\mathcal Z=D(J).
\end{equation}
This verifies (H3) for the chosen splitting.

\emph{Step 4: the generator and variational flow.}
All three hypotheses now hold. Theorems 2.1--2.3 of~\cite{LZ} give the group, its finite dimensional stable and unstable spaces, and polynomial growth on its invariant center space. In particular, for some $C>0$ and integer $d\geq0$,
\begin{equation}\label{eq:hamiltoniantrichotomy}
\begin{aligned}
\mathcal Z&=\mathcal Z^{\rm u}\oplus\mathcal Z^{\rm c}\oplus\mathcal Z^{\rm s},\\
\|e^{t\mathcal B}|_{\mathcal Z^{\rm c}}\|_{\mathcal L(\mathcal Z)}
&\leq C(1+|t|^d).
\end{aligned}
\end{equation}

It remains to identify the abstract group with the variational evolution. The form representation and~\eqref{eq:hessianLtwo} give the exact domain description
\[
D(\mathcal B)=\{z\in H^{2s}_{\rm rad}(\R^N;\R)^4:
\mathcal L_2z\in\mathcal Z\},\qquad
\mathcal Bz=J_0\mathcal L_2z.
\]
On $\mathcal H_0$, $\mathcal B_0=J_0\mathcal L_0$ is skewadjoint with domain $H^{2s}_{\rm rad}$: $J_0$ is skewadjoint and commutes with the two identical free blocks. Since $J_0\mathcal V$ is bounded on $\mathcal H_0$, the bounded perturbation theorem gives a unique $L^2$ mild evolution for
\begin{equation}\label{eq:hamiltonianmild}
z(t)=e^{t\mathcal B_0}z(0)
+\int_0^t e^{(t-r)\mathcal B_0}J_0\mathcal Vz(r)\,\mathrm dr.
\end{equation}
For initial data in $D(\mathcal B)$, the energy space group is a classical solution in $\mathcal Z$ and satisfies this formula in $L^2$. Density of the generator domain and continuity of both groups extend the identity to every initial vector in $\mathcal Z$.

By Theorem~\ref{thm:lwp} and Lemma~\ref{lem:stationregular}, the derivative of the rotating frame flow at $U$ solves~\eqref{eq:linearized}. Its nonlinear linearized coefficients are exactly $\mathcal V$. They are bounded on $L^2$, so its Duhamel equation is~\eqref{eq:hamiltonianmild}; uniqueness there identifies the derivative with $e^{t\mathcal B}$. Iterating along the stationary solution proves this identity on each finite time interval.
\end{proof}

\begin{proposition}\label{prop:nonlinearcriterion}
Assume~\eqref{hyp:H} and~\eqref{hyp:Dloc}, and let $U=(u,v)\in\X$ be a stationary profile at positive frequencies with two nonzero components. If its linearized generator $\mathcal B$ has an eigenvalue with positive real part, the standing wave is orbitally unstable in the radial energy space. The perturbations witnessing instability can be chosen with exactly the same two masses as $U$.
\end{proposition}
The unstable spectral subspace yields mass preserving escape from the phase orbit.

\begin{proof}
\emph{Step 1: isolate the fastest unstable modes.}
Lemma~\ref{lem:hamiltonianhypotheses} identifies the variational group $S(t)=e^{t\mathcal B}$ on the real radial energy space and gives~\eqref{eq:hamiltoniantrichotomy}. Its unstable spectrum is nonempty by hypothesis and consists of finitely many eigenvalues, counted with algebraic multiplicity. Let $\alpha>0$ be their largest real part, and let $E_*$ be the real invariant sum of the generalized eigenspaces with real part $\alpha$, grouping conjugate eigenvalues together. Take $E_{\rm rest}$ to be the direct sum of the remaining unstable spaces, the stable space and the center space. Finite dimensional Jordan estimates on the unstable and stable spaces, together with~\eqref{eq:hamiltoniantrichotomy}, give constants $C>0$, an integer $d\geq0$, and $0\leq\alpha_0<\alpha$ such that
\begin{equation}\label{eq:fastestmodegap}
\|S(t)|_{E_{\rm rest}}\|\leq C(1+t^d)e^{\alpha_0t}\qquad(t\geq0).
\end{equation}
Here $\alpha_0$ is the maximum of zero and the real parts of the remaining unstable eigenvalues.

\emph{Step 2: the projected time map preserves the unstable splitting.}
Fix $\tau>0$. Theorem~\ref{thm:lwp} gives a $C^1$ rotating frame time-$\tau$ map $\Phi_\tau$ near $U$, by covering its stationary trajectory over $[0,\tau]$ with finitely many short existence intervals. Apply Lemma~\ref{lem:phaseslice} and use precisely $F_\tau(Z)=\mathcal R(\Phi_\tau(Z))$ for $Z\in\Sigma$. Since $\Sigma$ is relatively open in $U+T$, its coordinates give
\[
F_\tau(U+h)-U=Mh+R(h),\qquad
M=Q_{\rm ph}S(\tau)|_T,\qquad \|R(h)\|=o(\|h\|).
\]
Since $S(\tau)$ fixes $\mathcal P$ and $S(\tau)-1$ is invertible on $E_*$, projection onto $E_*$ shows that $\mathcal P\subset E_{\rm rest}$. Define
\[
E_u=Q_{\rm ph}E_*,\qquad E_c=Q_{\rm ph}E_{\rm rest}
=E_{\rm rest}\cap T.
\]
The map $Q_{\rm ph}|_{E_*}$ is injective: its kernel is $E_*\cap\mathcal P=\{0\}$. Both spaces are closed, and $T=E_u\oplus E_c$. Indeed applying $Q_{\rm ph}$ to the original decomposition gives their sum; if $Q_{\rm ph}e=Q_{\rm ph}f$ with $e\in E_*$ and $f\in E_{\rm rest}$, then $e-f\in\mathcal P\subset E_{\rm rest}$, so $e=0$ and the intersection is zero. The resulting projections are bounded.

For $e\in E_*$, identity~\eqref{eq:quotientconjugacy} gives
\[
M Q_{\rm ph}e=Q_{\rm ph}S(\tau)e.
\]
Thus $M|_{E_u}$ is conjugate to $S(\tau)|_{E_*}$, with all algebraic multiplicities and Jordan blocks preserved. In particular $E_u\ne\{0\}$ and every spectral value there has modulus $r=e^{\alpha\tau}>1$. The same identity shows invariance of $E_c$. For $h\in E_c$, the growth bound from Step 1 yields
\[
\|M^kh\|\leq C(1+(k\tau)^d)e^{\alpha_0k\tau}\|h\|,
\qquad k\geq0,
\]
for some finite $d$. Taking $k$th roots gives spectral radius at most $e^{\alpha_0\tau}<r$ on $E_c$. This proves the required spectral separation on the actual phase slice.

\emph{Step 3: a cone argument for the nonlinear time map.}
Choose numbers $1<r_0<r_1<r$ with the spectral radius on $E_c$ below $r_0$. Equivalent norms on the two invariant spaces give
$\|M h_c\|\leq r_0\|h_c\|$ and $\|M h_u\|\geq r_1\|h_u\|$; the latter follows by applying the spectral radius formula to the inverse on the finite dimensional space. On a sufficiently small neighborhood the remainder is smaller than a fixed small multiple of $\|h_u\|+\|h_c\|$. For $h=h_u+h_c$ in the cone $\|h_c\|\leq\|h_u\|$ and sufficiently small, choose $\epsilon>0$ with $r_0+2\epsilon<r_1-2\epsilon$ and $r_1-2\epsilon>1$. The two components of the next iterate satisfy
\[
\|(F_\tau(U+h)-U)_c\|\leq(r_0+2\epsilon)\|h_u\|,
\qquad
\|(F_\tau(U+h)-U)_u\|\geq(r_1-2\epsilon)\|h_u\|.
\]
Thus the cone is forward invariant while the iterates remain in the neighborhood, and the unstable component grows by a fixed factor greater than one. Choose a radius $R>0$ such that the time-$\tau$ map and phase coordinates are defined on the ball of radius $R$. Shrinking $R$ if necessary, differentiability gives
\[
\|F_\tau(U+h)-U\|\leq C_\tau\|h\|\qquad(\|h\|<R).
\]
Choose $0<\rho<R/(2\max\{1,C_\tau\})$ inside the cone estimate neighborhood. Starting with a nonzero sufficiently small point in the cone, there is a first integer $k$ such that $\|F_\tau^k(U+h)-U\|\geq\rho$: otherwise its unstable component would grow without bound while every displacement remained below $\rho$. Every iterate up to this first exit exists, because its preceding displacement has norm below $\rho$. The exit displacement is at most $C_\tau\rho<R$, so it is still in the phase chart. Lemma~\ref{lem:phaseslice} identifies these iterates with $Z\mapsto\mathcal R(\Phi_{k\tau}(Z))$ and gives the distance comparison~\eqref{eq:phaseorbitcomparison}. Hence the exit is a fixed separation from the phase orbit at the actual time $k\tau$ in the original solution's lifespan.

\emph{Step 4: preserve both masses exactly.}
Since $Q_{\rm ph}$ changes only imaginary phase directions, the real mass functionals are unchanged by $Q_{\rm ph}$. Linearized mass conservation therefore gives $\ell_j(Mh)=\ell_j(h)$ on $T$, where $\ell_j(h)=\operatorname{Re}c_j(h)$. On $E_u$ the map $M-1$ is invertible, so both functionals vanish there. Choose $0\ne h=(h_1,h_2)\in E_u$, written in complex coordinates on the phase slice. For $\delta>0$ define
\begin{equation}\label{eq:masspreservingunstabledata}
(Z_\delta)_j=
\frac{\|u_j\|_2}{\|u_j+\delta h_j\|_2}
(u_j+\delta h_j),\qquad (u_1,u_2)=(u,v).
\end{equation}
Since $\operatorname{Re}\langle u_j,h_j\rangle=0$,
\[
\|u_j+\delta h_j\|_2^2
=\|u_j\|_2^2+\delta^2\|h_j\|_2^2.
\]
The prefactor in~\eqref{eq:masspreservingunstabledata} is therefore $1+O(\delta^2)$, and
\[
Z_\delta=U+\delta h+O_{H^s}(\delta^2).
\]
The positive real prefactors preserve the conditions defining the phase slice. The unstable component of the initial displacement is $\delta h+O(\delta^2)$ and its complementary component is $O(\delta^2)$, so it belongs to the cone for small $\delta$. The exit argument applies, and both masses are exactly those of $U$. Taking any sequence $\delta\downarrow0$ proves the proposition.
\end{proof}

\begin{lemma}\label{lem:fullorbitcomparison}
Let $N\geq2$, $s\geq0$ and $U,Z\in H^s_{\rm rad}(\R^N;\mathbb C)^2$. Put
\[
 j_N(t)=\frac1{|\mathbb S^{N-1}|}\int_{\mathbb S^{N-1}}\cos(t\omega_1)\,\mathrm d\omega,
 \qquad m_N=\inf_{t\geq0}j_N(t),\qquad
 \kappa_N=\left(\frac{1+m_N}{2}\right)^{1/2}.
\]
With either the Bessel $H^s$ norm or the norm $(\|f\|_2^2+[f]_s^2)^{1/2}$, one has
\begin{equation}\label{eq:globalorbitdistance}
 \kappa_N\dist_{\mathcal H}(Z,\mathcal O_{\rm ph}(U))
 \leq\dist_{\mathcal H}(Z,\mathcal O(U))
 \leq\dist_{\mathcal H}(Z,\mathcal O_{\rm ph}(U)).
\end{equation}
The constant $\kappa_N$ is positive.
\end{lemma}
\begin{proof}
The first coordinate of normalized surface measure has an integrable density on $(-1,1)$ for $N\geq2$. Hence $j_N$ is continuous, $j_N(t)>-1$ for every $t$, and $j_N(t)\to0$ as $t\to\infty$. It follows that $-1<m_N\leq0$.

Write $\tau_y f=f(\cdot-y)$ and let $R$ be the orthogonal projection onto radial functions, obtained by averaging over $O(N)$. For radial $f$, spherical averaging in Fourier variables gives
\[
 \widehat{R\tau_y f}(\xi)=j_N(|y||\xi|)\widehat f(\xi).
\]
Both choices of the $H^s$ norm have radial Fourier weights. With $c=(1+m_N)/2$ we have $|j_N(t)-c|\leq1-c$. Thus $\|R\tau_y f-cf\|_{H^s}\leq(1-c)\|f\|_{H^s}$. For each component, using the complex inner product and radiality of $z_j$, we obtain
\[
 |\langle z_j,\tau_y u_j\rangle_{H^s}|
 \leq c|\langle z_j,u_j\rangle_{H^s}|+(1-c)\|z_j\|_{H^s}\|u_j\|_{H^s}.
\]
Minimizing over the two phases for a fixed translation $y$ gives
\begin{align*}
 \inf_{\theta_1,\theta_2}\sum_{j=1}^2\|z_j-e^{\mathrm i\theta_j}\tau_y u_j\|_{H^s}^2
 &=\sum_{j=1}^2\bigl(\|z_j\|_{H^s}^2+\|u_j\|_{H^s}^2
                      -2|\langle z_j,\tau_y u_j\rangle_{H^s}|\bigr)\\
 &\geq c\dist_{\mathcal H}(Z,\mathcal O_{\rm ph}(U))^2
       +(1-c)\sum_{j=1}^2(\|z_j\|_{H^s}-\|u_j\|_{H^s})^2 .
\end{align*}
Taking the infimum over $y$ proves the first inequality in~\eqref{eq:globalorbitdistance}. Taking $y=0$ gives the second.

\end{proof}

We establish a constrained index gap in the decoupled limit and extend it to small coupling. The resulting growing mode gives mass preserving escape from the full orbit.

\begin{proof}[Proof of Theorem~\ref{thm:unconditional}]
\emph{Step 1: short time dynamics and the exact imaginary index.}
Condition~\eqref{hyp:U} implies~\eqref{hyp:Dloc}. Theorem~\ref{thm:lwp} gives a $C^1$ radial flow for short times and conservation of both masses. On a fixed $K$, reduce the coefficient threshold so that Theorem~\ref{thm:fixed} and Corollary~\ref{cor:imaginarypersistence} apply. In particular, the latter gives $n_{\rm rad}(L_-)=2$ and $\ker_{\rm rad}L_-=\operatorname{span}\{(u,0),(0,v)\}$.

\emph{Step 2: at least three real negative directions survive the two masses.}

\emph{(a) The decoupled index.} At $\varepsilon=0$, let $U_0=(u_0,v_0)$ be any decoupled minimizer. At least one of $p,q$ is greater than $2+4s/3$. For that scalar component, Lemma~\ref{lem:scalarmassindex} gives a two dimensional negative subspace orthogonal to its profile. The other component supplies at least one negative direction orthogonal to its profile, whether its exponent is subcritical, critical or supercritical. The direct sum is therefore a subspace of dimension at least three on which the constrained real form is negative definite.

\emph{(b) Persistence under coupling.} This lower bound persists for every sufficiently small $\varepsilon$, uniformly for $\lambda\in K$. To prove this uniformity, suppose instead that there are $\varepsilon_n\downarrow0$, frequencies $\lambda_n\in K$, and minimizers $U_n$ whose constrained real forms have index at most two. Passing to a subsequence gives
\[
\lambda_n\to\lambda_0,\qquad U_n\to U_0\quad\text{strongly in }\X,
\]
where $U_0$ is a decoupled minimizer, by Lemma~\ref{lem:perturbation}. Let $V$ be a fixed three dimensional negative subspace of its constrained real form. Formula~\eqref{eq:massprojection} and strong convergence give
\[
P_{U_n}f\to P_{U_0}f=f\quad\text{in }\X\quad(f\in V),
\]
uniformly on the unit sphere of $V$. The same strong convergence and the Hartree estimates give convergence of the real Hessians in form norm from $\X$ to $\X^*$. Consequently
\[
\langle L_{+,n}P_{U_n}f,P_{U_n}f\rangle
\longrightarrow\langle L_{+,0}f,f\rangle
\]
uniformly on that sphere. The right side has a strictly negative maximum by finite dimensionality. For large $n$, the map $P_{U_n}$ is injective on $V$ and its image is a three dimensional negative subspace satisfying both mass constraints. This contradicts the assumed index bound. We have proved
\begin{equation}\label{eq:verifiedindexgap}
n\bigl(P_U L_+|_{\mathcal Y_U}\bigr)\geq3>2
=n\bigl(L_-|_{\mathcal Y_U}\bigr)
\end{equation}
for every minimizer at every sufficiently small coefficient on $K$.

\emph{Step 3: a real eigenvalue and actual departure from the phase orbit.}
Proposition~\ref{prop:realmode} applies to~\eqref{eq:verifiedindexgap} and produces an eigenvalue $\sigma>0$ of the full radial generator. Proposition~\ref{prop:nonlinearcriterion} then gives initial data with exactly the same two masses and a fixed positive separation from the phase orbit at times in their lifespans. Denote this fixed separation from the phase orbit by $d_U>0$. All smallness restrictions used to reach this point depend on $K$ and the fixed coefficients and exponents, so their minimum gives $\varepsilon_K^{\rm inst}>0$.

\emph{Step 4: escape from the full orbit for every $s$ in~\eqref{hyp:U}.}
The perturbations from Step 3 are radial, preserve both masses exactly, and converge to $U$ in the full $H^s$ norm. Their solutions remain radial throughout their existence intervals by Theorem~\ref{thm:lwp}. Lemma~\ref{lem:fullorbitcomparison}, applied at the escape times, gives
\[
\dist_{H^s\times H^s}(\Psi^{(n)}(t_n),\mathcal O(U))
\geq\kappa_3 \dist_{H^s\times H^s}(\Psi^{(n)}(t_n),\mathcal O_{\rm ph}(U))
\geq\kappa_3 d_U.
\]
Set $\delta_U=\kappa_3 d_U$. This proves~\eqref{eq:unconditionalescape}. Any full space flow extending these radial solutions is unstable relative to the full orbit.
\end{proof}

\section*{Statements and Declarations}
\noindent\textbf{Conflict of Interest.} The author declares no conflict of interest relevant to this article.

\noindent\textbf{Data Availability Statement.} No datasets were generated or analysed during the current study. Data sharing is therefore not applicable to this article.

\end{document}